\documentclass[12pt,reqno]{amsart}
\usepackage{amsmath,amsthm,amscd,amsfonts,amssymb,mathrsfs,graphicx}
\usepackage{comment,array,enumerate,booktabs,xcolor,microtype}
\usepackage{tikz}
\usetikzlibrary{arrows.meta,patterns.meta}
\definecolor{GSband}{RGB}{218,237,243}
\definecolor{GSedge}{RGB}{14,81,110}
\definecolor{GSouter}{RGB}{253,246,233}
\definecolor{GShatch}{RGB}{231,204,172}
\definecolor{GSfail}{RGB}{137,58,22}

\definecolor{deepblue}{RGB}{27,60,97}
\definecolor{inkgreen}{RGB}{0,91,82}
\usepackage[colorlinks,citecolor=inkgreen,linkcolor=deepblue,
 urlcolor=deepblue,pagebackref,hypertexnames=false]{hyperref}
\hypersetup{pdftitle={Sharp Lp Bounds for Planar Singular Integrals under the Grafakos-Stefanov Condition},pdfauthor={Jiecheng Chen, Dashan Fan, Weitao Hu, and Shaolei Ru},bookmarksnumbered=true}
\allowdisplaybreaks[4]
\newtheorem{theorem}{Theorem}[section]
\newtheorem{lemma}[theorem]{Lemma}
\newtheorem{proposition}[theorem]{Proposition}
\newtheorem{corollary}[theorem]{Corollary}
\theoremstyle{remark}

\numberwithin{equation}{section}
\makeatletter
\def\@biblabel#1{#1.}
\makeatother
\newcommand{\T}{\mathbb T}
\newcommand{\Z}{\mathbb Z}
\newcommand{\R}{\mathbb R}
\newcommand{\one}{\mathbf 1}
\newcommand{\Om}{\Omega}

\newcommand{\eps}{\varepsilon}
\begin{document}
\setlength{\abovedisplayskip}{4pt plus 3pt minus 1.5pt}
\setlength{\belowdisplayskip}{4pt plus 3pt minus 1.5pt}
\setlength{\jot}{2.5pt}
\begin{center}
{\LARGE Sharp $L^p$ Bounds for Planar Singular Integrals\\[.45em]
under the Grafakos--Stefanov Condition}
\par\medskip
{\large Jiecheng Chen, Dashan Fan, Weitao Hu, and Shaolei Ru}
\par\medskip
{\small
School of Mathematical Sciences, Zhejiang Normal University,\\
Jinhua 321004, Zhejiang, China
\par\medskip
\begin{tabular}{@{}l@{\enspace}l@{\qquad}l@{\enspace}l@{}}
  J.~Chen & \href{mailto:jcchen@zjnu.edu.cn}{jcchen@zjnu.edu.cn} &
  D.~Fan & \href{mailto:fandashan2@zjnu.edu.cn}{fandashan2@zjnu.edu.cn}\\
  W.~Hu & \href{mailto:huweitao@zjnu.edu.cn}{huweitao@zjnu.edu.cn} &
  S.~Ru & \href{mailto:rushaolei@zjnu.edu.cn}{rushaolei@zjnu.edu.cn}
\end{tabular}\par}
\end{center}
\medskip
\noindent\textbf{Abstract.}
We determine the exponents $p$ for which the Grafakos--Stefanov
condition of order $1+\alpha$ guarantees $L^p$ boundedness of
homogeneous convolution singular integrals in the plane. The upper
endpoint is $2(1+\alpha)/(1-\alpha)$ for $0<\alpha<1/3$ and $3(1+\alpha)$
for $\alpha>1/3$. In both cases the interval includes this endpoint
and its conjugate. At $\alpha=1/3$ the interval is $(4/3,4)$.
For each $\alpha$ a single real even kernel bounded from below
gives failure of restricted weak type at every excluded exponent.
We prove the positive estimates by combining one-sided Fourier
series with summation over angular scales. A lattice construction
accounts for the exceptional behavior at $\alpha=1/3$.



\section{Introduction}
Let $\Om\in L^1(\mathbb S^1,d\sigma)$ have integral zero, where
$d\sigma$ is arc length. For $f\in\mathcal S(\R^2)$ put
\[
 T_\Om f(x)=\lim_{\epsilon\downarrow0}\int_{|y|>\epsilon}
     f(x-y)\frac{\Om(y/|y|)}{|y|^2}\,dy .
\]
Subtracting $f(x)$ on the unit disk justifies the limit.
For $\alpha>0$ assume
\begin{equation}\label{gs}
 G_\alpha=\sup_{\xi\in\mathbb S^1}
 \int_{\mathbb S^1}|\Om(\theta)|
 \left(\log\frac{1}{|\theta\cdot\xi|}\right)^{1+\alpha}d\sigma(\theta)<\infty .
\end{equation}
The angular dependence of the kernel is decisive here. In the
classical theory of Calder\'on and Zygmund \cite{CZ52,CZ}, the
method of rotations gives the full range $1<p<\infty$ for odd
integrable kernels. For general kernels of mean zero, $L\log L$
suffices for the same conclusion. Connett \cite{Connett} and
Ricci and Weiss \cite{RW} obtained the full range under the Hardy
space condition $\Om\in H^1(\mathbb S^1)$, with the Hardy space
understood as in \cite{CW77}. For the relation between these
conditions see \cite{GSsurvey}. The weak $(1,1)$ theory under
size assumptions includes the planar estimates of Hofmann
\cite{Hof} and Christ and Rubio de Francia \cite{CR}, the
$L\log L$ theorem of Seeger \cite{Seeger} in arbitrary dimension
and its extension to homogeneous groups by Tao \cite{Tao}.
Stefanov \cite{Stefanov} obtained weak $(1,1)$ estimates for
certain sums of equidistributed atoms on the circle.

The quantity in \eqref{gs} measures how much angular mass can
concentrate near a line. Its first logarithmic power occurs in
the Fourier transform of the even kernel, as shown in
\eqref{logmult}. Bounding the absolute first moment gives an
$L^2$ estimate, but in general no other exponent is available
\cite[Theorem~1]{GHR}. The question for $\alpha>0$ is how much
the additional logarithmic power extends the range on either side of $2$.
The examples in \cite[Section~5]{GS} show that the logarithmic
and Hardy space conditions are incomparable.

Write $p'=p/(p-1)$ and $v=\max(p,p')$. Using the Fourier decay
method of Duoandikoetxea and Rubio de Francia \cite{DR},
Grafakos and Stefanov \cite[Theorem~1]{GS} obtained $v<2+\alpha$
under the stated hypothesis $\alpha>1$. The range $v<2+\alpha$
for all $\alpha>0$ is recorded in \cite[Theorem~A]{FGP}.
Fan, Guo and Pan \cite[Theorem~1]{FGP} proved a bound for
singular Radon transforms which, for the identity polynomial, gives
\[
 \frac{2(1+\alpha)}{1+2\alpha}<p<2(1+\alpha),
 \qquad\text{equivalently}\qquad v<2(1+\alpha).
\]
These estimates hold in every dimension. For polynomial mappings
see also Fan and Pan \cite{FP} and Al-Salman and Pan
\cite[Corollary~3]{AP}. In the plane Honz\'ik \cite[Theorem~2.1]{H}
obtained the latter interval for even kernels from a bound on
the signed integrals over dyadic arcs.

Two different obstructions are known under \eqref{gs} itself.
Grafakos, Honz\'ik and Ryabogin \cite[Theorem~1]{GHR} proved
that boundedness can fail for $0<\alpha<1$ when
$|1/p-1/2|>\alpha/(1+\alpha)$. Honz\'ik \cite[Theorem~2.2]{H}
obtained failure for $\alpha>0$ when
$|1/p-1/2|>(3\alpha+1)/(6(1+\alpha))$.
An essential supremum over directions gives the same condition
as \eqref{gs}, by lower semicontinuity and Fatou's lemma.
Since $|1/p-1/2|=1/2-1/v$, the two counterexamples together
exclude $v>q$, where
\begin{equation}\label{defQ}
 q=Q(\alpha)=
 \begin{cases}
 2(1+\alpha)/(1-\alpha),&0<\alpha\le1/3,\\
 3(1+\alpha),&\alpha>1/3 .
 \end{cases}
\end{equation}
The two thresholds agree only at $\alpha=1/3$. The interval
$2(1+\alpha)\le v\le q$ lies between the previous sufficient
condition and the counterexamples. The following theorem
determines precisely which points of this interval are admissible. Boundedness refers to extension from
Schwartz functions to $L^p$.

\begin{theorem}\label{th}
Fix $\alpha>0$. For every integrable mean-zero kernel satisfying
\eqref{gs},
\begin{equation}\label{mainT}
 \|T_\Om f\|_{L^p(\R^2)}\le C_{\alpha,p}(\|\Om\|_1+G_\alpha)\|f\|_{L^p(\R^2)}
\end{equation}
holds for $p$ in the interval $I_\alpha$ given by
\[
\begin{array}{cc}
\toprule
\text{Parameter}&I_\alpha\\ \midrule
0<\alpha<1/3 & \displaystyle
\left[\frac{2(1+\alpha)}{1+3\alpha},\frac{2(1+\alpha)}{1-\alpha}\right]\\[7pt]
\alpha=1/3 & (4/3,4)\\[4pt]
\alpha>1/3 &\displaystyle
\left[\frac{3(1+\alpha)}{2+3\alpha},3(1+\alpha)\right]\\[4pt]
\bottomrule
\end{array}
\]
There is a real even kernel in this class, bounded from below,
for which $T_\Om$ fails to be of restricted weak type $(p,p)$
simultaneously for all $p\in(1,\infty)\setminus I_\alpha$.
\end{theorem}
\clearpage

\begin{figure}[!ht]
\centering
\begin{tikzpicture}[
  x=5.95cm,y=6.25cm,
  axis/.style={black!85,line width=.60pt,-{Stealth[length=5pt,width=4pt]}},
  guide/.style={black!60,line width=.45pt,dash pattern=on 2pt off 2pt},
  edgecurve/.style={GSedge,line width=1.2pt,line join=round,
                    -{Stealth[length=5.6pt,width=5pt]}},
  failtext/.style={text=GSfail,font=\small\bfseries,fill=GSouter,
                   inner xsep=3pt,inner ysep=1.5pt},
  ticktext/.style={font=\small,inner sep=2pt}]
  \def\GSlower{%
    plot[domain=0:0.333333,samples=33,variable=\a]
      (\a,{(1-\a)/(2*(1+\a))})
    -- plot[domain=0.333333:2,samples=85,variable=\a]
      (\a,{1/(3*(1+\a))})}
  \fill[GSband] (0,0) rectangle (2,1);
  \foreach \shiftY/\signY in {0/1,1/-1}{
    \begin{scope}[shift={(0,\shiftY)},yscale=\signY]
      \path[fill=GSouter,postaction={pattern={Lines[angle=45,distance=5pt,
         line width=.28pt]},pattern color=GShatch}]
        \GSlower -- (2,0) -- (0,0) -- cycle;
      \draw[edgecurve] \GSlower;
    \end{scope}
  }
  \draw[black!45,thin] (0,1) -- (2,1);
  \draw[guide] (0,.25) -- (1/3,.25) (0,.75) -- (1/3,.75)
               (1/3,0) -- (1/3,.75);
  \draw[axis] (0,0) -- (2.10,0) node[right] {$\alpha$};
  \draw[axis] (0,0) -- (0,1.085) node[above] {$1/p$};
  \node[ticktext,below left] at (0,0) {$0$};
  \foreach \x/\lab in {0.333333/{1/3},1/1,2/2}
     \draw (\x,0) -- ++(0,-2.5pt) node[ticktext,below] {$\lab$};
  \foreach \y/\lab in {0.25/{1/4},0.5/{1/2},0.75/{3/4},1/1}
     \draw (0,\y) -- ++(-2.5pt,0) node[ticktext,left] {$\lab$};
  \node[GSedge,font=\small\bfseries] at (1.17,.5)
    {Strong and weak type for every admissible $\Omega$};
  \node[failtext] at (.79,.921) {Unbounded for some $\Omega$};
  \node[failtext] at (.79,.079) {Unbounded for some $\Omega$};
  \node[GSedge,font=\small] at (1.53,.780) {$1-1/Q(\alpha)$};
  \node[GSedge,font=\small] at (1.53,.220) {$1/Q(\alpha)$};
  \tikzset{endpoint/.style={GSfail,font=\small,anchor=west,inner sep=1.5pt},
           leader/.style={GSfail,line width=.6pt,line join=round}}
  \draw[leader] (1/3,.75) -- (.410,.671) -- (.476,.671)
    node[endpoint] {Weak type $(4/3,4/3)$ can fail};
  \draw[leader] (1/3,.25) -- (.410,.329) -- (.476,.329)
    node[endpoint] {Weak type $(4,4)$ can fail};
  \foreach \y in {.25,.75}
    \draw[draw=GSfail,fill=white,line width=1.2pt] (1/3,\y) circle[radius=3pt];
\end{tikzpicture}
\caption{The range in Theorem~\ref{th} for $\alpha>0$. Both boundary
curves are included except at the two open circles. For each $\alpha$,
a single admissible $\Omega$ makes $T_\Omega$ fail even restricted weak
type at all excluded exponents, including $4/3$ and $4$ when $\alpha=1/3$.}
\label{fig:planar-range}
\end{figure}
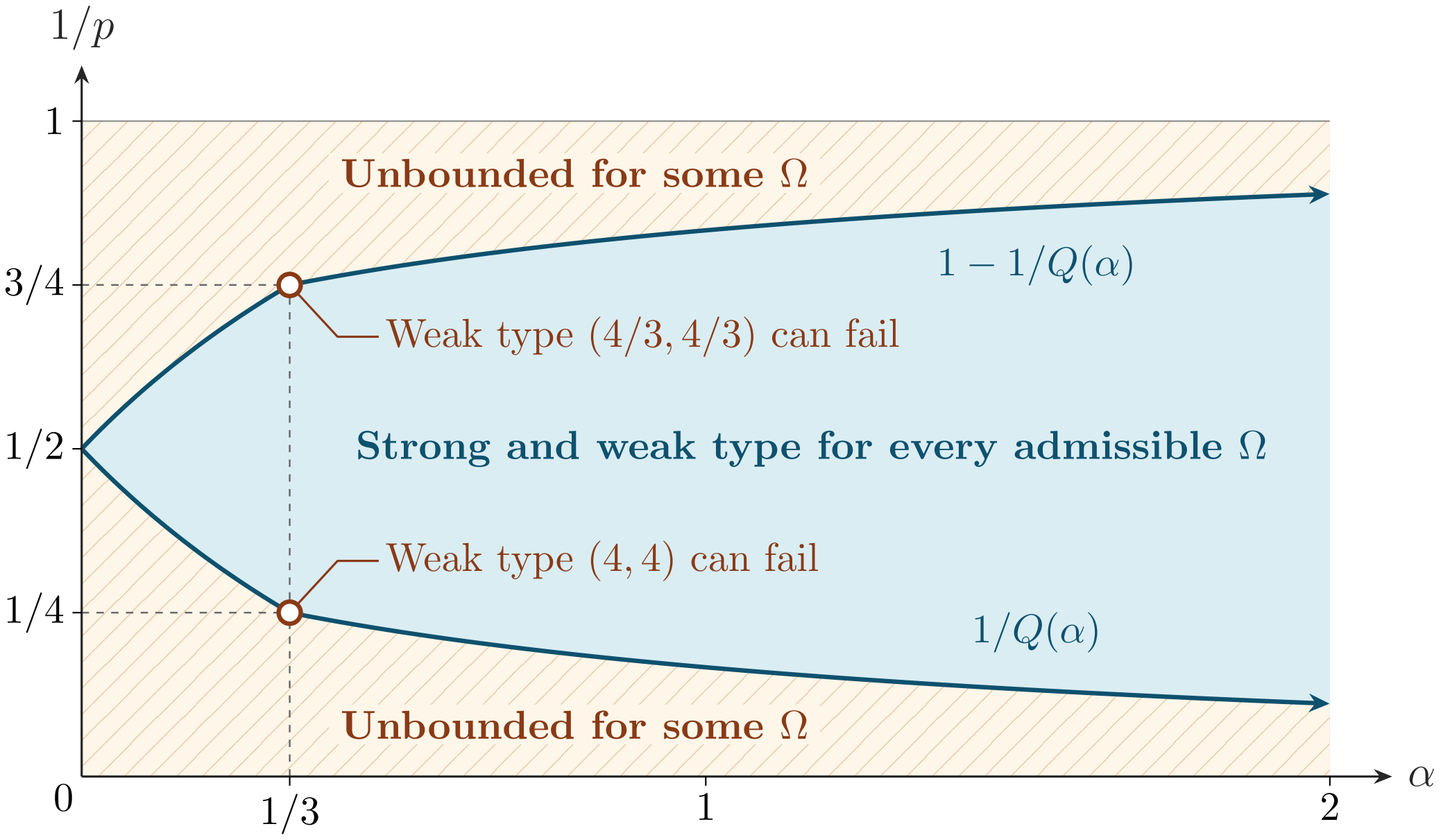

In particular, \eqref{gs} guarantees boundedness at $p=4$ and
$p=4/3$ precisely when $\alpha>1/3$. At equality both estimates
fail in general even on indicators. Here restricted weak type means
$\lambda|\{|T_\Om\one_E|>\lambda\}|^{1/p}\lesssim |E|^{1/p}$
for $\lambda>0$ and $|E|<\infty$, using the $L^2$ extension.

To see why two different expressions occur in \eqref{defQ}, put
\begin{equation}\label{defbeta}
 \beta(u)=\max\{1/2-1/u,\,1-3/u\},\qquad
 \gamma=\frac{\alpha}{1+\alpha}=\beta(q).
\end{equation}
For $n$ separated directions, a large sum forces many one-dimensional
profiles to be large at the same point. We count such points by
pairing adjacent blocks of directions in Section~\ref{onesided}.
Sections~\ref{large}--\ref{last} turn this count into an $L^u$ bound
of order $n^{\beta(u)}$ for $2<u<\infty$, $u\ne4$.
The strict inequality $\beta(v)<\gamma$ gives the open range.

At $v=q$ the single-scale estimate loses its decay.
For $q>4$ we control the intersection of two large level sets at
different scales (Sections~\ref{sec:mixed}--\ref{upperend}).
For $q<4$ we group the duality pairing by the relative heights of
the inputs and sum the energy of repeated inputs by localized
orthogonality (Sections~\ref{disksection}--\ref{mixsum}).
Section~\ref{sec:test} shows why equality fails at $q=4$.
Here every selected dyadic annulus of primitive lattice vectors
contributes the same order of magnitude to the second moment.

Our Fourier transform is
$\widehat f(\xi)=\int f(x)e^{-2\pi i x\cdot\xi}\,dx$.
Directions are taken modulo sign unless oriented explicitly.
Constants in $\lesssim$ and $\asymp$ may depend on fixed exponents,
cutoffs and separation parameters, uniformly in the representatives,
lengths and finite sums. The letter $n$ henceforth counts directions.
For background on multipliers and Littlewood--Paley projections
see \cite{GrafakosClassical,Stein93}, and for conditions on the
angular variation of homogeneous multipliers see \cite{CS}.

\section{A counting estimate on a square}\label{onesided}

We majorize each indicator by the real part of a function
with only positive nonconstant frequencies. Products of adjacent
blocks then have separated Fourier supports at each fixed block
size, after removal of the constant terms.
\begin{lemma}\label{count}
Let $w_1,\ldots,w_m$ be unit vectors in an arc of length $<1/4$,
with $|\det(w_i,w_j)|\ge r$ for $i\ne j$, $0<r\le1/10$.
Let $f_i$ be indicators of period $100$ and means $m_i$,
with averages $\le h$ on every interval of one fixed length
$0<\rho\le r^3$. For $2\le k\le m$ integral put
$D=\lceil64m/k\rceil$, $L=1+\log(2D)$. If $mh\le ck/L$
for sufficiently small absolute $c$, then on the centered unit square $Q$
\begin{equation}\label{countbd}
 |\{x\in Q:\textstyle\sum_i f_i(w_i\cdot x)\ge k\}|
 \lesssim L^6 k^{-2}D h\sum_i m_i .
\end{equation}
\end{lemma}
\begin{proof}
If a direction is reversed when choosing representatives on the
arc, we replace its scalar profile by $f_i(-\,\cdot\,)$.
Let $P$ have smooth real even symbol $\eta(\rho n)$, one on $|\rho n|\le1$
and zero for $|\rho n|\ge2$. With the periodic Hilbert transform set
\[
 b_i=(1+\mathrm i\mathcal H)(1-P)f_i,\qquad z_i=C h+b_i .
\]
In the basis $e^{2\pi i nt/100}$,
$\widehat b_i(n)=2\one_{\{n>0\}}(1-\eta(\rho n))\widehat f_i(n)$.
Thus $\Re b_i=f_i-Pf_i$. In circle distance the kernel of $P$
is bounded by $C_N\rho^{-1}(1+|x|/\rho)^{-N}$, with the period
fixed. Summing on intervals of length $\rho$ gives
$|Pf_i|\lesssim h$, so $\Re z_i\ge f_i$.
By weak type $(1,1)$ of $\mathcal H$ \cite{Zyg} and uniform $L^1$ boundedness
of $P$, the normalized weak $L^1$ norm of $b_i$ is $O(m_i)$ globally
and it is $O(h)$ on intervals of length $\ge\rho$. Indeed on a
$\rho$-interval apply the global bound to the input on its triple.
For the remaining input, two summations by parts bound the kernel
of $(1+\mathrm i\mathcal H)(1-P)$ off zero by $C\rho/|x|^2$.
Indeed the second differences of the symbol are $O(\rho^2)$
on $O(1/\rho)$ indices and vanish elsewhere. The contribution
from distance $\asymp j\rho$ in each successive interval of length
$\rho$ is $O(h/j^2)$ for $j\ge1$. Covering gives the estimate
on longer intervals.

Order the directions by angle and pad with zero functions $z_i$
to a power of two. Evaluate
profiles at $w_i\cdot x$ and write $Z_I=\sum_{i\in I}z_i$
with constant part $a_I$. Put $t=c_0 D^{-2}$,
$F(z)=\sqrt{z/(1+z)}$ on $\Re z\ge0$ with principal root and
$A(z)=F(z+t)-F(t)$. Sum over sibling pairs with parent size $\le D$,
\[
 H=\sum_{I,J}[A(Z_I)A(Z_J)-A(a_I)A(a_J)] .
\]
Marking $k$ hits gives $k-1$ branching vertices in the dyadic
tree by suppressing vertices with just one marked child.
Fewer than $k/8$ vertices have size $>D$ by geometric summation.
Products of two $F$ values have nonnegative real part since
$|\arg F|\le\pi/4$, and real part $\gtrsim1$ if both arguments
have real part $\ge1$. In fact $z/(1+z)$ then has real part
$\ge1/2$ and modulus $\le1$, so $|\arg F(z)|\le\pi/6$.
Each retained branching vertex supplies such a pair.
The map $z\mapsto z/(1+z)$ is $1$-Lipschitz on the right
half-plane, so the square root formula gives a uniform
$1/2$-H\"older bound for $F$. Hence $\|A-F\|_\infty\lesssim\sqrt t$
and replacing $F$ by $A$ costs $O(m\sqrt t)$ in total.
At each size the constant products cost $O(mh)$ by
$|A(a)|\lesssim\sqrt a$ for $a\ge0$ and disjointness of the
blocks. Consequently
\[
 \Re H\ge c_1 k-C_1(m\sqrt t+Lmh)\gtrsim k
\]
on the set in \eqref{countbd}, taking $c_0,c$ small.

Take Schwartz $\psi\ge1$ on the square with frequency radius
$10^{-4}$. At each parent size $s$, the summands times $\psi$
are orthogonal. Before multiplication their frequencies lie in
the positive parent cones at radii $\ge1/(200\rho)$, hence
separated between parents by $\ge r/(200\rho)$. Indeed Fej\'er
means \cite{Katznelson} preserve positivity of real parts and all nonconstant modes
are positive with frequency $\ge1/(100\rho)$. Approximate $A$
on these bounded ranges by Taylor polynomials about a sufficiently
large real $B$ (radius $B+t$). Positive modes add within the arc,
so the constant of the polynomial product is its value at
$(a_I,a_J)$. Subtract this value at each approximation.
The Taylor limit is uniform on the range of each fixed Fej\'er
approximation. In the remaining limit, almost everywhere convergence
of the scalar means gives convergence almost everywhere in the
plane by slicing. Since $|A|\le2$, both limits hold in $L^2$
after multiplication by $\psi$.

Write $p_a(v)=\min(1,v,v^2/a)$, $W_i=p_{t/D}(|b_i|)$. By
H\"older continuity and $|A'|\lesssim t^{-1/2}$,
\[
 |A(Z_I)-A(a_I)|^2\lesssim p_t(\textstyle\sum_{i\in I}|b_i|)
 \lesssim\sum_{i\in I} W_i ,
\]
since $|I|\le D$. To see the second bound, one term of modulus
at least one suffices. Otherwise split at $t/D$. If the smaller
terms account for half the sum or more, use the quadratic bound
and Cauchy--Schwarz. In the opposite case use the linear bound.
If $b_i$ has normalized weak $L^1$ bound $M$ on an
interval $U$, then for $a=t/D$
\[
 \frac1{|U|}\int_U p_a(|b_i|)
 \le M\left(\int_0^a\frac{2v}{a}\frac{dv}{v}
              +\int_a^1\frac{dv}{v}\right)\lesssim L M .
\]
Thus $W_i$ has averages $O(Lm_i)$ globally and $O(Lh)$ locally. For distinct indices
$\int|\psi|^2 W_i W_j\lesssim L^2 m_i h$.
On each unit square integrate first along $w_i^\perp$, extending
slices to length two so the second projection has length $\ge2r$,
then use periodicity and sum Schwartz tails. Expanding the products
about the constants, whose squares are $O(sh)$, bounds each squared
summand before multiplication by $\psi$ by
\[
 C\Big(sh\sum_{i\in I\cup J}W_i+
        \sum_{i\in I,\,j\in J} W_i W_j\Big).
\]
Thus orthogonality gives squared norm $O(L^2 s h\sum m_i)$ at size $s$.
Summing norms geometrically and applying Chebyshev proves
\eqref{countbd}, even with $L^2$.
\end{proof}

\section{Large values and large local energies}\label{large}

Fix $0<r\le1/10$ and an exponent $2<u<\infty$, $u\ne4$.
Choose all subdivision parameters other than the ratio in terms
of $u$ alone. For $2<u<4$ take $L_*=1+24m$ with $m$ a positive integer
and $4-2/m>u$. For $u>4$ take $0<\delta<1/10$, $6\delta<u-4$,
and an integer $L_*$ with $\delta(L_*-1)>4$. Tile by unit squares $Q$ centered at $y_Q$
and subdivide $L_*$ times with ratio $\rho=1/\lceil r^{-4}\rceil$.
Use half-open squares and coordinates centered at $y_Q$ within $Q$.

Let $|H_i|\le1$ in two groups $U_1,U_2$ totaling at most $n$
indices, with directions satisfying Lemma~\ref{count} within
groups and absolute determinants $\ge c_*>0$ across groups.
On each $Q$ suppose $|H_i(y_Q+x)|\le u_i(w_i\cdot x)$ for
$|x|\le10$, where $0\le u_i=u_i^Q\le1$ is supported in $[-20,20]$.
For $W_i=u_i^2$ and descendants $P\subsetneq Q$ set
\[
 B_b(Q)=\sum_{i\in U_b}\int W_i,\quad
 b_i(P)=|P|^{-1}\int_{10P}W_i(w_i\cdot x)\,dx,\quad
 B_b(P)=\sum_{i\in U_b} b_i(P).
\]
Assume for both groups, all descendants and all $I\subset U_b$,
\begin{align}
 \sum_Q[B_b(Q)+B_1(Q)B_2(Q)]+\Big\|\sum_{i\in U_b}H_i\Big\|_2^2
 &\lesssim\mathcal E,\label{top}\\
 |P|^{-1}\int_P\Big|\sum_{i\in I} H_i(y_Q+x)\Big|^2 dx
 &\lesssim\sum_{i\in I} b_i(P)+e_Q,\qquad
 \sum_Q e_Q\le n^{-10}\mathcal E,\label{local2}
\end{align}
with common errors $e_Q\ge0$.
\begin{lemma}\label{trans}
With fixed implicit constants,
\begin{equation}\label{transb}
 F=\min_{b=1,2}\Big|\sum_{i\in U_b}H_i\Big|
 \quad\text{satisfies}\quad
 \int F^u\lesssim_{u,c_*} n^{u\beta(u)}\mathcal E .
\end{equation}
\end{lemma}
\begin{proof}
For the level-$l$ square $P_l(x)$ containing $x$ write
$B_{b,l}(x)=B_b(P_l(x))$. At any two levels,
\begin{equation}\label{cross}
 \int_Q B_{b,l}\lesssim B_b(Q),\qquad
 \int_Q B_{1,l}B_{2,l'}\lesssim_{c_*} B_1(Q)B_2(Q).
\end{equation}
Indeed for $x\in P$ of side $d$, slicing gives
$b_i(P)\lesssim d^{-1}\int_{-20d}^{20d} W_i(w_i\cdot x+z)\,dz$.
For the first bound integrate along and across $w_i$ on $Q$.
For the second, extend the integral of the product of the two
majorants to the plane. Each pair is then bounded by
$c_*^{-1}C\int W_i\int W_j$ upon changing variables to
$(w_i\cdot x,w_j\cdot x)$. The two averaging lengths may differ.

By \eqref{top} it suffices to consider large $n$ and
$\sqrt n\le\lambda\le n$. Delete the $h_0=\lfloor\lambda/400\rfloor$
largest energies per group on each descendant (or all, breaking ties by index),
writing $B_b^*$ for the remaining sum. Then \eqref{local2} gives
\begin{equation}\label{localcheb}
 |P\cap\{F>\lambda\}|\lesssim |P|\lambda^{-2}(B_b^*(P)+e_Q)
\end{equation}
in local coordinates, since deletions cost at most $h_0$.

\smallskip
\noindent\textit{Counting over $s$ steps.}
Take $s=24$ below four and $s=2$ above. On a stage of $s$
subdivisions starting at a descendant $P_0$, suppose $B_b^*\le T$ along
the chain through both end levels. For $F>\lambda$, even
after omitting all indices deleted anywhere on this chain,
some dyadic $c\lambda\le k\le n$ gives
\begin{equation}\label{marks}
 \#\{i\text{ remaining}:u_i(w_i\cdot x)>a_k\}\ge k,
 \quad a_k=c_3\lambda R^{-1/16}/k,\qquad R=n/k .
\end{equation}
Indeed the deletions cost $\le\lambda/16$. In decreasing order
omit ranks below the largest dyadic $\le\lambda/4$, then sum
over $[k,2k)$ using $\sum k a_k<\lambda/2$ for small $c_3$.

We bound the area satisfying the stage condition and \eqref{marks}
alone. This count works for any $\lambda,T>0$, any subdivision ratio
$\rho\le r^3$, with or without deletions, and
$C\log(2n)\le k\le n$. Write $L_z=1+\log(2z)$ for $z\ge1$. Provided
$L_R^2 R^{1/s-7/8}nT/\lambda^2$ is sufficiently small, the area is at most
\begin{equation}\label{micro}
 C L_R^9 R^{1/s-3/4}\frac{nT}{\lambda^4}
 \sum_{P\subseteq P_0}|P| B_b(P),
\end{equation}
summing over the $s$ parent levels. In particular for $s=24$
the two powers are $-5/6,-17/24$.

Indeed at least half the marks end with $b_i\le2T/k$.
For each such index the last value of $b_i+T/n$ is at most
$3R$ times the first. Multiplying the $s$ ratios shows that
at some step
\[
 b_i(P')+T/n\le (3R)^{1/s}(b_i(P)+T/n)
\]
for the child $P'$ of $P$, without any monotonicity assumption.
At a common step at least $k/(2s)$ qualify. Omit those with $b_i(P)>200T/k$,
losing at most $k/200$. One dyadic bin
$B\le b_i(P)+T/n<2B$ thus has $\gtrsim k/L_R$ marks, since
the possible values lie between $T/n$ and $201T/k$.
Fix a parent $P$ with $B_b^*(P)\le T$. Use every index in this
bin that was not deleted at $P$, regardless of the child or
the other squares. Their number $K$ satisfies
\[
 KB\le B_b^*(P)+KT/n\le2T.
\]

Rescale $P$ of center $z_P$ and side $d_P$ to unit size and take
the scalar indicators of $u_i(w_i\cdot z_P+d_P t)>a_k$
restricted to $[-2,2]$ and
periodized with period $100$. Slicing $10P$ bounds their
means by $C b_i(P)/a_k^2$. Partition the scalar circle into cells of lengths
between $\rho/8$ and $\rho/4$, retaining only cells with average
$\le C R^{1/s}B/a_k^2$. A cell containing a specified mark
projects back within $d_{P'}/4$ of its scalar coordinate.
Throughout this projected cell the corresponding perpendicular
slices of $10P'$ have length $\gtrsim d_{P'}$. Its average is
therefore at most $C b_i(P')/a_k^2$, so the mark survives.
The retained cells are fixed before the points are counted.
Those meeting any interval of length $\rho$ have total length
$\le3\rho/2$, giving the interval bound $h=C'R^{1/s}B/a_k^2$.
For $l=\lfloor c k/L_R\rfloor\ge2$ required marks (using the lower bound on $k$),
$Kh/l\lesssim L_R R^{1/s-7/8} nT/\lambda^2$, and
$1+\log(2K/l)\lesssim L_R$ for feasible bins.
Thus $Kh/l$ is sufficiently small compared with
$(1+\log(2K/l))^{-1}$. With $D=\lceil64K/l\rceil$, the area bound
from Lemma~\ref{count} is
\[
 C|P| L_R^6\frac{K h}{l^3 a_k^2}
 \sum_{i\text{ in bin}}b_i(P)
 \lesssim |P| L_R^9\frac{R^{1/s}T}{k^3a_k^4}
 \sum_{i\text{ in bin}} b_i(P).
\]
Now $k^{-3}a_k^{-4}=c_3^{-4}n R^{-3/4}\lambda^{-4}$.
Summing over disjoint bins, parents and steps gives \eqref{micro}.
Both powers are negative, so $T\le c\lambda^2/n$ suffices
and summation in $k$ costs a constant.

\smallskip
\noindent\textit{Stopping.}
Use $m=\lfloor(L_*-1)/s\rfloor$ consecutive stages starting
at level one, sharing end levels. Put $X=n/\lambda$ and
$W=(\lambda^2/n)^{1/m}$ below four, $W=X^{2\delta}$ above.
We claim
\begin{equation}\label{highdist}
 |\{F>\lambda\}|\lesssim n\lambda^{-4} W\mathcal E .
\end{equation}
This also holds below $\sqrt n$ by \eqref{top}.
For each chain put
\[
 A_0=\min_b B_b(P_1),\qquad
 A_j=\min_b\max_{l\text{ in stage }j}B_b^*(P_l).
\]
Stage $j$ uses levels $1+(j-1)s$ through $1+js$.
On each starting square of stage $j$, $T=C_0 W(1+A_{j-1})$
is constant, with $C_0$ large. Stop at the first $j$ with
$A_j\le T$.
If $T\le c\lambda^2/n$, use \eqref{micro} for the qualifying
group. Otherwise use \eqref{localcheb} on the starting square
with $\lambda^{-2}\lesssim n\lambda^{-4}T$ on the energy term.
For either estimate we may sum over all starting squares
and both choices of group. For any parent level $l$ involved,
let $\mathcal L$ be the levels of the preceding stage, or $\{1\}$
for $j=1$. By the minimum defining $A_{j-1}$,
\[
 \sum_Q\int_Q T B_{b,l}
 \lesssim W\sum_Q\int_Q
 B_{b,l}\Big(1+\sum_{l'\in\mathcal L} B_{3-b,l'}\Big)
 \lesssim W\mathcal E
\]
by \eqref{cross} and \eqref{top}. This gives \eqref{highdist}
for stopped chains. Errors throughout cost
$O_u(\lambda^{-2}n^{-10}\mathcal E)$ by charging once per level.

On chains never counted, $A_m>(C_0W)^m(1+A_0)$ by iteration. Below four this exceeds
$\lambda^2/n$, so the same quadratic argument on the last
squares applies with $T=A_m$. Explicitly,
$\lambda^{-2}\le n\lambda^{-4}A_m$ and
$A_m B_{1,L_*}\le B_{1,L_*}\sum_{l\text{ in stage }m} B_{2,l}$,
whose integral is controlled by \eqref{cross}.

\smallskip
\noindent\textit{Rapid growth above four.}
Choose $b$ attaining $A_0$. At some fixed level of the last
stage (sum over these levels),
$B_b^*(P)>(C_0 W)^m B_b(P_1)$.
Order the full group energies decreasingly and choose $k=2^a(h_0+1)$,
$a\ge0$ integral, within the group size, maximizing $k b_{(k)}(P)$, and dyadic
$d\le b_{(k)}(P)<2d$. Summing ranks $[k,2k)$ gives
\[
 B_b^*(P)\lesssim L_X k d,\qquad
 B_b(P_1)\le c_2 k d R^{-2},\qquad R=n/k,
\]
for arbitrarily small fixed $c_2$ by increasing $C_0$, since
$R\lesssim X$ and $2\delta m>3$. Thus $k/2$ or more indices
have $b_i(P)\ge d$ and $b_i(P_1)\le2c_2 d R^{-2}$.

For the fixed side $\ell$ of $P$ let
$V_i(t)=\ell^{-1}\int_{-20\ell}^{20\ell}W_i(t+z)\,dz$.
On all of $P$ these marks satisfy $V_i(w_i\cdot x)\ge c d$.
Use the scalar indicators of $V_i\ge cd$ on $Q$, restricted and
periodized as before, with means $m_{i,d}$. Geometric summation
gives $\sum_d d\sum_{i\in U_b}m_{i,d}\lesssim B_b(Q)$.
Truncate cells as above at average $C c_2 R^{-2}$.
The marks survive since $20\ell\le\rho/4$ and the integral
of $V_i$ over their cell is $O(\rho b_i(P_1))$ by slicing
$10P_1$. Thus $h=C'c_2R^{-2}$ satisfies Lemma~\ref{count}
for $\lceil k/2\rceil$ hits, since $nh/k\lesssim c_2/R$ and
$L_R/R$ is bounded.
For fixed $k,d$ the total area of these squares is
$\lesssim L_X^6 n k^{-3} R^{-2}\sum_{i\in U_b} m_{i,d}$.
The area bound covers entire squares. Apply \eqref{localcheb}
on them, multiplying this bound by $C\lambda^{-2}L_X k d$
apart from errors. Assign just one maximizing $k$ to each square
at this level so the error is charged once. Sum in $d,k,Q,b$
using $\sum_k k^{-2}\lesssim\lambda^{-2}$ and
$L_X^7\lesssim_\delta W$ to obtain \eqref{highdist}.
Finally \eqref{top} gives a contribution
$O_u(n^{u/2-1}\mathcal E)$ below $\sqrt n$. Above this cutoff,
integrating \eqref{highdist} against $u\lambda^{u-1}$ costs at most
a constant times $\mathcal E$ times
\[
 \begin{cases}
 n^{1-1/m}\displaystyle\int_{\sqrt n}^n
       \lambda^{u-5+2/m}\,d\lambda\lesssim_u n^{u/2-1}, & 2<u<4,\\[6pt]
 n^{1+2\delta}\displaystyle\int_{\sqrt n}^n
       \lambda^{u-5-2\delta}\,d\lambda\lesssim_u n^{u-3}, & u>4.
 \end{cases}
\]
The first integral is controlled at its lower limit since
$u<4-2/m$, and the second at its upper limit since $u>4+2\delta$.
This proves \eqref{transb}.
\end{proof}

\section{Directional averages at one length}\label{secone}

We now estimate a sum over frequency strips. For the role of
angular separation in directional estimates see
\cite{ADHPR,Cordoba}. We keep track of both the number of
strips and their individual $L^2$ energies.

Let $e_i$ be unit frequency directions and put $v_i=e_i^\perp$.
Let $\phi$ be smooth, even, supported in $[-2,2]$ and one on
$[-1/2,1/2]$. Let $\chi$ be a smooth nonnegative dyadic
partition of unity on $(0,\infty)$ supported in $[1/2,2]$,
given by a difference of nested low passes. For large dyadic
$J$ put
\[
 G(\xi)=\sum_{j=J}^{2J-1}\chi(2^{-j}|\xi|),\qquad
 \widehat h_i(\xi)=c_i\phi(v_i\cdot\xi)G(\xi)\widehat f(\xi),
 \qquad |c_i|\le1.
\]
We take $0\le\phi\le1$ throughout.
\begin{lemma}\label{one}
Fix $2<u<\infty$, $u\ne4$, and $D$ sufficiently large in
terms of $u$. Take $J$ sufficiently large in terms of $D$.
For $n$ projective directions separated by at
least $r=2^{-J/D}$ and $f\in L^2$, $|f|\le1$,
\begin{equation}\label{single}
 \Big\|\sum_i h_i\Big\|_u^u
 \lesssim_u n^{u\beta(u)}\sum_i\|h_i\|_2^2 .
\end{equation}
On the left one may replace $h_i$ by $g_i$ with $|g_i|\le|h_i|$
and Fourier support in
$\{|v_i\cdot\xi|\le3,\ 2^{J-2}\le|\xi|\le2^{2J+1}\}$.
\end{lemma}
\begin{proof}
Telescoping $G$ gives $\|h_i\|_\infty\lesssim1$ by convolution.
Split into finitely many rotated charts of slopes $|\tau_i|\le1/2$.
On one chart induct on $n$ with norm bound
$C_* n^\beta(\sum\|h_i\|_2^2)^{1/u}$, $\beta=\beta(u)$,
immediate for $n<100$.

Take a shortest interval $[a-d,a+d]$ containing
$k=\lfloor n/4\rfloor$ slopes. Then $d\ge r$, and its
$3/2$-dilate contains at most $2(k-1)$ slopes by bisection.
Among $B$ equal subdivisions of $[1,3/2]$ choose a shell
$t<|\tau_i-a|/d\le t+1/(2B)$ containing at most $n/B$ slopes.
The inner and outer groups each have size $\le .8n$.
For their sums write the sum of moduli as maximum plus minimum.
By induction the maximum and the shell together cost a fraction
$\le .8^\beta+B^{-\beta}<1$ of the target for large $B=B(u)$,
since $\max(|a|,|b|)^u\le |a|^u+|b|^u$ and energies add. We bound the minimum independently
of $C_*$.

Change variables $x=A^T y$ and put
\[
 A=\begin{pmatrix}d&0\\-a&1\end{pmatrix},\qquad
 w_i=A e_i/|A e_i|,\qquad
 l_i=A^{-T}v_i=\pm\frac{((a-\tau_i)/d,1)}{\sqrt{1+\tau_i^2}} .
\]
For transformed slopes $\sigma=(\tau_i-a)/d$ in the inner
group and $\sigma'$ in the outer group the absolute determinant is
\[
 \frac{|\sigma'-\sigma|}
 {\sqrt{1+\sigma^2}\sqrt{1+(\sigma')^2}}
 \ge\frac{|\sigma'|-t}{\sqrt{1+t^2}\sqrt{1+(\sigma')^2}}
 \gtrsim_B 1.
\]
Within groups the determinant is $\gtrsim r^3$, since
$|\sigma'-\sigma|\gtrsim r$ and both slopes are $O(1/r)$. As $l_i\perp w_i$, $|l_i|\gtrsim1$
and $\|A^{-1}\|\lesssim r^{-1}$, the transformed strips have
bounded transverse width, radii $\gtrsim r2^J$ and mutual
distances $\gtrsim r^4 2^J$. Split each group into boundedly
many arcs shorter than $1/4$. It suffices to bound each paired
minimum by choosing a largest subsum on either side.

Apply Lemma~\ref{trans} with separation $r^5$ to
$H_i(y)=g_i(A^T y)$, with a fixed common normalization.
Write $h_i'=h_i(A^T\cdot)$ and $\mathcal E=\sum_i\|h_i'\|_2^2$.
We absorb this normalization into $g_i,h_i$ and use the profiles
\[
 u_i^Q(t)=\one_{\{|t|\le20\}}\sup_{|z|\le10}
 |h_i'(y_Q+t w_i+z w_i^\perp)|.
\]
Convolve $h_i'$ in the $w_i^\perp$ variable with a fixed
Schwartz kernel whose transform equals one on the transverse
frequency interval. The convolution reproduces $h_i'$, so for
$|t|\le20$ Cauchy--Schwarz gives
\[
 (u_i^Q(t))^2\lesssim\int_{\R}
  \frac{|h_i'(y_Q+t w_i+z w_i^\perp)|^2}{(1+|z|)^{10}}\,dz .
\]
Thus $\int (u_i^Q)^2\lesssim\int(1+|y-y_Q|)^{-10}|h_i'(y)|^2dy$.
Summing and using orthogonality proves \eqref{top} except for
the product, for which we show $B_1(Q)\lesssim1$ in the inner group.

There $|l_i|\lesssim1$, so the multipliers $T_i$ with symbols
$c_i\phi(l_i\cdot\xi)G(A^{-1}\xi)$ have uniformly bounded
derivatives of every fixed order by $2^{-J}/r\le1$.
For $g$ supported on a unit square centered at $z$, translation,
Plancherel and the product rule give for every integer $M\ge0$
\[
 \sum_{i\in U_1}\int (1+|y-z|)^{2M}|T_i g(y)|^2\,dy
 \lesssim_M\|g\|_2^2.
\]
Indeed, after translation each derivative of order at most $M$
of $\widehat g$ has $L^2$ norm $O_M(\|g\|_2)$, and at a given
frequency at most one differentiated multiplier is nonzero.
With $M=8$, each such piece of $f(A^T\cdot)$
therefore contributes $O((1+|z-y_Q|)^{-5})$ to the weighted
$\ell^2(L^2)$ norm above. Sum over $z$.

Finally take $D\ge10^5(L_*+1)$. The sides are
$\ge\lceil r^{-20}\rceil^{-L_*}\ge r^{21L_*}$.
Use the weight $\one_{2P}*\Psi_\eta$, $\eta=2^{-J/2}$,
where $\Psi_\eta(y)=\eta^{-2}\Psi(y/\eta)$ for nonnegative
Schwartz $\Psi$ of integral one and compact Fourier support.
This majorizes $\one_P$ up to constants and kills cross terms
for every subset since $2^{J/2}\ll r^4 2^J$. In global
coordinates, writing $\omega_P$ for this translated weight, we have
\[
 \int_{y_Q+P}\Big|\sum_{i\in I}H_i\Big|^2
 \lesssim\int\omega_P\Big|\sum_{i\in I}H_i\Big|^2
 =\sum_{i\in I}\int\omega_P|H_i|^2 .
\]
On $y_Q+10P$ use $\omega_P\le1$ and the scalar bounds.
Outside, the distance to $y_Q+2P$ is
$\gtrsim r^{21L_*}(1+|y-y_Q|)$. Schwartz decay thus gives
\[
 \omega_P(y)\lesssim |P|\eta^{-2}
 \Big(\frac{\eta}{r^{21L_*}}\Big)^{30}(1+|y-y_Q|)^{-10}
 \lesssim |P|\,2^{-10J}(1+|y-y_Q|)^{-10}.
\]
Thus \eqref{local2} holds with
$e_Q=C2^{-10J}\sum_i\int(1+|y-y_Q|)^{-10}|h_i'(y)|^2dy$,
as $n\lesssim r^{-1}$. The Jacobians in \eqref{transb} cancel,
closing the induction for large $C_*$.
\end{proof}

\section{Summation over radial lengths}\label{radsec}
For the list in Section~\ref{secone} define
\[
 \widehat{T_{i,l}f}=c_i\phi(2^l v_i\cdot\xi)G(2^l\xi)\widehat f,
 \quad h_l=H_l f=\sum_i T_{i,l}f,\quad R_J f=J^{-1}\sum_{l\in\Z}h_l .
\]
Here $2^l$ is the physical length. Write $\mathcal C_w=J^{-1}\sum_l\|h_l\|_w^w$.
By disjointness at each length and $O(J)$ lengths per frequency,
\[
 \mathcal C_2=\mathcal E_J(f):=J^{-1}\sum_{i,l}\|T_{i,l}f\|_2^2
 \lesssim\|f\|_2^2,
 \qquad \|R_J f\|_2^2\lesssim\mathcal E_J(f).
\]
In particular the sum converges in $L^2$. We first use finite
sets of lengths and assume $|f|\le\one_E$, $|E|<\infty$.

\begin{lemma}\label{rad}
For $2<v<\infty$, $v\ne4$, and $D$ sufficiently large in terms of $v$,
\begin{equation}\label{radialenergy}
 \|R_J f\|_v^v\lesssim_v n^{v\beta(v)}\mathcal E_J(f)+|E|.
\end{equation}
\end{lemma}
\begin{proof}
Use $P_k$ with symbol $\eta_0(2^{-k}\xi)$, where the same
smooth real radial function $\eta_0$ is one on the unit ball
and zero outside the ball of radius two. Set
$Q_l=P_{4J-l}-P_{-l}$ and $f_l=Q_l f$.
Then $h_l=Q_l h_l=H_l f_l$, since its frequencies have radii
between $2^{J-1-l}$ and $2^{2J-l}$. On each residue class
$\mathcal L$ modulo $10J$, the $Q_l$ have disjoint supports.
On this class the signed sums $\sum_{l\in\mathcal L}\pm Q_l$
satisfy uniform Mikhlin estimates. Indeed, at most one difference
is active at each nonzero frequency, and each derivative of order
$s$ is bounded by $C_s|\xi|^{-s}$ there. The multiplier theorem
\cite{GrafakosClassical,Hormander}, Khintchine's inequality
\cite{Kh} and duality therefore give, for $1<v<\infty$,
\[
 \left\|\Big(\sum_{\mathcal L}|f_l|^2\Big)^{1/2}\right\|_v
 \lesssim_v\|f\|_v,\qquad
 \Big\|\sum_{\mathcal L}Q_l g_l\Big\|_v
 \lesssim_v\left\|\Big(\sum_{\mathcal L}|g_l|^2\Big)^{1/2}\right\|_v .
\]
The constants are independent of the width of the annuli.
For a square $Q$ of side $2^l$ centered at $y$ and any $A>0$,
\begin{equation}\label{locR}
 \int_Q\Big(|H_l F|^2+\sum_i|T_{i,l}F|^2\Big)
 \lesssim_A\int (1+2^{-l}|x-y|)^{-A}|F(x)|^2\,dx .
\end{equation}
Indeed at unit scale the symbols, scalar and vector, have uniformly
bounded derivatives of each fixed order by disjointness. For input on a unit
square centered at $z$, Plancherel after multiplying the output by
monomials in $x-z$ gives $L^2(Q)$ decay of any order in $|z-y|$.
More precisely, write $F_z$ for the input on this square and
$T$ for either operator at unit scale. Differentiating the
symbol and the Fourier transform of the translated input gives
\[
 \|(1+|\cdot-z|)^N T F_z\|_2\le C_N\|F_z\|_2 .
\]
In the vector case the norm includes $\ell^2$ in $i$, since
derivatives of distinct symbols still have disjoint supports.
Sum $(1+|y-z|)^{-N}\|F_z\|_2$ in $z$ by Cauchy--Schwarz with
$2N>A+2$ and rescale.

Now take $v>2$ and set $b=v/2$, $S=\sum_{\mathcal L}|h_l|^2$ and
$S_l=\sum_{k\in\mathcal L,\,k>l}|h_k|^2$. For $|g_l|\le|h_l|$,
telescoping in decreasing order of $l$ gives
\begin{align}
 \int\Big(\sum_{\mathcal L}|g_l|^2\Big)^b
 &\lesssim_b\sum_{\mathcal L}\|g_l\|_v^v+
        \sum_{\mathcal L}\int |h_l|^2 S_l^{b-1}\notag\\
 &\lesssim_b\sum_{\mathcal L}\|g_l\|_v^v+
        \|f\|_v^2\|S\|_b^{b-1}.\label{radmixed}
\end{align}
To see the first inequality, add one square at a time using
$(s+t)^b-s^b\lesssim_b t^b+ts^{b-1}$ for $s,t\ge0$.
For the second, the next index $k>l$ is at least $l+10J$.
Consequently $|h_k|^2$ has frequency radius at most
$2^{2J+1-k}\le 2^{-l}$, as does $S_l$. Smooth reproduction
and $0\le S_l\le S$ give
$\sup_Q S_l\lesssim (1+2^{-l}|x-y|)^2\mathcal M S(x)$ for every
$x$, by summing kernel tails over balls. Here $\mathcal M$ is the
ball maximal operator. Multiply \eqref{locR} for $F=f_l$ by
$(\sup_Q S_l)^{b-1}$, using the preceding bound at the variable
$x$ on the right. The exponent of decay is then $A-2(b-1)>2$
if $A>2b+2$. Summing over a tiling and then in $l$ bounds
the mixed term by
$C_b\int\sum_{\mathcal L}|f_l|^2(\mathcal M S)^{b-1}$.
H\"older and the square function estimate suffice.
Taking $g_l=h_l$ and absorbing gives
\begin{equation}\label{positive}
 \|S\|_b^b\lesssim_b\sum_{\mathcal L}\|h_l\|_v^v+|E|.
\end{equation}
Apply the dual square function bound and average over residues
by convexity. This gives $\|R_Jf\|_v^v\lesssim \mathcal C_v+|E|$.
Lemma~\ref{one} after dilation bounds $\mathcal C_v$ by
$C n^{v\beta(v)}\mathcal E_J(f)$. Pass to the limit by Fatou.
\end{proof}

\subsection{Clipping the individual sums}\label{indiv}
Both endpoint arguments require many large $h_l$ at points where
the average is large. Fix $2<u<v$ and $\lambda>0$.
Take $\eta\in C_c^\infty(\mathbb C)$ between zero and one, equal to
one on the unit disk and supported in twice that disk. Put
$a_l=h_l\eta(h_l/\lambda)$. We claim that
$J^{-1}\sum_l a_l=F+G_1$ with
\begin{align}
 \|F\|_v^v&\lesssim_v \lambda^{-v}|E|+\lambda^{v-u}\mathcal C_u
        +|E|^{2/v}(\mathcal C_v+|E|)^{1-2/v},\notag\\
 \|G_1\|_2^2&\lesssim J^{-1}2^{-4J}\mathcal C_2 .\label{clipbound}
\end{align}
For the middle band $Q_l a_l$, apply the dual square function bound
and \eqref{radmixed} with $g_l=a_l$. Since $|a_l|^v\le (2\lambda)^{v-u}|h_l|^u$ and $|a_l|\le|h_l|$,
\eqref{positive} and averaging over residues by concavity of
$t^{1-2/v}$ give the last two terms in the first line.

For low frequencies, $P_{-l}h_l=0$ and
$|h_l-a_l|\le\lambda^{-1}|h_l|^2$. Thus
$|P_{-l}a_l|\lesssim\lambda^{-1} K_l*|f_l|^2$,
$K_l(x)=2^{-2l}(1+2^{-l}|x|)^{-6}$, by summing
\eqref{locR} over tiles with decay of order twelve in both
the kernel and the estimate. Testing against $L^{v'}$ and using
$K_l*|w|\lesssim\mathcal M w$ gives
\begin{equation}\label{radprelow}
 \Big\|\sum_{\mathcal L}|P_{-l}a_l|\Big\|_v
 \lesssim_v \lambda^{-1}\Big\|\sum_{\mathcal L}|f_l|^2\Big\|_v
 \lesssim_v\lambda^{-1}\|f\|_{2v}^2 .
\end{equation}
These two bands give $F$. For $G_1$ resolve $1-P_{4J-l}$ into
dyadic annuli of indices $4J-l+d$, $d\ge0$. At fixed $d$ these
overlap boundedly in $l$. Since $z\mapsto z\eta(z/\lambda)$ is uniformly
Lipschitz, Plancherel, the chain rule and Bernstein bound the
squared norm of the normalized sum at this offset by
\[
 C J^{-2}\sum_l 2^{-2(4J-l+d)}\|\nabla a_l\|_2^2
 \lesssim J^{-1}2^{-4J-2d}\mathcal C_2 .
\]
Summing the norms proves \eqref{clipbound}.

\begin{lemma}\label{radpre}
Let $\alpha>1/3$, $n=J^{1+\alpha}$, $X=R^\eps$,
$1\le R\le J$, $0<\eps\le1/20$. Use $m\lesssim nX$
separated directions with $D$ chosen for exponent five. For $\lambda=nX^{-10}$,
\[
 \sum_l|\{|h_l|>\lambda\}|\lesssim Jn^{-3}X^{52}|E|.
\]
Outside a set of measure $O(n^{-3}X^{-2}|E|)$,
$|R_Jf|>n/X$ implies at least $cJ X^{-2}$ lengths with $|h_l|>\lambda$.
\end{lemma}
\begin{proof}
By Lemma~\ref{one}, $\|h_l\|_\infty\lesssim m$ and
$\mathcal C_5\lesssim m^2|E|$, giving the first estimate. Also
$\mathcal C_6\lesssim m^3|E|$, so \eqref{clipbound} at $(5,6)$ gives
$\|F\|_6^6\lesssim n^3X^{-8}|E|$ since $X^{10}\le n$.
Chebyshev for both parts at height $n/(4X)$ costs the stated
exception, since $nX^4\le J\,2^{4J}$ for large $J$. Each nonzero remainder $h_l-a_l$ requires $|h_l|>\lambda$
and is bounded by $O(nX)$, proving the implication.
\end{proof}

\begin{lemma}\label{primarylower}
Fix $2<u<v<4$, $D_0,M>0$, $Z\ge2$. Use $n$ directions with
$D$ chosen for $u,v$. Choose $A$ sufficiently large in terms
of $u,v,D_0,M$, then $B>A+D_0+10$ and $C_1$ sufficiently large.
Assume $n,J\ge Z^{C_1}$. Call $l$ a hit when
\[
 \lambda=\sqrt n Z^{-A}<|h_l|\le U=\sqrt n Z^A .
\]
With $L=\lceil J Z^{-B}\rceil$, a hit is primary if at least $L$
hits $l^\prime$ satisfy $l^\prime\le l-L$. Outside a set of measure $O(Z^{-M}|E|/n)$,
\begin{equation}\label{radlower}
 |R_Jf|\le C\sqrt n Z^{-D_0}
          +J^{-1}\sum_{l\ {\rm primary}}|h_l|.
\end{equation}
Thus $|R_Jf|>2C\sqrt n Z^{-D_0}$ requires at least
$cJ Z^{-D_0-A}$ primary hits there.
\end{lemma}
\begin{proof}
Here $\mathcal C_w\lesssim n^{w/2-1}|E|$ for $w=2,u,v$.
Hence \eqref{clipbound} gives
\[
 \|F\|_v^v\lesssim n^{v/2-1}|E|
  \big(Z^{-A(v-u)}+n^{-(1-2/v)}\big)
\]
for $C_1$ large. Also
$J^{-1}\sum_l\int_{|h_l|>U}|h_l|\le U^{1-u} \mathcal C_u
\lesssim n^{-1/2} Z^{-A(u-1)}|E|$.
Chebyshev for the average of these large terms and both clipped parts at height
$\sqrt n Z^{-D_0}$ gives the stated exception when
$A(v-u)>M+vD_0$, $A(u-1)>M+D_0$ and $C_1$ is large.
Since $|h_l-a_l|\le |h_l|\one_{\{|h_l|>\lambda\}}$,
only hits remain. Each hit after the first $2L$ is primary,
so nonprimary hits cost at most $2LU/J\lesssim\sqrt n Z^{A-B}$.
\end{proof}
Both lemmas hold for arbitrary length sets. For infinite sets
$\mathcal C_2<\infty$ gives finitely many hits almost everywhere.
Pass to an almost everywhere convergent subsequence of the original
sums and apply Fatou to the strict failure events.

\section{From directions to the logarithmic multiplier}\label{last}
Normalize $\|\Om\|_1+G_\alpha\le1$. For the odd part the method of rotations \cite{CZ} gives
\[
 T_{\Om_{\rm odd}} f(x)=\frac12\int_{\mathbb S^1}\Om_{\rm odd}(v)
 \left(\operatorname{p.v.}\int_{\R} f(x-tv)\frac{dt}{t}\right)d\sigma(v).
\]
The inner operator is uniformly bounded on $L^p$ for $1<p<\infty$
by the one-dimensional Hilbert transform theorem and Fubini.
The even part,
still denoted by $\Om$, obeys the same normalization and has symbol
\begin{equation}\label{logmult}
 m_\Om(\xi)=\int_{\mathbb S^1}\Om(v)\log\frac{|\xi|}{|v\cdot\xi|}\,d\sigma(v)
 =\int_{\mathbb S^1}\Om(v)\log\frac1{|v\cdot\xi|}\,d\sigma(v).
\end{equation}
Indeed insert $e^{-\epsilon r}$ in the radial integral, subtract the
cosine at frequency $|\xi|$ by cancellation and integrate against
$dr/r$. The result inside the angular integral is
$\frac12\log[(\epsilon^2+4\pi^2|\xi|^2)/(\epsilon^2+4\pi^2|v\cdot\xi|^2)]$,
dominated by the first logarithm in \eqref{logmult}. Use \eqref{gs}
and dominated convergence. In physical space the regularization
converges in distributions by cancellation at zero and rapid decay
of Schwartz pairings. The second equality is again cancellation.

Choose $\phi(t)=\int_0^1\phi_0(2^s t)\,ds$ in Section~\ref{secone},
where $\phi_0$ is smooth, even, decreasing in $|t|$ in the weak sense,
one on $[-1,1]$ and zero off $[-2,2]$. For $0<b\le c$,
\[
 (\log 2)\sum_{\nu\in\Z}[\phi(2^\nu b)-\phi(2^\nu c)]
 =\int_0^\infty[\phi_0(tb)-\phi_0(tc)]\,dt/t=\log(c/b).
\]
Insert $\sum_k\chi(2^{-k}|\xi|)=1$ in \eqref{logmult} and take
$b=2^{-k}|v\cdot\xi|$, $c=2^{-k}|\xi|$. Terms $\nu\le-2$ vanish.
We choose the separation parameter $D$ below and discard a fixed
initial segment, ending just before a sufficiently large dyadic
$J_0=J_0(D)$. For this segment rescaling to the unit annulus
gives uniform derivative bounds for each direction and only a
bounded number of radial cutoffs overlap. Thus the multiplier
theorem applies, with a constant allowed to depend on $J_0$.
For $\nu\ge J_0$ the second cutoff vanishes.
Group $\nu\in[J,2J)$, $J=2^j$ dyadic. Setting $l=\nu-k$ gives
the exact block identity
\[
 \sum_{\nu=J}^{2J-1}\sum_{k\in\Z}\chi(2^{-k}|\xi|)
      \phi(2^{\nu-k}v\cdot\xi)
 =\sum_{l\in\Z}\phi(2^l v\cdot\xi)G(2^l\xi).
\]
The right side is $J$ times the symbol of the one-direction
operator $R_J$ with coefficient one. Complete sums converge
on $L^2$ by domination by the first absolute logarithmic moment,
since the cutoff differences are nonnegative.

Write $N_j=J^{1+\alpha}$, so $J/N_j=N_j^{-\gamma}$.
Fix $D$ sufficiently large for the finitely many exponents in each
proof. On the projective circle let $\mu$ be the pushforward of
$|\Om|d\sigma$. Partition into fixed arcs of length less than $1/4$,
then into cells of lengths $2r$ to $4r$, $r=2^{-J/D}$, separating
alternate cells. Each mass $m_I=\mu(I)$ is at most $C_D/N_j$ by
\eqref{gs}. Fix an arc and a parity and group cells by
$C_D a/2<N_j m_I\le C_D a$ with $a=1,1/2,\dots$.
Let $n_j$ count the cells for this $a$ and put $M_j=a n_j/N_j$.
For fixed $C$ and every unit $\omega$,
\begin{equation}\label{moment}
 \sum_{J\ {\rm dyadic}} J^{1+\alpha}
 \mu\{|v\cdot\omega|\le C2^{-J/D}\}\lesssim_{C,D,\alpha}1.
\end{equation}
Indeed, at fixed $v$ the contributing $J$ satisfy
$J\lesssim_{C,D}1+\log(1/|v\cdot\omega|)$. The dyadic sum of
$J^{1+\alpha}$ is bounded by a constant times the largest term.
Integrate in $v$ and use \eqref{gs}. This holds with
$D$ replaced by any fixed positive constant. At $z$ in a selected
cell its mass contributes at least $c_Da$ to the summand with
$\omega=z^\perp$, $C=4$. To keep track of the mass class, denote the selected cells
at depth $j$ by $\mathcal I_j$. Integrating in $z$ against $\mu$
bounds
\[
 \sum_j N_j\sum_{I\in\mathcal I_j}m_I^2\lesssim1.
\]
For fixed $j$ the summand is comparable to
$a^2n_j/N_j=a M_j$. Also $M_j\lesssim\sum_{I\in\mathcal I_j}m_I$.
We obtain
\begin{equation}\label{mass}
 M_j\lesssim1,\qquad \sum_j M_j\lesssim a^{-1}.
\end{equation}
Any representatives $v_{ji}\in I$ are $r$-separated.
The frequency directions are $e_{ji}=v_{ji}^\perp$ modulo sign. In any arc $U$
of length $C2^{-T}$ their count satisfies
\begin{equation}\label{spread}
 \#\{i:v_{ji}\in U\}\lesssim A N_j T^{-1-\alpha},
 \qquad A=1/a,\quad 1\le T\le J/D ,
\end{equation}
since the entire cells lie in an enlarged arc of mass $O(T^{-1-\alpha})$.

Sample independently in each cell with law $\mu|_I/m_I$, taking
$c_i=N_j m_I/(C_D a)$ times the phase of $\Om$ at $v_{ji}$.
The phase is well defined on the projective circle by evenness,
up to $\mu$-null sets. For a directional symbol $m(v)$ the expectation
of $c_i m(v_{ji})$ is $N_j/(C_Da)$ times the integral of $m$ over
that cell against the pushforward of $\Om\,d\sigma$. The contribution
for fixed $j,a$ is therefore $C_D(\log2)\mathbb E U_j$ with
$U_j=aN_j^{-\gamma}R_J$, zero for empty lists. Thus it suffices
to bound the sums for arbitrary simultaneous representatives
and $|c_i|\le1$, with summable bounds in $a$. Minkowski and the
$L^2$ limit above then give the assertion. We need only the upper
half of the interval by duality, since the adjoint kernel is
$\overline{\Om(-v)}$.

For nonempty lists and $2<u<\infty$, $u\ne4$, we have
\begin{equation}\label{singleLp}
 \|R_J\|_{u\to u}\lesssim_u n_j^{\beta(u)} .
\end{equation}
Choose $u_-<u<u_+$ strictly in the same component of
$(2,\infty)\setminus\{4\}$, and take $D$ large enough for both.
In that component $\beta(w)=b-d/w$ with $(b,d)=(1/2,1)$ or
$(1,3)$. For $w=u_\pm$ and $|f|\le\one_E$, Lemma~\ref{rad} gives
\[
 \int |n_j^{-b}R_J f|^w n_j^d\,dx
 \lesssim \mathcal E_J(f)+n_j^{d-bw}|E|\lesssim|E|.
\]
The domain measure is $dx$ and the target measure $n_j^d dx$
is the same at both exponents. The restricted interpolation theorem
\cite{BS,SW59} gives the strong bound at $u$. Returning to $dx$
gives \eqref{singleLp}. If $2\le v<q$ use the power
$\beta_*=\beta(v)<\gamma$ (Plancherel at two), or, at four,
interpolate between two and an exponent just above four to get
$\beta_*<\gamma$. Since $n_j\lesssim N_j/a$,
$\|U_j\|_{v\to v}\lesssim a^{1-\beta_*}N_j^{\beta_*-\gamma}$,
summable in $j,a$. This proves the interior assertion.

\section{A mixed estimate on short squares}\label{sec:mixed}

The short list below has a global $L^2$ estimate. For the long
list we shall have only a bound on the sum of the scalar energies
on each short square, and the list may vary with that square.

\begin{lemma}\label{lem:mixedgood}
Let $n\ge R\gg1$, $\lambda=R^{-1/1000}$, $0<r\le1/10$ and
$\rho=1/\lceil r^{-4}\rceil$. On each unit tile $Q$ take two
lists $b=S,L$ of at most $n$ functions $H_i\in L^2(\R^2)$
bounded by one on the plane. The short list $S$ is fixed with
$\sum_S\|H_i\|_2^2=\mathcal E_S$. Unit directions $w_i$ have
absolute determinants $\ge r$ within lists and $\ge c_*>0$
across lists. Within each list the Fourier supports of any two terms are
at distance $\ge10n\rho^{-7}$.

Subdivide each $Q$ seven times with ratio $\rho$. Use the
scalar majorants $u_i^Q$, squares $W_i=(u_i^Q)^2$ and
averages $b_i(P)$ of Section~\ref{large}. Thus
$|H_i(y_Q+x)|\le u_i^Q(w_i\cdot x)$ for $|x|\le10$, with
$0\le u_i^Q\le1$. Use the list attached to $Q$ throughout
its descendants and normalize by $n$ in
\[
 B_b(Q)=n^{-1}\sum_{i\in b}\int W_i,\qquad
 B_b(P)=n^{-1}\sum_{i\in b} b_i(P)\quad(P\subsetneq Q).
\]
If $\sum_Q B_S(Q)\lesssim\mathcal E_S/n$ and
$B_L(Q)\lesssim R^{-1/2}/n$ on each tile, then
\[
 \left|\left\{x:\min_{b=S,L}\left|\sum_{i\in b}H_i(x)\right|
                     >\lambda n\right\}\right|
 \lesssim_{c_*} R^{-1/8}n^{-3}\mathcal E_S .
\]
\end{lemma}
\begin{proof}
Call the set $G$. At each descendant level, slicing and the
transverse change of variables in \eqref{cross} give
\begin{equation}\label{eq:mixedcross}
 \sum_P |P|B_S(P)\lesssim\mathcal E_S/n,\qquad
 \sum_P |P|B_S(P)B_L(P)\lesssim R^{-1/2}\mathcal E_S/n^2 .
\end{equation}
In fact, on one $Q$ the sum of the products is bounded by
$C c_*^{-1} B_S(Q)B_L(Q)$. For a pair $i,j$ use the
one-dimensional convolutions majorizing $b_i(P),b_j(P)$
in the proof of \eqref{cross}. Their integrals in the two
scalar variables are bounded by $C\int W_i$ and $C\int W_j$,
respectively. After integration in the plane, sum over pairs,
divide by $n^2$, then use the hypotheses on the unit tiles.

Put $k=\lfloor\lambda n/10\rfloor$ and let $q_b(P)$ be the
$k$th largest $b_i(P)$ in list $b$, padding by zeros.
Deleting the first $k-1$ terms (ties broken by index)
costs at most $\lambda n/10$.
Thus for either list
\begin{equation}\label{eq:mixedcheb}
 |G\cap P|\lesssim\frac{|P|}{n\lambda^2}
       \big(\min(B_b(P),q_b(P))+e_b(P)\big).
\end{equation}
Indeed, with $d_P$ the side, use the weight
$\one_{2P}*\Psi_{d_P/n}$ as in Lemma~\ref{one}, taking
$\widehat\Psi$ supported in the unit ball. The weight is
bounded below on $P$ and its frequency radius is
$n/d_P\le n\rho^{-7}$, so cross terms vanish.
The retained diagonal terms on $10P$, divided by $n|P|$,
contribute at most $\min(B_b(P),q_b(P))$, since each retained
$b_i(P)$ is at most $q_b(P)$. For $e_b(P)$ sum the weighted
squares of all terms outside $10P$ and divide by $n|P|$.
There the weight
is $O(n^{-20}(1+|x-y_P|/d_P)^{-5})$ for center $y_P$, so
$e_L(P)\lesssim n^{-20}$ and
$\sum_P |P|e_S(P)\lesssim n^{-20}\mathcal E_S/n$ per level.
The latter uses the fixed short list, since at one level
$\sum_P(1+|x-y_P|/d_P)^{-5}\lesssim1$ uniformly in $x$.

We use Lemma~\ref{count} on a centered unit square for
$\ge k/2$ marks among at most $n$ indices. With interval
length $\rho$ and $h\le R^{-1/20}$ the bound is
\begin{equation}\label{eq:mixedcount}
 C\lambda^{-9} n^{-2} h\sum_i m_i ,
\end{equation}
by splitting into boundedly many short arcs, retaining a fixed
fraction of the marks, and bounding the logarithm by $C/\lambda$.
Indeed on any feasible arc the required number of marks
is $\gtrsim\lambda n$, so $D\lesssim\lambda^{-1}$ in
Lemma~\ref{count}. The smallness condition holds as
$h\le\lambda^{50}$ and $\rho\le r^3$.
Indicators are restricted to $[-2,2]$ and periodized with
period $100$. Erasing cells of length $\rho/8$ with average
above $h/2$ ensures the interval bound, since a $\rho$-interval
meets at most ten cells up to endpoints.

Follow the chain $P_1,\ldots,P_7$ through a point of $G$.
We distinguish a large parent average, a step with small
$q_b$ relative to the opposite parent average, and the case
of repeated growth.
If $B_a(P)>R^{-1/3}$ at a parent, apply \eqref{eq:mixedcheb}
to the opposite list. By \eqref{eq:mixedcross} this costs
$O(\lambda^{-2}R^{1/3-1/2}n^{-3}\mathcal E_S)$, including
long errors since the parents on which we use them have
$B_S(P)>R^{-1/3}$ and hence total area
$O(R^{1/3}\mathcal E_S/n)$.

Otherwise consider a step $P\supset P'$ with
$q_b(P')\le R^{1/4}B_a(P)$ for opposite lists $a,b$.
After deletion on $P'$ at least $k$ remaining terms have
modulus $>\lambda/2$, since otherwise the original sum has
modulus at most $2k+n\lambda/2$. Rescale $P$ to unit size and use
indicators of $u_i^Q>\lambda/2$ in the new scalar coordinates
$t\mapsto w_i\cdot(y_P-y_Q)+d_Pt$ for $i\in b$.
Their means sum to $O(\lambda^{-2}nB_b(P))$ by slicing $10P$.
All indicated marks survive erasure with
$h=C\lambda^{-2}R^{1/4}B_a(P)\le R^{-1/20}$, since the cell
containing each projection lies in central slices of $10P'$
and has average $\lesssim\lambda^{-2}b_i(P')$.
The erasure depends only on $P$. Thus \eqref{eq:mixedcount}
bounds the area of $G$ in all such children by
\[
 C|P|\lambda^{-13}R^{1/4} n^{-1} B_S(P)B_L(P).
\]
By \eqref{eq:mixedcross} this contributes at most
$C\lambda^{-13}R^{-1/4} n^{-3}\mathcal E_S$ over the six
steps. Here $13/1000-1/4<-1/8$, and the previous large-parent
bound uses $2/1000-1/6<-1/8$.

On the remaining chains both reverse inequalities hold at
every step. Alternating lists and using $B_b\ge(k/n)q_b$ gives
\[
 q_S(P_7)>R^{6/4}(k/n)^5 B_S(P_1)\ge R^{4/3}B_S(P_1).
\]
Choose dyadic $d\le q_S(P_7)<2d$. Of the first $k$ short
indices on $P_7$, at least half satisfy both
$b_i(P_7)\ge d$ and $b_i(P_1)\lesssim
\lambda^{-1}R^{-4/3}d$. Put $\ell=\rho^7$ and
\[
 V_i(t)=\ell^{-1}\int_{-20\ell}^{20\ell}W_i(t+s)\,ds .
\]
On $Q$ use indicators of $V_i\ge c d$, with means $m_{i,d}$
before erasure.
These mark every point of $P_7$ for the specified indices by
slicing $10P_7$. They survive erasure with
$h=C\lambda^{-1}R^{-4/3}$, since on their cells
$\int_{\rm cell}V_i\lesssim\rho b_i(P_1)$ by slicing $10P_1$.
Indeed enlarging the cell by $20\ell$ on either side still
keeps it within the central slices of $10P_1$.
Apply \eqref{eq:mixedcount} to the whole final squares, obtaining
area $\lesssim\lambda^{-10}n^{-2}R^{-4/3}\sum_i m_{i,d}$.
Then use \eqref{eq:mixedcheb} on each with main factor
$O(d/(n\lambda^2))$. Since
$\sum_d d m_{i,d}\lesssim\int W_i$ by geometric summation,
the main cost is $O(\lambda^{-12}R^{-4/3}n^{-3}\mathcal E_S)$.
The short errors enter once per final square. This proves the lemma.
\end{proof}

\section{Interaction of two angular scales}\label{sec:pair}

\begin{lemma}\label{lem:pair}
Let $\alpha>1/3$, $J>K$ dyadic integers,
\[
 R=\min(K,J/K),\quad N=J^{1+\alpha},\quad
 n=K^{1+\alpha},\quad X=R^\epsilon .
\]
Use Section~\ref{radsec} with $D$ sufficiently large for
exponent five. At depths $H=J,K$ suppose the two lists lie in
one arc of length $<1/4$, have size $\le C H^{1+\alpha}X$,
separation $\ge2^{-H/D}$, and satisfy
\begin{equation}\label{upperspread}
 \#\{i:e_i\in I\}\le C H^{1+\alpha}X T^{-1-\alpha}
 \qquad(|I|=C_0 2^{-T},\ 1\le T\le H/D)
\end{equation}
for a large absolute $C_0$. For sufficiently small
$\epsilon=\epsilon(\alpha)>0$ and large $R$, if
$|f|\le\one_E$, $|g|\le\one_F$ with $|E|,|F|<\infty$, then
\begin{equation}\label{pairgain}
 |\{|R_J f|>N/X,\ |R_K g|>n/X\}|
 \lesssim X^{-1}(N^{-3}|E|+n^{-3}|F|).
\end{equation}
\end{lemma}
\begin{proof}
Take $p=32+30\alpha$ and $0<\epsilon<1/(1000(p+24))$.
All subsequent lower bounds on $R$ may depend on the fixed
constants, $D,\alpha$ and $\epsilon$. Call the depth $J$ list
long and the depth $K$ list short. Their physical lengths
$2^l$ and $2^m$ may initially occur in either order.
Use $H_l^J,H_m^K$ for
their single-length sums on $f,g$ and $E_l^J,E_m^K$ for the
sums of squared $L^2$ norms of the individual terms. Thus
\begin{equation}\label{enerpair}
 \sum_l E_l^J\lesssim J |E|,\qquad \sum_m E_m^K\lesssim K |F| .
\end{equation}

\smallskip
\noindent\textit{Multiplicity and local density.}
Call $l$ a hit where $|H_l^J|>NX^{-10}$, similarly for
$m$ with $n$. At almost every point of the set in \eqref{pairgain}
both sets of hits are finite. Retain their upper halves.
By Lemma~\ref{radpre}, outside exceptions of measure
$O(X^{-2})(N^{-3}|E|+n^{-3}|F|)$ these halves have sizes at
least $cJ/X^2$ and $cK/X^2$. Henceforth we retain hits only
on the joint level set with these exceptions removed.
Every retained $l$ has $\gtrsim J/X^2$ hits
below $l-c'J/X^2$, and analogously for $m$. Indeed at most
$\lceil c'J/X^2\rceil$ earlier indices can be closer than this,
so it suffices to take $c'$ a small fixed fraction of $c$.

For any square $B$ of side $U$,
\begin{equation}\label{localhit}
 \sum_{2^l\le U}|B\cap\{|H_l^J|>NX^{-10}\}|
 \lesssim X^{92} J N^{-3}|B|.
\end{equation}
Indeed truncate $f$ to $X^{20}B$. Each discarded term is
$O(X^{-30})$ on $B$ since in units of $2^l$ the kernel is a
Schwartz line kernel convolved with a difference of Schwartz
low passes at scales $\le1$. Apply Lemma~\ref{one} at five,
Chebyshev and \eqref{enerpair} to the truncated input, at
cost $C(NX^{-10})^{-5}(NX)^2 J X^{40}|B|$.

For a dyadic square $B$ of side $\ell(B)$ let $A(B)$ denote
the points of $B$ with some retained $l$ satisfying
$2^{l-c'J/X^2}\le\ell(B)$. For any measurable $V$ of finite
measure it follows that
\[
 \left|\bigcup_{B\subset V}A(B)\right|\lesssim X^{94} N^{-3}|V|.
\]
Use half-open squares of one dyadic lattice. Since $|V|<\infty$,
each square in $V$ lies in a maximal one. These are disjoint
and suffice since the length inequality persists on passing
to an ancestor.
Every point counted in $B$ contributes at least $c''J/X^2$
to the counting function integrated in \eqref{localhit}.
This gives the estimate after summation. The short version
costs $\lesssim X^{94} n^{-3}|V|$.

Exclude points with even one retained pair satisfying $m-l>J/X^{10}$.
Indeed on any dyadic square of side $2^{m-3K}$ meeting an
$m$-hit we have $|H_m^K|>nX^{-10}/2$ throughout by Bernstein
and $\|\nabla H_m^K\|_\infty\lesssim nX2^{2K-m}$. These squares
cost $\lesssim X^{52} K n^{-3}|F|$ summed over $m$ by
Lemma~\ref{one} and \eqref{enerpair}. Apply the long density
bound to the union of the squares. Indeed
$J/X^{10}>4K$, so $l<m-3K$ at the points in question.
This gains a factor $C X^{94} N^{-3}$.
At each remaining point let $m_*$ be the largest retained $m$.
All retained $l$ satisfy $l\ge m_*-J/X^{10}$. Dropping those
with $l\le m_*+J/X^{10}$ removes at most $2J/X^{10}+1$, leaving
$\gtrsim J/X^2$ choices of $l$, each paired with
$\gtrsim K/X^2$ choices of $m$.

\smallskip
\noindent\textit{Exceptional sets for fixed $l$.}
Let $P_m$ be a smooth low pass at radius $2^{-m+K/X^{10}}$,
equal to one below and zero above twice that radius.
If $|P_m H_l^J|>NX^{-10}/2$ for some retained $m$,
the dyadic square through the point
of side $2^{m-\lceil K/X^{10}\rceil}$ lies in
$\{\mathcal M H_l^J>cNX^{-10}\}$ by Schwartz decay.
Since $\lceil K/X^{10}\rceil<c'K/X^2$, by the short
density bound, the maximal inequality at five and
Lemma~\ref{one}, this costs $\lesssim X^{146} n^{-3}N^{-3}E_l^J$
for the union over $m$. Otherwise the high part
$(1-P_m)H_l^J$ exceeds half the threshold in modulus, forcing
\begin{equation}\label{lengthwindow}
 J/X^{10}<l-m\le3J
\end{equation}
by frequency support.

Tile by dyadic $Q$ of side $2^l$, write $x=y_Q+2^l z$ about
their centers, and for $g_{i,m}=(1-P_m)T_{i,l}f$ put
\[
 u_i^Q(t)=\one_{|t|\le20}
 \sup_{m\in\Z,\ |s|\le10}|g_{i,m}(y_Q+2^l(t e_i+s e_i^\perp))|,
 \qquad W_i=(u_i^Q)^2 .
\]
These are uniformly bounded and
\begin{equation}\label{longprofile}
 \sum_Q 2^{2l}\sum_i\int W_i\lesssim E_l^J .
\end{equation}
Indeed reproduce in the transverse variable as in
Lemma~\ref{one}, moving the supremum inside the absolute
convolution. Writing $h_i=T_{i,l}f$ and $h_i^*=\sup_m|g_{i,m}|$,
Cauchy--Schwarz in that convolution yields
\[
 \int W_i\lesssim 2^{-2l}
 \int (1+2^{-l}|x-y_Q|)^{-10}|h_i^*(x)|^2\,dx .
\]
The weights have bounded sum over $Q$. Now use
$h_i^*\le |h_i|+C\mathcal M h_i$ and the $L^2$ maximal inequality.
Taking the supremum here allows a single scalar exceptional
set for all $m$ at fixed $l$.

Put
\begin{align*}
 T_L&=J/X^{20},&\sigma&=2^{-\lceil T_L\rceil},&B&=R^{1/10}/N,\\
 T_S&=K/X^{30},&r_*&=2^{-T_S},&A_0&=R^{-1/2}/n .
\end{align*}
For large $R$, $1\le T_S\le K/D$ and $1\le T_L/5\le J/D$.
Take scalar averages of $W_i$ centered at $e_i\cdot z$.
Exclude points with at least $NX^{-30}$ averages at radius
$100\sigma$ above $B$. Throughout each dyadic subsquare
of relative side $\sigma$ meeting them, the same averages
at radius $110\sigma$ exceed $B/2$. Integrating by slicing
and using \eqref{longprofile}, their union costs
$\lesssim X^{30} (NB)^{-1} E_l^J$. As
$\lceil T_L\rceil<c'J/X^2$, the long density bound therefore
charges $\lesssim X^{124} R^{-1/10} N^{-3}E_l^J$ for retained $l$.

Among points outside the last exceptional set, next
exclude those where for some retained $m$ in
\eqref{lengthwindow} at least $NX^{-26}$ indices have averages
above $A_0$ at possibly different radii in
$[2^{m-l}r_*,\sigma]$. We claim the dyadic squares of side
$2^{m-\lceil T_S\rceil}$ through points excluded in this second
step have union $V_l$ over all $m,Q$ satisfying
\begin{equation}\label{badcover}
 |V_l|\lesssim X^{146+60\alpha} N^{-2} B A_0^{-2} E_l^J .
\end{equation}
All these dyadic squares lie in their respective $Q$, by
\eqref{lengthwindow} and nesting. In each normalized $Q$ use
scalar indicators on $[-2,2]$ of
the centered maximal function of $W_i$ at radii $\le3\sigma$
exceeding $A_0/3$, extended with period $100$.
Their means are $\lesssim A_0^{-1}\int W_i$. Erase cells
of length $\sigma/8$ with average above $C B/A_0$.
At least half the indicated indices have average
$\le B$ at radius $100\sigma$ at the excluded point.
Each marks the entire dyadic square, since the projection
displacement is at most $\sqrt2\,2^{m-l}r_*$ and tripling the
radius suffices.
Their cells survive by weak type $(1,1)$ applied to $W_i$
restricted to the coarse interval, which contains all the
intervals tested on those cells. In fact the resulting
maximal set on one cell has length at most
$C A_0^{-1}(200\sigma B)$, whereas the cell length is
$\sigma/8$. This deletion is independent of $m$ and of the
point witnessing the exception.

By \eqref{upperspread} at $T=T_L/5$, greedy coloring gives
$O(X^{21+20\alpha})$ classes with determinant separation
$r'=2^{-T_L/5}$. Some color has at least
$k=\lfloor N X^{-48-20\alpha}\rfloor\ge2$ marks.
Apply Lemma~\ref{count} to each feasible color, using
$\sigma\le(r')^3$ and interval bound
$h\lesssim B/A_0\le R^{-2/5-\alpha}$. The smallness condition
holds since $NX/k\lesssim X^{49+20\alpha}$.
For a color of size $s\ge k$ the factor $D$ in
Lemma~\ref{count} is $\lesssim s/k\lesssim NX/k$.
Bounding the sixth power of the logarithm by $C_\alpha X$
and summing the means over disjoint colors gives
\begin{align*}
 2^{-2l}|V_l\cap Q|
 &\lesssim X^2 N k^{-3}(B/A_0) A_0^{-1}\sum_i\int W_i\\
 &\lesssim X^{146+60\alpha} N^{-2}B A_0^{-2}\sum_i\int W_i .
\end{align*}
Multiply by $2^{2l}$ and use \eqref{longprofile} to obtain
\eqref{badcover}.
As $\lceil T_S\rceil<c'K/X^2$, the short density bound
on this union costs at most
\[
 C X^{240+60\alpha} R^{11/10} n^{-1} N^{-3} E_l^J .
\]

\smallskip
\noindent\textit{The remaining pairs.}
Fix $l,m$ in \eqref{lengthwindow} and denote by $G_{l,m}$
the remaining points with this retained pair. In a common slope chart
$[-1/2,1/2]$ cut each ordered list into consecutive groups of
$\lfloor NX^{-12}\rfloor$ and $\lfloor nX^{-12}\rfloor$
entries respectively, dropping remainders. At each point of
$G_{l,m}$ at least ten groups
on each side give sums exceeding $NX^{-24}$ and $nX^{-24}$
in modulus, using $g_{i,m}$ on the long side. Otherwise the
uniform individual bounds and $O(X^{13})$ groups contradict
the thresholds.

Write $\tau_i$ for the slopes. Take a shortest slope
interval $[a-d,a+d]$ among the qualifying groups.
For depth $H$ write $M=H^{1+\alpha}$. By \eqref{upperspread}
at $T_S$, for any interval $I$ of slopes of length $10r_*$,
\[
 \#\{i:\tau_i\in I\}
 \lesssim MX T_S^{-1-\alpha}=M X^{p-1}/n=o(MX^{-12}),
\]
since $n\ge R^{1+\alpha}$. Thus $d\ge r_*$ at either depth.
An opposite qualifying interval misses $[a-3d,a+3d]$, since
at most five disjoint intervals of length $\ge2d$ meet it.
There are $O(X^{26})$ choices. For each use
\[
 D_1=\begin{pmatrix}d&0\\-a&1\end{pmatrix},\qquad
 x=2^m D_1^T y,\qquad w_i=D_1 e_i/|D_1 e_i| .
\]
The singular values are comparable to $1,d$ and the opposite
determinants are bounded below as in Lemma~\ref{one}.

Tile $y$ by unit squares. Each image meets boundedly many
$Q$ by \eqref{lengthwindow}. Enumerate these and handle each
position separately, using an empty long list on tiles without
a qualifying point in the chosen $Q$. Write $z_0$ for the image center
in $Q$ coordinates and $b_i=2^{m-l}|D_1 e_i|$.
For long terms use the scalar majorants
\[
 \one_{|t|\le20}u_i^Q(e_i\cdot z_0+b_i t).
\]
Indeed, for an offset $y'$ from the tile center with $|y'|\le10$,
the long normalized offset is $2^{m-l}D_1^T y'$, of norm $o(1)$
and with $e_i$-component $b_i w_i\cdot y'$. Thus the transverse
variable falls within the supremum defining $u_i^Q$.
At the qualifying point
$|e_i\cdot(z-z_0)|\le b_i$ and
$40b_i\in[2^{m-l}r_*,\sigma]$. Hence all but $NX^{-26}$
majorants have squared $L^2$ norm $\le80 A_0$, by changing
variables and enlarging the interval of integration to the
one centered at the qualifying projection with radius $40b_i$.
Set the long terms
whose fixed tile majorants exceed this energy bound identically
zero on the plane. A single qualifying point bounds their number,
so at every qualifying point in this intersection the long group
sum still exceeds $NX^{-24}/2$ in modulus. This deletion preserves the support condition in
frequency, since each tile uses a subset of whole functions.

A frequency $\xi$ becomes $\eta=2^mD_1\xi$. Its distance
to the transformed line $\R w_i$ is at most
$2^m\|D_1\|\operatorname{dist}(\xi,\R e_i)$, uniformly bounded
on the corresponding strip at either length. Short majorants
from Lemma~\ref{one} therefore meet the summed energy condition
of Lemma~\ref{lem:mixedgood}. Normalize uniformly to bound all
functions and majorants by one.

At depth $H$ assign consecutive indices of the chosen group cyclically to
$\lceil MX^p/n\rceil$ colors. Each color has at most $n$
indices and original separation $\gtrsim r_*$, since
\eqref{upperspread} at $T_S$ bounds the local count by
$C M X^{p-1}/n$. Transformed determinants within colors
are $\gtrsim d r_*$, by the determinant formula. Use $r=r_*^4$
in Lemma~\ref{lem:mixedgood}. For every long color on every
tile the sum of the squared $L^2$ norms of the scalar
majorants in the new coordinates is at most
$80n A_0=80R^{-1/2}$, as required.
Transformed frequency radii are $\gtrsim d\,2^{K/X^{10}}$
by the high pass and short annulus. With bounded widths the
distance between supports within each color is thus
$\gtrsim r d\,2^{K/X^{10}}\gg n\rho^{-7}$ with
$\rho=1/\lceil r^{-4}\rceil$, since $K/X^{10}$
dominates $T_S+\log K$.

Since $(p+24)\epsilon<1/1000$, colors whose sums have modulus
$\le nR^{-1/1000}$ contribute $o(MX^{-24})$ in total.
Since one color contributes at most $n$, at least one short
color and $\gtrsim NX^{-24}/n$ long colors exceed that threshold.
Apply Lemma~\ref{lem:mixedgood} to each color pair and divide by
this multiplicity. For each fixed long color the summed short
energy in the $y$ variables is
$\lesssim(2^{2m}d)^{-1}E_m^K$, since the short colors partition
a subset independent of the tile. The factor $2^{2m}d$ in the
return to $x$ cancels this Jacobian. The number of long colors
divided by the multiplicity is $\lesssim X^{p+24}$. Including
all choices, the measure at fixed $l,m$ is therefore
\begin{equation}\label{goodcost}
 |G_{l,m}|\lesssim X^{p+50} R^{-1/8} n^{-3} E_m^K .
\end{equation}

If at least half the retained $l$ incur an exception for that $l$, sum
those bounds and divide by $\gtrsim J/X^2$. Otherwise sum
\eqref{goodcost} over $\le3J$ choices of $l$ per $m$ and
divide by $\gtrsim JK/X^4$. By \eqref{enerpair} the total
coefficient of $N^{-3}|E|+n^{-3}|F|$ is bounded by
\[
 C X^{-2}+C X^{242+60\alpha}
 (K N^{-3}+n^{-3}+R^{-1/10}+R^{11/10}/n+R^{-1/8}).
\]
Since $n\ge R^{1+\alpha}$ with $\alpha>1/3$ and
$(243+60\alpha)\epsilon<1/10$, this proves \eqref{pairgain}.
\end{proof}

\section{Summation for \texorpdfstring{$\alpha>1/3$}{alpha above 1/3}}\label{upperend}
Fix the arc, parity, $a$ and representatives of Section~\ref{last}.
Let $4<u_-<q=3(1+\alpha)<u_+$. Choose $D$ large enough for
$u_\pm,q$ in \eqref{singleLp} and for five in Lemma~\ref{lem:pair}.
For $u=u_\pm,q$, use $u\beta(u)=u-3$ and
$a^u N_i^{-\gamma u} n_i^{u-3}=a^3 M_i^{u-3}2^{i(u-q)}$ to obtain
\begin{equation}\label{crude}
 \|U_i g\|_u^u\lesssim a^3 M_i^{u-3}2^{i(u-q)}\|g\|_u^u .
\end{equation}
For $j>k\ge1$ put $R=2^{\min(k,j-k)}$. We claim that for some
$\delta>0$,
\begin{equation}\label{decay}
 \|\min(|U_j f|,|U_k f|)\|_q^q\lesssim R^{-\delta}\|f\|_q^q .
\end{equation}
Take $\epsilon$ as in \eqref{pairgain}. By \eqref{crude} at $u=q$
and $M_i\lesssim1$ we need only large $R$ and $a\ge R^{-\epsilon}$.
Then $n_i=M_i N_i/a\lesssim X N_i$ for $X=R^\epsilon$, and
\eqref{spread} gives \eqref{upperspread} after rotation by $\pi/2$.

Write $f=\sum_t 2^t f_t$ with $|f_t|\le\one_{E_t}$,
$E_t=\{2^{t-1}<|f|\le2^t\}$, $e_t=2^{tq}|E_t|$. First take
finite sums. For $i=j,k$, if $|U_i f|>2^h$, then for some $t$
\[
 |U_i f_t|>c_\sigma 2^{h-t-\sigma|d|},\qquad d=t+i-h ,
\]
where $0<u_\pm\sigma<|u_\pm-q|/2$ and
$c_\sigma\sum_d 2^{-\sigma|d|}<1$. By \eqref{crude} the
measure of the last event times $2^{qh}$ is
$\lesssim 2^{(u-q)d+u\sigma|d|} e_t\lesssim 2^{-c|d|}e_t$,
using $u_-$ for $d\ge0$ and $u_+$ otherwise. Summing over $h$ and $|d|>L=\kappa\log_2 R$ for $\kappa>0$ costs
$O(R^{-c\kappa}\sum_t e_t)$. For $|d|\le L$ we have
$|R_{2^i}f_t|>c_\sigma a^{-1}N_i 2^{-d-\sigma|d|}\ge N_i/X$
if $(1+\sigma)\kappa<\epsilon$. For two such indices
$t=h-j+d$, $t'=h-k+d'$, \eqref{pairgain} bounds $2^{qh}$
times the intersection measure by
$C X^{-1}(2^{-qd}e_t+2^{-qd'}e_{t'})$, since $N_i^3=2^{iq}$.
Sum over $h$ first, then over $d,d'$. Taking $q\kappa<\epsilon/2$
absorbs the cost $(1+L)^2 2^{qL}$. This proves \eqref{decay} by
dyadic integration and density.

For finitely many $z_j\ge0$ and any $\eta>0$ we have
\[
 (\textstyle\sum_j z_j)^q\lesssim_\eta B^q+H,\qquad
 B=\max_j z_j,\qquad H=\sum_{j>k}R^\eta\min(z_j,z_k)^q .
\] Indeed for $0<t<B$ let $j$
be the largest index with $z_j>t$. The number $m$ of earlier
indices above $t$ satisfies
$m^{q+1}\le(\sum_{k<j}R^{-\eta/q})^q H/t^q\lesssim H/t^q$
by H\"older, since each value of $\min(k,j-k)$ occurs at most twice.
Integrating $1+m$ up to $B$ now gives
$\sum_j z_j\lesssim B+H^{1/(q+1)}B^{1/(q+1)}$.
Raise to power $q$ and use Young's inequality.

Apply this to $z_j=|U_j f|$. Use \eqref{decay} to power $\tau$
and \eqref{crude} at $j$ to power $1-\tau$, choosing
$0<\tau<1$ with $\min(q-3,3)(1-\tau)>1$ and $0<\eta<\tau\delta$.
The choice is possible since $q-3=3\alpha>1$. In detail,
\[
 \int H\lesssim a^{3(1-\tau)}\|f\|_q^q
 \sum_j M_j^{(q-3)(1-\tau)}
 \sum_{k<j}2^{-(\tau\delta-\eta)\min(k,j-k)}.
\]
The inner sum is uniformly bounded. In the outer sum use
\eqref{mass}, which gives $\sum_j M_j^b\lesssim_b a^{-1}$
for every $b\ge1$. The maximum has integral
$\int B^q\le\sum_j\|U_j f\|_q^q\lesssim a^2\|f\|_q^q$.
Together these estimates give
\[
 \left\|\sum_j|U_j f|\right\|_q^q\lesssim
 a^{3(1-\tau)-1}\|f\|_q^q .
\]
The bound is uniform in the finite set of indices. Take the
expectation over the representatives simultaneously at all
these scales and use
$\|\sum_j|\mathbb E U_j f|\|_q\le
\mathbb E\|\sum_j |U_j f|\|_q$.
The norms are summable in dyadic $a$ since $3(1-\tau)>1$.
Section~\ref{last} now gives the endpoint and its dual.

\section{Shifted pairings below the fourth power}\label{disksection}
In Sections~\ref{disksection}--\ref{mixsum} assume $0<\alpha<1/3$, so
$2<q<4$ and $\gamma=1/2-1/q$. We work with fixed representatives,
one arc, one parity and one mass class $a=1/A$.
At depth $J=2^j$ the norm of $R_J/\sqrt{n_j}$ on $L^q$ is
$O(n_j^{-1/q})$ by \eqref{singleLp}. This suggests comparing
an input level of measure $2^{-t}$ with a test level of measure
comparable to $2^{-t}/n_j$. The shift $\ell$ in \eqref{pairing}
allows a further factor $2^{-\ell}$ in this comparison. Lemma~\ref{centr} will control the nonpositive
shifts. For positive shifts we combine it in Section~\ref{mixsum}
with Propositions~\ref{prop:synth} and~\ref{refinedfour}.

\subsection{Grouping by cardinality}\label{sec:schurapp}
Select the nonempty lists with $M\le n_j/N_j<2M$ for a fixed
dyadic $M$. Write $P=A^2/M$. Each selected list has
$M_j\ge aM$, so \eqref{mass} gives $M\lesssim A$ and at most
$C/(a^2M)=CP$ such depths. Also
\begin{equation}\label{schuridentity}
 P\gtrsim A\ge1,\qquad aM^\gamma=A^{-2/q}P^{-\gamma}.
\end{equation}
Let $Z\ge C_D(2+A+P)$ be a fixed power of this last base, specified
in Section~\ref{mixsum}. We may assume $J,n_j\ge Z^{C_*}$ and
$J/K\ge Z^{C_*}$ for $J>K$ in the selected family, for any fixed
sufficiently large $C_*$. Indeed omit $J\le Z^{C_*+10}$ at total
cost $O(a M^\gamma\log Z)$ by \eqref{singleLp}, then separate $j$
modulo $\lceil(C_*+10)\log_2 Z\rceil$. We have
$1/Z\le A^2/P=M\lesssim A\le Z$ and
$M J^{1+\alpha}\le n_j<2M J^{1+\alpha}$, so the remaining counts
satisfy $Z^{C_*}\le n_j\le J^3$. We work in one residue class
until Section~\ref{mixsum}.

Write $\mathcal E_j$ for $\mathcal E_J$ with all coefficients one.
The symbols of $R_J$ at each depth are supported on disjoint cones
of aperture $C2^{-J}$ about the frequency directions. For a fixed
$\xi\ne0$, each contributing cell lies within $C2^{-J/D}$ of the
direction perpendicular to $\xi$. Each such cell costs at least
$c_Da$ in \eqref{moment}, since $N_j m_I>C_Da/2$.
Thus at most $C_D A$ depths contribute, even for a fixed
enlargement of the cones. Within each depth, at most $J+O(1)$
integers $l$ contribute at $\xi$, since $G(2^l\xi)\ne0$ requires
$2^{J-1-l}\le|\xi|\le 2^{2J-l}$. The factor $1/J$ in the energy
cancels this multiplicity. Plancherel gives
\begin{equation}\label{schurrows}
 \sum_j\mathcal E_j(f)\lesssim A\|f\|_2^2,\qquad
 \mathcal E_j(f)\lesssim\|f\|_2^2 .
\end{equation}

\subsection{A reduction to level sets}
Use the pairing $\langle f,g\rangle=\int f\overline{g}$.
For unit $L^q$ and $L^{q'}$ inputs let
\[
 E_t=\{2^{t-1}<|f|^q\le2^t\},\qquad
 F_h=\{2^{h-1}<|g|^{q'}\le2^h\}.
\]
Write $f=\sum_t2^{t/q}v_t$, $g=\sum_h2^{h/q'}w_h$, where
$v_t=2^{-t/q}f\one_{E_t}$ and $w_h=2^{-h/q'}g\one_{F_h}$.
Thus $|v_t|\le\one_{E_t}$, $|w_h|\le\one_{F_h}$ and the sums of
$e_t=2^t|E_t|$ and $f_h=2^h|F_h|$ are at most two.
By \eqref{singleLp} and finiteness of the family it suffices to
prove uniform bounds with finitely many levels. Define
\[
 d_j^*=\lfloor\log_2 n_j\rfloor,\qquad
 \omega_j=\tfrac12(2^{d_j^*}/(M N_j))^\gamma,\qquad
 a_t=2^{t/2}v_t,\quad b_h=2^{h/2}w_h .
\]
Here $0<\omega_j\le2^{\gamma-1}<1$. The inputs to the
pairing are now $\sum_t2^{-\gamma t}a_t$ and
$\sum_h2^{\gamma h}b_h$. Since $h-t=d_j^*+\ell$ gives
$2^{\gamma(h-t)} N_j^{-\gamma}=2M^\gamma\omega_j 2^{\gamma\ell}$,
\begin{align}
 \left\langle\sum_j U_j f,g\right\rangle
 &=2aM^\gamma\sum_{\ell\in\Z}2^{\gamma\ell}\mathcal B_\ell,\notag\\
 \mathcal B_\ell
 &=\sum_{j,t}\langle\omega_j R_J a_t,b_{t+d_j^*+\ell}\rangle .
 \label{pairing}
\end{align}
Fix $q<u<4$ and put $\beta=1/2-1/u$. Choose $D$ large
enough for \eqref{singleLp} at $q,u$.
The individual pairings with $h=t+d_j^*+\ell$ satisfy
\[
 \begin{aligned}
 \big|\langle\omega_j R_J a_t,b_h\rangle\big|
 &\lesssim_u n_j^\beta \|a_t\|_u\|b_h\|_{u'}\\
 &\le n_j^\beta 2^{\beta(t-h)} e_t^{1/u} f_h^{1-1/u}
 \lesssim 2^{-\beta\ell}e_t^{1/u}f_h^{1-1/u}.
 \end{aligned}
\]
This bound holds also when the directional coefficients are
replaced by arbitrary constants of modulus at most two.
For each $j$ the map $t\mapsto h$ is a translation, so H\"older
in $t$ gives $\sum_t e_t^{1/u}f_{t+d_j^*+\ell}^{1-1/u}\le2$.
Summing over any subfamily of the $O(P)$ depths gives
\begin{equation}\label{schurtail}
 |\mathcal B_\ell|\lesssim_u P\,2^{-\beta\ell}.
\end{equation}

\begin{lemma}\label{centr}
For every integer $\ell$ we have
\begin{equation}\label{schurcentral}
 |\mathcal B_\ell|\lesssim_u(\log Z+\max(0,-\ell))\sqrt A .
\end{equation}
\end{lemma}
\begin{proof}
We use the disk automorphisms of the Schur algorithm
\cite{Schur}. We give the recursion because we need the dependence
of each factor on the earlier data. If $0\le k_1<\cdots<k_m$
are integers, $|r_i|\le1$ and $\sum_i|r_i|^2\le B$, $B\ge1$,
there are analytic factors $b^{(i)}(z)$ depending only on the
earlier $r_s$ (and fixed $B$ and degrees), such that
\[
 b^{(i)}(0)=1,\quad |b^{(i)}(z)|\le2,\quad
 \left|\sum_i z^{k_i}r_i b^{(i)}(z)\right|\le6\sqrt B
 \qquad (|z|\le1).
\]
In fact start with $p_0=1$, $F_1(z,w)=z^{k_1}w$, and set
\[
 \lambda_i=\frac{r_i}{4\sqrt B\,p_{i-1}},\quad
 p_i=p_{i-1}(1-|\lambda_i|^2),\quad
 F_{i+1}(z,w)=F_i\left(z,\frac{\lambda_i+z^{k_{i+1}-k_i}w}
 {1+\overline{\lambda_i} z^{k_{i+1}-k_i}w}\right)
\]
with any $k_{m+1}>k_m$. While $p_{i-1}\ge1/2$ one has
$|\lambda_i|^2\le |r_i|^2/(4B)$, so induction gives
$p_i\ge1-\sum_{s\le i}|\lambda_s|^2\ge3/4$. Each $F_i$ maps the bidisk into the disk and is analytic
near its closure. By the chain rule
$\partial_w F_i(z,0)=z^{k_i}p_{i-1}b^{(i)}(z)$ with
$b^{(i)}(0)=1$ since the successive degree gaps are positive.
In detail, each intervening multiplication supplies the full
power $z^{k_{s+1}-k_s}$, and the disk map following it has
derivative $1-|\lambda_s|^2$ at zero. Cauchy's coefficient
estimate in $w$ gives $|b^{(i)}|\le1/p_{i-1}$ on $|z|=1$,
hence throughout the disk. It also gives
\[
 \left|F_{i+1}(z,0)-F_i(z,0)
       -\frac{r_i z^{k_i}}{4\sqrt B}b^{(i)}(z)\right|
 \le \sum_{d\ge2}|\lambda_i|^d\le 2|\lambda_i|^2
\]
since $F_{i+1}(z,0)=F_i(z,\lambda_i)$. Telescoping from
$F_1(z,0)=0$ proves the sum bound. On $|z|=1$ the factors are Lipschitz in
the earlier data, with constant $C^i$ in the supremum metric.
Indeed the recursion for $p_s,\lambda_s$ and each fractional map
on the disk have uniformly bounded first derivatives in their
variables, since the denominators are bounded away from zero.
Compose these bounds and use Cauchy's formula on $|w|=1/2$ for
the derivative.

Partition the indices by $d_j^*$ modulo
$L=\lceil(4/\beta)\log_2 Z\rceil+\max(0,-\ell)$.
In one part enumerate in increasing order, writing $J_i=2^{j_i}$
and $d_{j_i}^*=d_*+Lk_i$, $0\le d_*<L$. The degrees $k_i$ increase strictly
by the depth separation and the common count ratio.
Let $m_i$ be the symbol of $\omega_{j_i}R_{J_i}$. Use as disk data
\[
 r_i(\xi)=\frac{\omega_{j_i}}{J_i}
    \sum_s c_{is}\sum_{\nu=J_i}^{2J_i-1}
                \phi(2^\nu v_{is}\cdot \xi/|\xi|).
\]
The symbol $m_i$ has the same expression with each cutoff replaced by
\[
 \sum_{k\in\Z}\chi(2^{-k}|\xi|)
                  \phi(2^{\nu-k}v_{is}\cdot\xi),
\]
by the substitution $k=\nu-l$. Both symbols have modulus at most one
by disjointness and $\sum_k\chi(2^{-k}|\xi|)=1$. On the support of
$\chi(2^{-k}|\xi|)$ the change can affect only those $\nu$ with
$2^\nu|v_{is}\cdot\xi|/|\xi|\in[1/4,4]$.
There are $O(1)$ such terms for the one possible direction.
Hence $\|m_i-r_i\|_\infty\lesssim J_i^{-1}$. The support count
preceding \eqref{schurrows} gives $\sum_i|r_i(\xi)|^2\le C_D A$,
so we may use $B=C_D A$ independent of $\xi$.

For the summand $m_{is}$ of $m_i$ in direction $s$, evaluate the
factor at its central frequency direction $e_{is}=v_{is}^\perp$.
This gives
\begin{equation}\label{frozen}
 \sup_{|z|=1}\left|\sum_{i,s}z^{d_{j_i}^*}
 m_{is}(\xi)b^{(i)}(z^L,e_{is})\right|\lesssim\sqrt A .
\end{equation}
Indeed, use the disk estimate with argument $z^L$ and multiply
by $z^{d_*}$. Replacing the outer $r_i$ by $m_i$ while keeping
the factors evaluated on the original data costs
$O(\sum_i J_i^{-1})$. The earlier data are even and have angular
Lipschitz constants at most $C2^{2J_i/32}$,
since at most one directional summand has nonzero derivative
and $J_s\le J_i/32$ for $s<i$. On the cone, freezing therefore costs at most
$C^i2^{2J_i/32-J_i}$ per depth, a summable error since
$i\le 1+\log_2 J_i$. This argument requires only pointwise control
of the symbol.

Multiply the sum in \eqref{frozen} by $z^\ell\sum_t z^t\widehat a_t$
and pair against $\sum_h z^h\widehat b_h$ in frequency and normalized
circle measure. By Plancherel the two polynomials have squared
$L^2$ norms at most $\sum_t e_t$ and $\sum_h f_h$, respectively,
so the pairing is bounded by $C\sqrt A$. Writing
$b^{(i)}(w,e_{is})=\sum_{\nu\ge0} b_{is,\nu}w^\nu$,
circle integration selects precisely
\[
 h=t+d_{j_i}^*+\ell+L\nu .
\]
The terms with $\nu=0$ give the desired portion of $\mathcal B_\ell$.
Only finitely many orders enter. After freezing, each coefficient
$b_{is,\nu}$ is independent of $\xi$ and has modulus at most two
by Cauchy's estimate.
Consequently \eqref{schurtail} applies to each order separately.
Since $\ell+L\ge(4/\beta)\log_2 Z$, the total error is
$\lesssim_u P\sum_{\nu\ge1}2^{-\beta(\ell+L\nu)}
\lesssim_u P Z^{-4}\lesssim1$.
Summing over the $L$ parts proves the lemma.
\end{proof}

\section{A reference length for later depths}\label{sec:anchor}
Consider finitely many depths $J=2^j$ with $n_j$ directions.
For $|f_j|\le\one_{E_j}$, $|E_j|<\infty$, put
\[
 h_{j,l}=H_l^J f_j,\quad W_j=R_Jf_j/\sqrt{n_j},\quad
 \mathcal F=\sum_j |E_j|/n_j,\quad
 \mathcal D=\sum_j\mathcal E_j(f_j)/n_j ,
\]
where $\mathcal E_j$ denotes the energy at $J$ with coefficients one.
Take $Z$ large. Require $n_j,J\ge Z^{C_*}$ at each depth
and $J/K\ge Z^{C_*}$ whenever $J>K$. Assume $n_j\le J^{C_2}$
and $\sum_j n_j^{-1}\lesssim Z^{-cC_*}$ for fixed $C_2,c>0$.
The latter holds with $c=1/2$ for polynomially many lists in $Z$.
Choose $C_*$ after all other powers. Use Lemma~\ref{primarylower}
at fixed $2<u<v<4$, $D_0=12$, $M=500$, calling its exponents
$A_0,B_0$. Take $D$ large also for exponent three.

At a point where such an index exists, let $j_0$ be the least index with $|W_{j_0}|>Z^{-10}$
and write $K_0=2^{j_0}$, $n_0=n_{j_0}$. By \eqref{radlower},
outside a set of measure $O(Z^{-500}\mathcal F)$ there are at
least $c'K_0 Z^{-12-A_0}$ primary hits $m_0$, each satisfying
\begin{equation}\label{anchorhits}
 |h_{j_0,m_0}|>\lambda_0:=\sqrt{n_0}Z^{-A_0},\qquad
 \#\{m\le m_0:|h_{j_0,m}|>\lambda_0\}\ge K_0Z^{-B_0}.
\end{equation}
Fix dyadic $\tau_0\in[Z^{-100}/2,Z^{-100}]$. We claim that,
except on a set of measure $O(Z^{-150}\mathcal D+Z^{-500}\mathcal F)$,
one can choose such an $m_0$ so that for every $j>j_0$,
\begin{equation}\label{anchorreduction}
 \left|W_j-\frac1{J\sqrt{n_j}}
 \sum_{m_0+\tau_0J\le l<m_0+4J} h_{j,l}\right|\le Z^{-10}.
\end{equation}

\begin{proof}
For any square $Q$ of side $R$ and $I\subset\{l:2^l\le R\}$,
\begin{align}
 \sum_{2^l\le R}\int_Q\Big(|h_{j,l}|^2+\sum_i |T_{i,l}^J f_j|^2\Big)
     &\lesssim J|Q|,\label{anchorloc}\\
 \int_Q\left|J^{-1}\sum_{l\in I} h_{j,l}\right|^2
     &\lesssim |Q|.\label{anchorsigned}
\end{align}
For input on $5Q$ apply Plancherel as in Section~\ref{radsec}.
The normalized sum over any fixed $I$ has symbol bounded by a
constant, by the $O(J)$ overlap in $l$ and disjointness in $i$.
For the exterior input cover $Q$ by $O((R/2^l)^2)$ tiles of
side $2^l$. The right side of \eqref{locR} on each tile with
exponent eight is at most
\[
 C2^{2l}\int_{|y|\gtrsim R2^{-l}}(1+|y|)^{-8}\,dy
 \lesssim 2^{2l}(2^l/R)^6 .
\]
Sum over the tiles and then add these bounds in $l$, or their
square roots for \eqref{anchorsigned}. The sums over infinite
fixed $I$ converge in $L^2$ by the same frequency overlap.
Consequently, even for variable $m_0$ with $2^{m_0}\le R$,
the count in \eqref{anchorhits} forces
$\sum_{2^m\le R}|h_{j_0,m}|^2\ge K_0Z^{-B_0}\lambda_0^2$.
By \eqref{anchorloc} these points at fixed $j_0$ occupy a fraction at most
\begin{equation}\label{anchordensity}
 C Z^{2A_0+B_0}/n_0 .
\end{equation}

\smallskip\noindent\textit{Uniform control of low frequencies.}
Fix $S_j\ge0$ with $\|S_j\|_1\lesssim Z^{C_4}|E_j|/n_j$.
For each $j_0<j$, consider witnesses \eqref{anchorhits} in dyadic
squares of side at least $2^{m_0}$ contained in
$\{\mathcal M S_j\ge Z^{-C_5}\}$. Use the maximal dyadic squares
in this set, which has finite measure by weak type $(1,1)$.
The side constraint persists, so \eqref{anchordensity} bounds
the measure of the witnesses by
\begin{equation}\label{anchorslowcost}
 C Z^{2A_0+B_0+C_4+C_5}n_0^{-1}|E_j|/n_j .
\end{equation}
Summing over $j_0<j$ and $j$ costs $O(Z^{-500}\mathcal F)$
provided $cC_*\ge500+2A_0+B_0+C_4+C_5$.
For any fixed $C_6>0$ take $C_5=2C_6+1$. Then
simultaneously for all witnesses outside this exception
\begin{equation}\label{anchorlow}
 |P_t V(x)|\le Z^{-C_6}\qquad(t\ge2^{m_0},\quad |V|^2\le C S_j).
\end{equation}
Here $P_t$ denotes convolution at physical scale $t$ with uniform
Schwartz bounds. Indeed for every $|x-y|\le 2t$, Cauchy--Schwarz
and kernel decay give
\[
 |P_tV(x)|^2\lesssim \sum_{d\ge0}2^{-4d} t^{-2}
 \int_{|y-z|\le 4\cdot2^dt} S_j(z)\,dz
 \lesssim \mathcal M S_j(y).
\]
A violation therefore places the entire dyadic square through
$x$ of side $2^{\lfloor\log_2t\rfloor}$ in the preceding level set
when $Z$ is large. This supplies one exceptional set for all
$t,V$ with the given common envelope.

By Plancherel one may use
$S_j=|W_j|^2+(Jn_j)^{-1}\sum_l|h_{j,l}|^2$.
This controls $W_j$ and every $(J\sqrt{n_j})^{-1}\sum_{l\in I}\eta_l h_{j,l}$
with $\# I\le4J+2$ and measurable $|\eta_l|\le1$, by Cauchy--Schwarz.
Other masked pieces are allowed with any common envelope satisfying
the same integral hypothesis. Choose the symbol of $P_{2^{m_0}}$ equal to one
up to frequency $2^{-m_0}$ and zero beyond twice that radius.
It preserves $h_{j,l}$ for $l\ge m_0+4J$ and annihilates it for
$l\le m_0$. Thus
\[
 \frac1{J\sqrt{n_j}}\sum_{l\ge m_0+4J} h_{j,l}
 = P_{2^{m_0}} W_j-P_{2^{m_0}}\left(
 \frac1{J\sqrt{n_j}}\sum_{m_0<l<m_0+4J}h_{j,l}\right).
\]
This identity holds almost everywhere simultaneously for all
integer $m_0$ by $L^2$ convergence. By \eqref{anchorlow}
the right side has modulus at most $2Z^{-12}$.

\smallskip\noindent\textit{The shorter lengths.}
For $|l-m_0|<\tau_0 J$, H\"older bounds the cube of the normalized
sum uniformly in $m_0$ by
\[
 \frac{C\tau_0^2}{J n_j^{3/2}}\sum_l |h_{j,l}|^3.
\]
Its integral is $O(\tau_0^2\mathcal E_j(f_j)/n_j)$ by
Lemma~\ref{one}. Chebyshev at $Z^{-12}$ costs
$O(Z^{-164}\mathcal D)$ over all $j$.

It remains to discard $l\le m_0-\tau_0J$. Cover $\{|h_{j_0,m_0}|>\lambda_0\}$
by the dyadic squares of side $2^{m_0-3K_0}$ meeting it.
On each, $|h_{j_0,m_0}|>\lambda_0/2$ by Bernstein,
$\|\nabla h_{j_0,m_0}\|_\infty\lesssim n_0 2^{2K_0-m_0}$
and $n_0\le K_0^{C_2}$, since
$n_0 2^{-K_0}=o(\sqrt{n_0}Z^{-A_0})$.
Their areas sum over $m_0$ to at most
$C Z^{2A_0} K_0|E_{j_0}|/n_0$ by the global energy bound.
Since $\tau_0J>4K_0$, \eqref{anchorsigned} bounds the fraction
where the normalized sum for $l\le m_0-\tau_0J$ exceeds $Z^{-12}$ in modulus by
$C Z^{24}/n_j$. Here \eqref{anchorsigned} is used only
after fixing $m_0$, before any choice depending on $x$.
For this $j_0$ the sum of the failure measures over $m_0$ and
all $j>j_0$ is at most
\[
 C Z^{2A_0+24} K_0\frac{|E_{j_0}|}{n_0}
       \sum_{j>j_0}n_j^{-1}.
\]
A point where every primary choice fails for
some $j>j_0$ is counted at least $c' K_0 Z^{-12-A_0}$ times.
Dividing by this multiplicity gives total cost
\[
 \lesssim Z^{3A_0+36}\sum_{j_0}
       \frac{|E_{j_0}|}{n_0}\sum_{j>j_0}n_j^{-1}
 \lesssim Z^{-500}\mathcal F .
\]
The first surviving primary hit is a measurable choice since
there are finitely many almost everywhere. Combining the three
ranges proves \eqref{anchorreduction}.
\end{proof}

\section{Local directional energies}

We first limit each directional energy by a smooth mask.
Lemma~\ref{lem:maskapp} estimates the error from deleting indices
at individual points. For a local Fourier estimate the retained
list must be fixed on a whole square. Lemma~\ref{lowerbad}
provides these lists simultaneously at all finer scales.

\subsection{Suppressing large local averages}
Use Lemma~\ref{one} with $2<u<4$, $D$ sufficiently large,
$J$ large in terms of $D$, $r=2^{-J/D}$, $\delta=r^{1000}$
and $\mathcal E=\sum_i\|h_i\|_2^2$. The letter $A$ in the mask
construction is a local threshold, independent of the angular
mass parameter in Section~\ref{sec:schurapp}. For $1\le A\le n$ set
\begin{align*}
 s_i(y)&=|y\cdot e_i|/\delta+|y\cdot v_i|,\qquad
 B_i(x)=\delta^{-1}\int |h_i(x-y)|^2(1+s_i(y))^{-40}\,dy,\\
 K_i(y)&=\delta^{-1}K(y\cdot e_i/\delta,y\cdot v_i),\qquad
 w_i=K_i*\one_{\{B_i>A/n\}},\qquad L_i=h_i(1-w_i).
\end{align*}
Here $K$ is nonnegative Schwartz of integral one with Fourier
support in the unit disk. Thus $0\le w_i\le1$ and its Fourier
support lies in $\{|\xi\cdot e_i|\le\delta^{-1},\,
|\xi\cdot v_i|\le1\}$. Since $\delta^{-1}\ll 2^J$, both $L_i$
and $h_iw_i$ have transverse frequency width at most three and
radii in $[2^{J-2},2^{2J+1}]$.
For some $\zeta=\zeta(u)>0$,
\begin{equation}\label{maskhigh}
 \left\|\sum_i h_iw_i\right\|_u^u
 \lesssim_u A^{-\zeta} n^{u/2-1}\mathcal E .
\end{equation}

\begin{proof}[Proof of \eqref{maskhigh}]
Fix $u_1=(u+4)/2$ and take $D$ large for both exponents.
We may take $\zeta=10^{-4}\min(u-2,u_1-u)$.
On each slope chart repeat the induction of Lemma~\ref{one}
with norm target $C_* A^{-\zeta/u}n^{1/2-1/u}\mathcal E^{1/u}$.
On a sublist of size $n'$ use $A'=An'/n$, leaving $w_i$
unchanged. Thus the exponent of $n'/n$ in the contraction
becomes $\beta_0=1/2-(1+\zeta)/u>0$. Choose the number $B$
of shells so that $.8^{\beta_0}+B^{-\beta_0}<1$. For bounded $A'$, including
$A'<1$, use the dominated variant of that lemma directly.
It remains to estimate the minimum $F$ of the two transformed
group moduli for large $A$, on each pair of subarcs.
The dominated variant of Lemma~\ref{one} applies to the
masked functions at $u_1$ as well, by the support bounds above.

Write $x=D_1^Ty$ for the change there, $w'_i=D_1e_i/|D_1e_i|$
and $\mathcal E'=|\det D_1|^{-1}\mathcal E$. We estimate $F$
for $H_i(y)=h_i(D_1^Ty)w_i(D_1^Ty)$, divided by a common fixed
constant so the hypotheses of Section~\ref{large} apply.
To the squared original majorant $W_i$ on each unit square $Q$ add
\[
 \one_{\{|t|\le20\}}\sup_{|b|\le10}
 B_i(D_1^T(y_Q+t w'_i+b(w'_i)^\perp)).
\]
Use its enlarged square root as majorant, normalizing by
a fixed constant. The addition is bounded, and its integral
is controlled by the integral of the transformed $B_i$ on
a fixed enlargement of $Q$. Indeed bounded transverse shifts
there have bounded $s_i$ after transformation. In fact
\[
 D_1^T(w'_i)^\perp=\pm v_i/|D_1^{-T}v_i|,\qquad
 B_i(x+z)\le(1+s_i(z))^{40}B_i(x).
\]
The first denominator is bounded below, so the transverse
supremum is bounded by a constant times the integral over
$|b|\le11$.
This costs $O(\mathcal E')$ summed in $i,Q$. For inner indices
$|D_1^{-T}v_i|+\delta|D_1^{-T}e_i|\lesssim1$. Integrating
the kernel tails thus bounds this local integral by
\[
 C\int(1+|y-y_Q|)^{-10}|h_i(D_1^Ty)|^2\,dy .
\]
Indeed, for the integration variable $z$ in the defining kernel
of $B_i$, $|D_1^{-T}z|\lesssim s_i(z)$ for inner indices.
The integral of the kernel against $(1+s_i)^{10}$ is uniformly
bounded, giving the displayed decay by Fubini. The inner estimate
of Lemma~\ref{one} therefore still gives \eqref{top}. All weighted
Plancherel estimates here apply to the original $h_i$.
Use 25 levels with ratio $\rho=1/\lceil r^{-50}\rceil$
and separation $r^5$ within groups. This ratio satisfies
$\rho\le(r^5)^3$, the only restriction in the counting
argument of \eqref{micro}. The last side lies between
$r^{1275}$ and $r^{1250}$ for large $J$, so the proof of
\eqref{local2} applies after increasing $D$.

For $w_i(x)>A^{-1/10}$ there is a point of $\{B_i>A/n\}$
within $s_i$-distance $C A^{1/800}$ by Schwartz decay. Hence
\begin{equation}\label{maskmark}
 B_i(x)\gtrsim A^{.95}/n,\qquad b_i(P)\gtrsim A^{.95}/n
\end{equation}
on the final square $P$ containing $y$. Indeed the first
comparison costs $O(A^{40/800})$, and $D_1^TP$ has bounded
$s_i$-diameter since $\|D_1\|\lesssim1$ and $\ell(P)\le\delta$.
The added profile hence dominates a constant times $A^{.95}/n$
on the projection of $P$, which suffices for its average over $10P$.

Consider $\sqrt n A^{-.001}\le\lambda\le\sqrt n A^{.001}$
and put $T=A^{.01}$. Below this interval orthogonality, and
above it Lemma~\ref{one} at $u_1$, give respective savings
$A^{-.001(u-2)}$ and $A^{-.001(u_1-u)}$ in the integrated
$u$-th power. Let $\mathcal B$ be the union of final squares
on which each group has $B_b>T$ somewhere on its chain of
levels $1,\ldots,25$. With the notation of \eqref{cross},
\[
 \int_{\mathcal B} B_{1,25}
 \le T^{-1}\sum_{l=1}^{25}\int B_{1,25}B_{2,l}
 \lesssim\mathcal E'/T .
\]
The last inequality uses \eqref{cross} and \eqref{top}.
Applying \eqref{local2} to the full first group on each such
square and using $n^{-10}\le T^{-1}$ gives
$|\mathcal B\cap\{F>\lambda\}|\lesssim\lambda^{-2}\mathcal E'/T$.

Off $\mathcal B$ one group has $B_b\le T$ throughout the
single stage of $24$ steps from level one to level $25$.
On $\{F>\lambda\}$
its terms with $w_i>A^{-1/10}$ or the complementary terms
have sum of moduli above $\lambda/2$. In the first case apply
the rearrangement \eqref{marks} to those terms. We use
\eqref{micro} with full energies, without any deletions.
The proof still applies for $\lambda\ge n^{.499}$, since
$k\gtrsim\lambda$ makes $k/(1+\log(2n/k))$ large. By
\eqref{maskmark} we have $k A^{.95}/n\lesssim T$ and hence
$k\lesssim n A^{-.94}$.
For $R=n/k$, $L_R=1+\log(2R)$ the smallness needed in
\eqref{micro} holds since
\[
 L_R^2 R^{-5/6} nT/\lambda^2\le L_R^2 R^{-5/6} A^{.012}=o(1).
\]
The sum of $L_R^9 R^{-17/24}$ over this dyadic tail is
$O(A^{-1/2})$. In the second case the original majorants
sum to at least $A^{1/10}\lambda/2$. Apply \eqref{marks}
and \eqref{micro} at this larger threshold. Now
$nT/(A^{1/10}\lambda)^2\le A^{-.188}$, and the fourth
power in the denominator gives a gain of $A^{-.4}$.
The point-dependent split is used only to find marks.
Both counts use the full fixed profiles and cost together
$O(A^{-.4}n T\lambda^{-4}\mathcal E')$
by bounded overlap at each level. Substitution of
$s=\lambda/\sqrt n$ in the layer integral over the middle
interval yields at most a constant times
\[
 n^{u/2-1}\mathcal E'
 \int_{A^{-.001}}^{A^{.001}}
      \big(A^{-.01}s^{u-3}+A^{-.39}s^{u-5}\big)\,ds
 \lesssim_u A^{-.008}n^{u/2-1}\mathcal E'.
\]
Undoing the Jacobian and choosing $C_*$ sufficiently large
proves the induction step.
\end{proof}

\subsection{Uniform errors for local deletions}\label{sec:lower-mask-app}
Fix a radial Schwartz kernel $\kappa$ with $\widehat\kappa=1$
on the unit disk and zero outside the disk of radius two.
Write $\kappa_d(x)=d^{-2}\kappa(x/d)$.

\begin{lemma}\label{lem:maskapp}
Use the preceding construction at $u=3$ on an arc of length
less than $1/4$. Let $Z\ge2$, $C_0,P_0>0$ and
$\sigma=2^{-J/Z^{C_0}}\ge\delta$. Suppose there are at most
$Z^{P_0}$ colors with pairwise absolute determinants at least
$\sigma^{1/4}$ within colors. Given $M>0$, choose $B,B',C,C_*$
successively sufficiently large in terms of the fixed parameters,
and assume $n,J\ge Z^{C_*}$. Take $A=Z^B$, $A'=Z^{B'}$,
$G_{i,0}=L_i$ and $G_{i,d}=L_i-\kappa_d*L_i$ for $0<d\le1$.

On each unit tile $Q$ centered at $y_Q$ put $t_i(x)=e_i\cdot(x-y_Q)$,
and for $x\in Q$ define
\begin{align*}
 u_i^Q(t)&=\one_{\{|t|\le20\}}\sup_{0\le d\le1,\ |b|\le10}
       |G_{i,d}(y_Q+t e_i+bv_i)|,\qquad U_i(x)=u_i^Q(t_i(x)),\\
 b_i(x)&=\frac1{200\sigma}\int_{|t-t_i(x)|\le100\sigma}
           u_i^Q(t)^2\,dt,\qquad b(x)=\sum_i b_i(x).
\end{align*}
The center in $b_i$ may also be $t_i(y_P)$ for the containing
dyadic subtile $P$ of side $\sigma_J=2^{-\lceil J/Z^{C_0}\rceil}$.
Then
\begin{align}
 &\Big\|\sum_i(h_i-L_i)\Big\|_3^3\le Z^{-M} n^{1/2}\mathcal E,
     \label{eq:maskapp3}\\
 &\sum_{Q,i}\int (u_i^Q)^2+\int b\lesssim\mathcal E,\qquad
 b_i\lesssim Z^B/n .\label{eq:maskappb}
\end{align}
There is a common $V\ge0$ with $\int V^2\le Z^{-M}\mathcal E$
such that $V_0=\sum_i U_i\one_{\{U_i>A'/\sqrt n\}}
\le Z^{-M}\sqrt n/8+V$ and
\begin{align}
 \sum_{i\in I}U_i&\le Z^{-M}\sqrt n+V
        &&(\#I\le n Z^{-C/2}),\label{eq:maskappdel}\\
 \sum_i U_i&\le Z^{-M}\sqrt n+V
        &&(b\le Z^{-C}).\label{eq:maskappsmall}
\end{align}
\end{lemma}

\begin{proof}
Choose $B$ so that the constant in \eqref{maskhigh} at $u=3$
times $Z^{-B\zeta}$ is at most $Z^{-M}$ for $Z\ge2$.
This gives \eqref{eq:maskapp3}.
For each $\delta\times1$ rectangle $R$ in the $(e_i,v_i)$
coordinates we claim that the average of $|L_i|^2$ is $O(A/n)$.
Let $E_i=\{B_i\le A/n\}$. Since $0\le 1-w_i=K_i*\one_{E_i}\le1$,
\[
 \frac1{|R|}\int_R |L_i|^2
 \le \int K_i(y)\frac1{|R|}
                \int_{R\cap(E_i+y)}|h_i(x)|^2\,dx\,dy .
\]
If $x_0\in R\cap(E_i+y)$, then $s_i(x_0-y-x)\le2+s_i(y)$
throughout $R$. Restricting the integral for $B_i(x_0-y)$
to $R$ bounds the inner average by $C(A/n)(1+s_i(y))^{40}$.
The claim follows from the uniform fortieth moment of $K_i$
in the scaled coordinates.

Reproduce $L_i$ transversely with a Schwartz function whose
Fourier transform equals one on $[-3,3]$. For
$p_y(t)=\sup_{|b|\le12}|L_i(y+t e_i+bv_i)|$,
Cauchy--Schwarz gives
\[
 p_y(t)^2\lesssim
 \int_{\R}(1+|s|)^{-10}|L_i(y+t e_i+s v_i)|^2\,ds .
\]
Covering $I$ by $O(|I|/\delta)$ intervals of length $\delta$
when $|I|\ge\delta$ and summing the rectangle bound on unit
intervals in $s$ yields $\int_I p_y^2\lesssim |I| A/n$ uniformly in $y$.
For the one-dimensional Hardy--Littlewood maximal operator $\mathcal M_1$ \cite{Stein70},
\[
 u_i^Q\lesssim\sum_{j\in\Z}(1+|j|)^{-6}
                    \mathcal M_1 p_{y_Q+jv_i}.
\]
Indeed dominate $|\kappa_d|$ by a product of factors
$C d^{-1}(1+|s|/d)^{-10}$ and split transverse translations
into unit intervals. Its transverse factor has integral
$O((1+|j|)^{-6})$ on $[j,j+1]$ uniformly for $0<d\le1$.
To estimate $\mathcal M_1 p_y$ on $I$ use maximal $L^2$ on
$p_y\one_{3I}$. Any average meeting both $I$ and the complement
of $3I$ has length at least $|I|$ and is $O((A/n)^{1/2})$
by Cauchy--Schwarz. Hence
\[
 \int_I(u_i^Q)^2\lesssim |I| A/n\qquad (|I|\ge\delta),
\]
giving the cap in \eqref{eq:maskappb}. For the sum, reproduce
$G_{i,d}$ transversely before taking suprema. Since
$\sup_d|G_{i,d}|\lesssim |L_i|+\mathcal M L_i$ for the ball
maximal operator, Cauchy--Schwarz gives
\[
 \int (u_i^Q)^2\lesssim
 \int(1+|x-y_Q|)^{-10}(|L_i|+\mathcal M L_i)^2\,dx .
\]
Sum in $Q,i$ and use maximal $L^2$. For either convention
the average $b_i(x)$ is bounded by twice the average with
center $t_i(x)$ and radius $102\sigma$, since rounding
shifts the center by at most $\sigma$. Slicing and Fubini
thus give the same bound for $\int b$.

Put $\varepsilon=Z^{-M}/8$. For $\tau\ge\varepsilon$,
$V_0>\tau\sqrt n$ requires at least
$k=\lfloor c n\tau(A'/t)^{1/8}/t\rfloor$ marks $U_i>t/\sqrt n$
at some $t=2^j A'\lesssim\sqrt n$, $j\ge0$.
In fact $U_i\lesssim1$ by convolution, and if every count
were smaller then the sum over the bins $(t,2t]$ for
$\sqrt n U_i$ would give $V_0\le2c\tau\sqrt n\sum_{j\ge0}2^{-j/8}$.
Choose $c$ small. Before rounding, the count is at least
a constant times $n^{7/16}\varepsilon$, so $k\ge2$ by choice
of $C_*$.
Ignore $k>n$. On each tile periodize the scalar indicators
with period $100$. At length $\delta$ their averages are
$\lesssim A/t^2$ and the sum of their means is
$\lesssim n t^{-2}\sum_i\int(u_i^Q)^2$. Lemma~\ref{count}
applies with separation $r/2$, since
\[
 (1+\log(2n/k))\frac{nA}{kt^2}
 \lesssim (1+\log(2t/\varepsilon))\frac{A(t/A')^{1/8}}{\varepsilon t}
\]
is small by choice of $B'$. By \eqref{countbd}, with
$L_t=1+\log(2t/\varepsilon)$, the area at this height summed
over tiles is at most
\[
 C L_t^6\frac{n}{k^3}\frac{A}{t^2}\frac{n\mathcal E}{t^2}
 \lesssim L_t^6
 \frac{A\mathcal E}{n\tau^3 t}(t/A')^{3/8}.
\]
Use $\sum_{j\ge0} 2^{-5j/8} L_{2^jA'}^6\lesssim L_{A'}^6$
and integrate against $2n(\tau-\varepsilon)\,d\tau$.
For $V_1=(V_0-\varepsilon\sqrt n)_+$ this gives
\[
 \int V_1^2\lesssim\frac{A}{\varepsilon A'}
 (1+\log(2A'/\varepsilon))^6\mathcal E\le Z^{-M}\mathcal E/4.
\]
The remaining terms in \eqref{eq:maskappdel} contribute at most
$A'Z^{-C/2}\sqrt n\le\varepsilon\sqrt n$.

On $\{b\le Z^{-C}\}$ at most $nZ^{-C/2}$ indices have
$b_i>Z^{-C/2}/n$. Let $\mathcal B$ be the subset where
at least $k=\lfloor n\varepsilon/A'\rfloor$ other indices
have $\varepsilon<\sqrt n U_i\le A'$. Take the union over the
two choices of centers so that the same error works for both.
On each tile periodize
the indicators $u_i^Q>\varepsilon/\sqrt n$ as before.
Keep only scalar cells of lengths in $[\sigma/8,\sigma/4]$
with average $\le C_1\varepsilon^{-2}Z^{-C/2}$.
Every counted mark survives for large absolute $C_1$,
since its cell lies inside the defining interval of $b_i$
even with rounding. The new averages at length $\sigma$ are
$\lesssim\varepsilon^{-2} Z^{-C/2}$. The retained indicators
are fixed on the tile independently of the point, and their
means sum to at most $C' n\varepsilon^{-2}\sum_i\int (u_i^Q)^2$.
One color has
$k'=\lfloor k Z^{-P_0}\rfloor\ge2$ hits or more. As
$n/k'\lesssim Z^{P_0} A'/\varepsilon$, Lemma~\ref{count}
applies for large $C$ with separation $\sigma^{1/4}$.
Summing the means over colors and tiles gives
\[
 |\mathcal B|\lesssim
 (1+\log(2n/k'))^6 (n/k')^3\varepsilon^{-4}Z^{-C/2}
 \mathcal E/n\le Z^{-M}\mathcal E/(4n(A')^2).
\]
Set $V=V_1+A'\sqrt n\one_{\mathcal B}$. In \eqref{eq:maskappsmall}
the middle terms off $\mathcal B$ with small $b_i$ cost
at most $kA'/\sqrt n\le\varepsilon\sqrt n$, the others
with large $b_i$ at most $A' Z^{-C/2}\sqrt n$. The smallest
terms cost $\varepsilon\sqrt n$, proving all claims.
\end{proof}

\subsection{Transfer to finer squares}

\begin{lemma}\label{lowerbad}
Fix $B,D,D_1,D_2,M,L,\varepsilon>0$. Let $Z$ be sufficiently
large, $n,J\ge Z^{C_0}$, $n\le J^3$, $C_0$ sufficiently large,
and $\sigma\asymp 2^{-J/Z^D}$. On each unit tile $Q$ fix at
most $n$ directions $e_i$, with at most $Z^{D_2}$ per projective
arc of length $10\sigma^{1/4}$, weights $0\le d_i\le Z^{D_1}$
and scalar functions $W_i=W_i^Q\ge0$ with
$\sum_{Q,i}\int_{\R}W_i\le\mathcal E$.

For $P\subset Q$ of side $\le2\sigma$, $y_P\in P$ and $F$
of side $r\le\sigma/100$ meeting $P$, centered at $y_F$, put
\begin{align*}
 b_i(P)&=\frac1{200\sigma}
  \int_{|t-t_i(y_P)|\le100\sigma}W_i(t)\,dt,\qquad
 t_i(x)=e_i\cdot(x-y_Q),\\
 a_i(F)&=\sup_{r\le R\le\sigma/100}
  \frac1{60R}\int_{|t-t_i(y_F)|\le30R}W_i(t)\,dt .
\end{align*}
Use only $P,y_P$ with $b_i(P)\lesssim Z^B/n$ for every $i$, with a fixed implicit constant.
Except on fine squares $F$ whose tenfold dilates are covered
by sets of total area $\lesssim Z^{C_3}\mathcal E/n$, summed over $Q$,
one may delete at most $\lfloor nZ^{-L}\rfloor$ indices on
each $F$ so that
\begin{equation}\label{lowertransfer}
 \sum_{\rm retained}d_i a_i(F)
 \le Z^\varepsilon\sum_i d_i b_i(P)+Z^{-M}.
\end{equation}
The exception covers all $P,y_P$ and fine sides simultaneously,
and $C_3$ depends only on the fixed parameters.
\end{lemma}

\begin{proof}
Fix $Q$, write $z=x-y_Q$, $V_i=d_i W_i$, and use the centered
scalar maximal operator $M_\sigma$ over radii $\le\sigma$. Put
\[
 T=Z^{B+D_1+L+\varepsilon+5}/n,\qquad t_0=Z^{-M-2}/n.
\]
Periodize $g_i=\one_{[-3,3]}\one_{\{M_\sigma V_i\ge t_0\}}
\min(T,M_\sigma V_i)$ with period $100$. Weak type $(1,1)$
integrated up to $T$ gives
\begin{equation}\label{lowercap}
 \int_{-50}^{50}g_i^2\lesssim T\int_\R V_i.
\end{equation}
Let $P_\sigma$ be scalar periodic convolution with
$\sigma^{-1}\varphi(\cdot/\sigma)$, where $\varphi\ge0$ is
smooth of integral one supported in $[-1,1]$. For $x\in10F$
we have $|x-y_P|\le4\sigma$, so all contributing maximal
averages use only the interval defining $b_i(P)$. Weak type
on this restricted input yields
\begin{equation}\label{lowerlocalmean}
 P_\sigma g_i(e_i\cdot z)
 \lesssim (1+\log(T/t_0))d_i b_i(P)\lesssim (\log Z)d_i b_i(P).
\end{equation}
To see the logarithm, let $I$ be the defining interval and
$J_x=[e_i\cdot z-\sigma,e_i\cdot z+\sigma]$. On $J_x$ we can
replace $V_i$ by $V_i\one_I$ in every average. Consequently
\begin{align*}
 \int_{J_x}g_i
 &\le t_0|\{s\in J_x:g_i(s)\ge t_0\}|
     +\int_{t_0}^T|\{s\in J_x:g_i(s)>u\}|\,du\\
 &\lesssim (1+\log(T/t_0))\int_I V_i.
\end{align*}
The convolution kernel is bounded by $C/\sigma$ and
$\int_I V_i=200\sigma d_i b_i(P)$. In particular the logarithmic
loss depends only on $Z$ since $n$ cancels in $T/t_0$.

Delete the $k=\lfloor nZ^{-L}\rfloor$ largest $d_i a_i(F)$
or the whole list if shorter. For $x\in10F$, $|x-y_F|\le8r$.
At every $r\le R\le\sigma/100$ the interval of radius
$40R\le\sigma$ at $e_i\cdot z$ covers the defining interval
of radius $30R$ at $t_i(y_F)$. Taking the supremum gives
$M_\sigma V_i(e_i\cdot z)\ge d_i a_i(F)/2$. The deleted list
is thus valid for every $R$ in this range. If any
retained term exceeds $2T$, the sum of the $g_i$ there is
at least $kT\gg Z^{B+D_1+\varepsilon}$. Otherwise it dominates
half the retained sum minus $nt_0$. Thus failure of
\eqref{lowertransfer} implies throughout $10F$
\begin{equation}\label{lowerglobalbad}
 \sum_i [(1-P_\sigma)g_i](e_i\cdot z)\ge Z^{-M}/4,
\end{equation}
by \eqref{lowerlocalmean}, $\log Z=o(Z^\varepsilon)$ and
$\sum_i d_i b_i(P)\lesssim Z^{B+D_1}$. Crucially the function
on the left is determined by $Q$ alone. Its level set covers
the enlarged exceptional squares for all sizes and all choices
of the coarse center, with no summation over scales.

On $[-2,2]^2$ the squared $L^2$ norm of this fixed sum is
$\lesssim Z^{D_2}\sum_i\int_{-50}^{50}g_i^2$. Indeed at
frequencies $j/100$, $|j|\le\sigma^{-1/2}$, the multiplier
is $O(\sqrt\sigma)$, so slicing and Cauchy--Schwarz cost
$O(n\sigma)\lesssim1$ in the squared norm. Here $C_0>2D$
ensures $n\sigma\lesssim J^3 2^{-\sqrt J}$. For higher modes
greedily use $O(Z^{D_2})$ colors with determinants in modulus
at least $\sigma^{1/4}$ within colors. After multiplication
by a Schwartz cutoff at least one on the square with Fourier
support in the unit disk, the high parts of distinct indices
of one color are orthogonal since their frequencies are
separated by $\sigma^{-1/4}/100>2$. Slicing with Schwartz
decay bounds each weighted squared norm by its scalar period
norm squared and justifies passage from finite Fourier sums.
Sum colors by Cauchy--Schwarz. Since every $10F$ lies in
this fixed square in $z$ coordinates, Chebyshev and
\eqref{lowercap} cost at most
$C Z^{2M+D_2+D_1} T\sum_i\int W_i$ on this tile. Summing
in $Q$ proves the claim with
$C_3=2M+D_2+2D_1+B+L+\varepsilon+5$.
\end{proof}

We may take maximal exceptional squares in a common dyadic
grid. For several fixed weight systems take the union of
exceptions and deletions, increasing $L$ first as needed.
Dilation to physical length $2^l$ multiplies the area bound
and normalized profile integrals by $2^{2l}$.

\subsection{The second moment of coarse energy}\label{sec:coarseapp}
\begin{corollary}\label{cor:coarseapp}
Under Lemma~\ref{lem:maskapp} with $C_0=120$ and $C_*$
sufficiently large, both choices of coarse averages satisfy
\begin{equation}\label{eq:coarseapp}
 \int b^2\lesssim (1+\log Z)^2\mathcal E.
\end{equation}
\end{corollary}
\begin{proof}
Apply the single-length estimate in the proof of Lemma~\ref{lem:reuse}
below, proved independently by localizing the products of
angular sums. Rotate to the chart $|\tau_i|\le1/2$.
Each slope interval of length $10\max(\sigma_J,2^{-J/D})$
contains $O(Z^{P_0})$ directions, by separation if $2^{-J/D}$
dominates, and otherwise by the coloring since
$10\sigma_J<\sigma^{1/4}$. The cap follows from \eqref{eq:maskappb}.
Thus $m=\lfloor n Z^{-B-10}\rfloor\gg Z^{P_0}$ for $C_*$
large. The single-length argument there applies with $K=J$,
$l=0$ and the present masks. It uses the first moment from
\eqref{eq:maskappb} and requires no separation between depths.
For bounded $Z$ use
$\int b^2\le\|b\|_\infty\int b\lesssim Z^B\mathcal E$ directly.
\end{proof}

In applications $Z$ bounds the mass parameter $1/a$ and is
large in terms of $D$, so $\delta\le\sigma$. The coloring and
the arc count for Lemma~\ref{lowerbad} at this $\sigma$
follow from \eqref{spread} at $T=J/(5Z^{120})$ and greedy
coloring. Indeed an arc of length $C\sigma^{1/4}$ fits in
an arc of length $2^{-T}$ once $J/Z^{120}$ is large. It contains
at most $C_D A(5Z^{120})^{1+\alpha}\le Z^{170}$ directions
because $A\le Z$ and $\alpha<1/3$. We may therefore take
$P_0=D_2=172$ before choosing $C_*$.
Rescaling \eqref{eq:coarseapp} to length $2^l$
uses the energy of the original physical pieces, which one
can bound above by taking unit coefficients.

\subsection{Counting with angular cell masses}

\begin{lemma}\label{weightedcount}
For unit vectors $w_i$ in one arc of length $<1/4$, take
$0<r\le1/10$, $\rho=r^4$ and partition the angular coordinate
into intervals $I$ of length $r$. For a finite list of weights
$p_i\ge0$, $\sum_i p_i\le\chi$, put
\[
 W_I=\sum_{w_i\in I}p_i,\qquad S=\sum_I W_I^2,\qquad
 0<H\le\chi,\quad L=1+\log(2\chi/H).
\]
Let $f_i$ be indicators of period $100$ with averages at
most $h$ on intervals of length $\rho$. If
\begin{equation}\label{weightedconditions}
 S\le c H^2,\qquad \chi h\le c H/L
\end{equation}
for sufficiently small absolute $c$, then on the centered
unit square $Q$,
\begin{equation}\label{weightedbound}
 \left|\left\{x\in Q:\sum_i p_i f_i(w_i\cdot x)\ge H\right\}\right|
 \lesssim L^6\,\frac{\chi S h^2}{H^3}.
\end{equation}
One may replace $S$ throughout by any upper bound.
\end{lemma}

\begin{proof}
Assume $S>0$. For $b\in\Z$ group cells by parity and
$\lambda/2<W_I\le\lambda$, $\lambda=2^b S/\chi$.
To each nonempty class of $m$ cells assign threshold
\[
 H_b=c_0 H\big((1+|b|)^{-2}+m\lambda/\chi\big)+100\lambda .
\]
These sum to less than $H$ for small $c_0$ and then small $c$,
as $\sum m\lambda\le2\chi$ and $\sum\lambda\le8\sqrt S$
by geometric summation.

Independently choose one representative per cell with
probabilities $p_i/W_I$. At a point reaching $H_b$ in the
class, the number of hits has mean at least $H_b/\lambda\ge100$
and variance at most the mean. Thus with probability at least
$1/2$ there are $k=\lfloor H_b/(2\lambda)\rfloor$ hits or more.
Indeed, if $N$ is the random count, then
$\mathbb P(N<k)\le4/\mathbb E N$ at each such point. Fubini
bounds the measure of the class level set by twice the
expected measure of $\{N\ge k\}$.
Ignore $k>m$. Parity gives separation in determinant at least
$r/2$ and $\rho\le(r/2)^3$. Since $m/k\lesssim\chi/H$,
\eqref{weightedconditions} gives the smallness in
Lemma~\ref{count}. Each period mean is at most $h$ by
averaging over translates. Uniformly in the representatives,
the bound in \eqref{countbd} is at most
\[
 C L^6 k^{-2}(m/k)h\cdot mh
 \lesssim L^6 h^2 m^2\lambda^3/H_b^3 .
\]
Take expectations to recover the bound for this class.
There are at most $2\chi/\lambda$ cells by total weight
and at most $4S/\lambda^2$ by squared weight. Thus
$m^2\lambda^3\le16\chi S\,2^{-|b|}$. Sum over both parities
and $b$ using $H_b\ge c_0H(1+|b|)^{-2}$.
\end{proof}

\section{Synthesis on separated depths}\label{synth}

Use one class of Section~\ref{sec:schurapp}, with $0<\alpha<1/3$,
$A=1/a$, $M\le n_j/J^{1+\alpha}<2M$, $P=A^2/M$ and
$Z\ge C_D(2+A+P)$. There are $O(P)$ lists by \eqref{mass},
at most $Z$. Write $J=2^j$, $K=2^k$ and suppose
\begin{equation}\label{far}
 J,n_j\ge Z^{C_*},\qquad J/K\ge Z^{C_*}\quad(j>k).
\end{equation}
Thus $n_j\le J^3$. Rotate once so that all frequency directions
have slope $|\tau|\le1/2$. Use the same half-open dyadic grid
at every depth and length in these coordinates.

\begin{proposition}\label{prop:synth}
For arbitrary $|f_j|\le\one_{E_j}$, $|E_j|<\infty$, and coefficients
of modulus at most one, put
\[
 W_j=R_J f_j/\sqrt{n_j},\quad
 \mathcal D=\sum_j\mathcal E_j(f_j)/n_j,\quad
 \mathcal F=\sum_j |E_j|/n_j,\quad
 \mathcal D_*=\mathcal D+Z^{-10}\mathcal F ,
\]
using unit coefficients for the energies. Given $\eta>0$, take
$D$ sufficiently large and $C_*$ last. For $1\le Y\le Z^8$,
\begin{align}
 |\{|\textstyle\sum_j W_j|>Y\}|
 &\lesssim_\eta Z^\eta A^2 Y^{-3}\mathcal D_*,
 \label{strongthree}\\
 |\{|\textstyle\sum_j W_j|>Y\}|
 &\lesssim_\eta Z^\eta A^2 P Y^{-4}\mathcal D_*.
 \label{strongfour}
\end{align}
\end{proposition}

\begin{proof}
Take $3<r<4$ with $8(4-r)<\eta/4$ and
$0<\epsilon<\min(\eta,1)/100$. All powers used below are fixed
before $C_*$. We allow exceptions of total area
$O(Z^{-100}\mathcal D_*)$. Lemma~\ref{rad} gives
\[
 \sum_j\|W_j\|_r^r
 \lesssim_r \mathcal D+\sum_j n_j^{1-r/2}|E_j|/n_j
 \lesssim\mathcal D_*,
\]
by \eqref{far}. Thus the set where any $|W_j|>Y/4$ satisfies
both bounds by $Y^{4-r}\le Z^{\eta/4}$ and \eqref{schuridentity}. For bounded $Z$ these
moments suffice by H\"older, so take $Z$ sufficiently large.
At the remaining points of the level set choose the first $j_0$
with $|W_{j_0}|>Z^{-10}$ and a reference length $m_0$ as in
\eqref{anchorreduction}. Depths before $j_0$ contribute at
most $Z^{-9}$. For each dyadic $c$ from $\tau_0\asymp Z^{-100}$
to $2$ we have $cJ/128\in\mathbb N$. For $m\in\Z$ write
\[
 I_j(m)=[m+cJ,m+2cJ)\cap\Z,\qquad
 U_j(c,m)=\frac1{cJ\sqrt{n_j}}\sum_{l\in I_j(m)}H_l^J f_j.
\]
The windows at $m_0$ partition the lengths in
\eqref{anchorreduction}. The total approximation error is
$O(Z^{-9})$, so $\big|\sum_c c\sum_{j>j_0} U_j(c,m_0)\big|>Y/2$.
By convexity and Lemma~\ref{one},
\begin{equation}\label{onewindow}
 \sum_j\int\sup_m|U_j(c,m)|^r
 \le\sum_{j,l}\frac{\|H_l^J f_j\|_r^r}{cJ n_j^{r/2}}
 \lesssim c^{-1}\mathcal D .
\end{equation}

\subsection*{Windows and energy bins}
At length $2^l$ use the masks $L_{jli}$, profiles and coarse
averages $b_{jli}$ of Lemma~\ref{lem:maskapp} and
Corollary~\ref{cor:coarseapp} with accuracy $Z^{-1000}$,
in units of $2^l$. Take $\sigma=2^{-J/Z^{120}}$ in the scalar
integrals, and center them at the projection of the center of
the containing dyadic square of side $2^l\sigma_J$,
$\sigma_J=2^{-\lceil J/Z^{120}\rceil}$.
Write $b_{jl}=\sum_i b_{jli}\lesssim Z^B$ and $L_{jl}=\sum_i L_{jli}$.
Outside the allowed exceptions we may replace $H_l^J f_j$ by
$L_{jl}$ in every window with error $O(Z^{-10})$ after normalization.
For fixed sufficiently large $L,C_9$ the same error covers deletion
of any $n_j Z^{-L}$ directions per length, all profiles above
$Z^{C_9}/\sqrt{n_j}$, or all terms where $b_{jl}\le Z^{-L}$,
also after any of the high passes of that lemma. More explicitly,
let $V_{jl}$ be its common error $V$ in physical coordinates and
$\mathcal E_{jl}$ the unit-coefficient energy at length $2^l$,
so $\sum_l\mathcal E_{jl}=J\mathcal E_j(f_j)$. Then
\[
 \int\frac{|H_l^J f_j-L_{jl}|^3}{n_j^{3/2}}+
 \int\frac{V_{jl}^2}{n_j}
 \lesssim Z^{-1000}\frac{\mathcal E_{jl}}{n_j}.
\]
By convexity as in \eqref{onewindow}, the integrated powers
of the two maximal window errors, after the pointwise deletion
tolerance, sum in $j$ to $O(c^{-1} Z^{-1000}\mathcal D)$.
Chebyshev at $Z^{-10}$ and $c^{-1}\le 2Z^{100}$ give the stated
exception simultaneously in $c,m$ and all choices of deletions.

Also set
\[
 S_j=\frac1{Jn_j}\sum_l
 \big(|H_l^J f_j|^2+|L_{jl}|^2+|\mathcal M L_{jl}|^2\big).
\]
By spectral separation and the $L^2$ maximal inequality
(applied componentwise, the $L^2(\ell^2)$ case of \cite{FS}),
$\int S_j\lesssim\mathcal E_j(f_j)/n_j\lesssim|E_j|/n_j$.
Exclude $S_j>Z^{500}$.
Any fraction $u$ of the lengths in a window then contributes
$O((u S_j/c)^{1/2})$ by Cauchy--Schwarz, also for the full
masked sums after high passes.

Fix $c$. Round $m_0$ down to the nearest multiple $m_j$ of
$\Delta_j=cJ/128$. For $m\in\Delta_j\Z$ set
\[
 \widetilde I_j(m)=[m+cJ,m+2cJ+\Delta_j)\cap\Z,\qquad
 B_{j,m}=\frac1{cJ}\sum_{l\in\widetilde I_j(m)} b_{jl}.
\]
Each length belongs to exactly $129$ enlarged windows of
cardinality $129\Delta_j$. Hence for $s=1,2$,
$\sum_m B_{j,m}^s\lesssim (cJ)^{-1}\sum_l b_{jl}^s$ pointwise.
By \eqref{eq:maskappb} and \eqref{eq:coarseapp},
\begin{equation}\label{testvolume}
 \sum_m\int(B_{j,m}+B_{j,m}^2)\lesssim
 Z^\epsilon c^{-1}\mathcal E_j(f_j).
\end{equation}
Omit $j$ with $B_{j,m_j}<Z^{-B_1}$, $B_1>L+1000$.
Indeed $I_j(m_0)\subset\widetilde I_j(m_j)$, so
$b_{jl}>Z^{-L}$ on at most a fraction $Z^{L-B_1}$ of this
window. The contribution of this fraction is
$O((Z^{L-B_1}S_j/c)^{1/2})$, and on the rest use the deletion
bound for small $b_{jl}$.

Group the remaining $j>j_0$ by $B_{j,m_j}\in[b,2b)$, $b$ dyadic.
In each bin divide the positions in increasing depth order
into blocks $[L_0,2L_0)$, $L_0=1,2,4,\dots$, possibly ending
early. For some $c,b,L_0$ the corresponding sum of $U_j(c,m_0)$
has modulus greater than
\[
 t=y'=\frac{Y}{C c\log^3(2Z)}\ge Z^{-1},
\]
since each parameter has $O(\log(2Z))$ choices and the
sum of all omitted errors after multiplication by $c$ is
$O(Z^{-9})$. Blocks with $L_0=1$ cost $O(c^{-1}t^{-r}\mathcal D)$ by \eqref{onewindow}.
Fix the parameters with $L_0\ge2$, and call the points
realizing this block its witnesses.

\subsection*{Tests at earlier depths}
Use the $L_0/2$ indices $k$ in positions $[L_0/2,L_0)$ of the
same bin. Each gives $m=m_k$ and the dyadic square $Q$ of side
$2^{m+cK/4}$ containing the witness. For $j>k$ we have $\Delta_k\mid\Delta_j$, so rounding $m$
down to $\Delta_j\Z$ gives exactly $m_j$, and
$I_j(m)\subset\widetilde I_j(m_j)$. For $j\ge k$ and
$l\in\widetilde I_j(m_j)$ we have
\[
 l-\lceil J/Z^{120}\rceil
 \ge m+cJ-\Delta_j-\lceil J/Z^{120}\rceil>m+cK/4 .
\]
Hence all the coarse averages in these windows are constant on $Q$.
Thus $k,m,Q$ determine the first $2L_0$ later members of the
bin (or all if fewer), denoted $I_Q$. Indeed both the cutoff
$B_{j,m_j}\ge Z^{-B_1}$ and the bin condition are constant on $Q$,
and every $j>k$ automatically succeeds the initial index $j_0$.
The target block begins at most $L_0/2$ positions after $k$
and is a consecutive subinterval of $I_Q$. Its position in
$I_Q$ may still depend on the witness.

For a fixed large integer $N$ chosen below put
\[
 d_k=2^{-\lfloor cK/(1000N)\rfloor},\quad
 G_k=A^2 c^{-1-\alpha}/n_k,\quad
 D_{i,k}^j=(cK)^{1+\alpha}\mu(B(v_{ji},100d_k)).
\]
Use projective angles. For every interval $I$ of length $d_k$
containing $e_{ji}=v_{ji}^\perp$,
\begin{equation}\label{cellweight}
 \sum_{k'<j}D_{i,k'}^j\lesssim_N1,\qquad
 \sum_{j'>k}\frac{\#\{i':e_{j'i'}\in I\}}{n_{j'}}
 \lesssim P\mu(B(v_{ji},100d_k))\lesssim G_kD_{i,k}^j .
\end{equation}
For the first bound, $100d_{k'}\le200\cdot 2^{-cK'/(1000N)}$.
Apply \eqref{moment} at the distinct dyadic depths $cK'$ with
denominator $1000N$.
For the second, $1/n_{j'}$ is at most $CA/M$ times the
selected cell mass. These cells lie in the indicated ball by
\eqref{far} and have multiplicity $O(A)$ by \eqref{moment}.
The last comparison uses $n_k<2MK^{1+\alpha}$.
Set $B_2=B_1+100$ and
\[
 C_{jk}=Z^{-B_2}+\frac1{cJ}\sum_{l\in I_j(m)}\sum_i D_{i,k}^j b_{jli},
 \qquad C_Q=\sum_{j\in I_Q} C_{jk}.
\]
At a witness all $I_Q$ lie among the first $3L_0$ bin members.
For each such $j$ we can enlarge every $I_j(m_k)$ to the same
$\widetilde I_j(m_j)$ before summing in $k$. By \eqref{cellweight},
\begin{equation}\label{chargecol}
 \sum_{\text{tests}} C_Q\lesssim_N
 \sum_{j\text{ among first }3L_0}(L_0 Z^{-B_2}+B_{j,m_j})
 \lesssim L_0 b .
\end{equation}

\subsection*{Transfer to the test squares}
Write $g_{jli}=(1-P_{k,m})L_{jli}$ with low pass $P_{k,m}$
of kernel $\kappa_{2^{m+cK/8}}$. Its scale lies between $2^{m_0}$
and $2^l$ for $l\in I_j(m)$, $j>k$, as $0\le m_0-m<cK/128$.
By Cauchy--Schwarz,
\[
 \left|\frac{1}{cJ\sqrt{n_j}}\sum_{l\in I_j(m)} L_{jl}\right|^2
 \le S_j/c .
\]
Consequently \eqref{anchorlow} with envelope $2Z^{100} S_j$
and $C_6=500$ makes the low pass negligible for the full window
before any individual directions are dropped.

Starting at $Q$, subdivide $N$ times by the side ratio $\rho=d_k^4$.
The last side is
$\ell(Q)\rho^N\ge2^{m+cK(1/4-4/1000)}>2^{m_0}$.
For each square $F$
in this tree and $j>k$, $l\in I_j(m)$, apply Lemma~\ref{lowerbad}
to the squared profiles with both weights $1,D_{i,k}^j$,
deletion exponent $L+2$ and error $Z^{-B_2-10}$.
The arc count follows from \eqref{spread} and the individual
cutoff from \eqref{eq:maskappb} with exponent increased by one.
For fixed $j,l$ use the coarse square and long tile of side
$2^l\sigma_J$ and $2^l$, respectively, containing $Q$ for all
$F\subset Q$. Their profiles still apply when $10F$ crosses
the tile boundary since $\ell(Q)/2^l\ll 1$. Intersect the two retained lists and omit the whole
length at either failure. Denote the resulting set of triples $(j,l,i)$
by $\mathcal A(F)$. This choice is fixed on $F$.

For fixed $j,l,k,c$, the union of failed squares over all $m$
and levels has area $\lesssim Z^{C'}\mathcal E_{jl}/n_j$.
Indeed the two systems of weights are independent of $m$, and
the exceptional union in Lemma~\ref{lowerbad} includes all fine
sides. On maximal such squares \eqref{anchordensity} gives
a further factor $Z^{C''}/n_{j_0}$ for witnesses with first
index $j_0$, since each witness has $2^{m_0}$ bounded by the
side of its original failed square. Each lost length at the
witness is counted at least once in the sum of these indicators
over $l$, regardless of its chosen $m$. Integrate and divide
by $cJZ^{-1000}$. Thus witnesses
losing more than a fraction $Z^{-1000}$ of a window along
their chain cost at most
\[
 C Z^{C'+C''+1000}c^{-1}\mathcal E_j(f_j)/(n_j n_{j_0}).
\]
For fixed $j$, summation over $k,j_0,c$ costs at most
$O(Z^{C'+C''+1103-C_*})$ times $\mathcal E_j(f_j)/n_j$,
admissible by \eqref{far} since $C',C''$ are independent of $C_*$.

For $j>k$ define the function on the whole plane
\[
 V_j^Q=\frac1{cJ\sqrt{n_j}}
   \sum_{l\in I_j(m)}\sum_{i:(j,l,i)\in\mathcal A(Q)}g_{jli}.
\]
At remaining witnesses,
\begin{equation}\label{wapprox}
 |U_j(c,m_0)-V_j^Q|\lesssim Z^{-9}.
\end{equation}
Indeed rounding changes $O(cK)$ lengths, at cost
$O((KS_j/(Jc))^{1/2})$. Use the fraction estimate with
$u=Z^{-1000}$ for failed lengths and the simultaneous deletion
estimate on the rest. This remains true with the intersection
of the lists on the witness chain and the large profile values
removed, since $2(N+1) Z^{-L-2}\le Z^{-L}$ and the large
profiles are controlled separately by $V_0$ in
Lemma~\ref{lem:maskapp}. We use these pointwise changes only
in the counting argument. The Fourier estimate below uses
the fixed functions $V_j^Q$.

For $\mathcal I\subset I_Q$ we have
\begin{equation}\label{besseltile}
 \frac1{|Q|}\int_Q\Big|\sum_{j\in\mathcal I}V_j^Q\Big|^2
 \lesssim_N Z^\epsilon G_k\sum_{j\in\mathcal I} C_{jk}.
\end{equation}
Multiply by a Schwartz cutoff $\psi_Q$ of scale $\ell(Q)$,
at least one in modulus on $Q$, with Fourier radius
$\ell(Q)^{-1}$. The strips of width $O(2^{-l})$ above radius
$2^{-m-cK/8}$ then have angular error $O(2^{-cK/8})\ll d_k$.
Hence groups in successive angular intervals of length $d_k$
have bounded Fourier overlap. Within each group use Cauchy--Schwarz
with weights $q_\nu=(cJ n_j)^{-1}$ on $\sqrt{n_j}g_{jli}$,
$\nu=(j,l,i)$. The total weight is $\lesssim G_kD_{i,k}^j$
for each term by \eqref{cellweight}, since summation of
$q_\nu$ over the lengths gives $1/n_j$ per direction before
deletion. Indeed, for a group $\mathcal G$,
\[
 \Big|\sum_{\nu\in\mathcal G}q_\nu\sqrt{n_j}\,g_{jli}\Big|^2
 \lesssim G_k\sum_{\nu\in\mathcal G}
       \frac{D_{i,k}^j}{cJ}|g_{jli}|^2 .
\]
Integrate against $|\psi_Q|^2$ and sum over groups by
Plancherel. Thus it suffices per $j,l$ that
\[
 \sum_{i:\nu\in\mathcal A(Q)} D_{i,k}^j
 \frac{\|\psi_Q g_{jli}\|_2^2}{|Q|}
 \lesssim Z^\epsilon\sum_i D_{i,k}^j b_{jli}+Z^{-B_2}.
\]
This is the transfer estimate by slicing on concentric dyadic
dilates up to side $2^l\sigma_J/100$, using the supremum in
Lemma~\ref{lowerbad} and summing the Schwartz decay. Beyond
that side use $|g_{jli}|\lesssim1$, $n_j\le J^3$ and
$2^l\sigma_J/\ell(Q)\ge2^{cJ/2}$.

\subsection*{Density of witnesses}
Let $E_Q$ consist of the remaining witnesses using the test
$k,m,Q$. We claim
\begin{equation}\label{largetile}
 |E_Q|\lesssim_\epsilon Z^{24\epsilon}|Q|G_k C_Q
 \min\{t^{-2}, L_0^2 b t^{-4}\}.
\end{equation}
On $E_Q$ some consecutive sum of $V_j^Q$ exceeds $t/2$ in
modulus by \eqref{wapprox}. The Rademacher--Menshov argument
\cite{Zyg} applied to \eqref{besseltile} and Chebyshev's inequality
for the maximum of these sums give the first bound at a cost of
$O(\log^2(2Z))$, since each interval is a union of at most
two dyadic blocks per level. Apply Cauchy--Schwarz across
levels and sum \eqref{besseltile} over disjoint blocks within
each level. If $t\le Z^{10\epsilon}L_0\sqrt b$, the resulting
bound also gives the fourth power since
$t^{-2}\le Z^{20\epsilon} L_0^2 b t^{-4}$ and
$\log^2(2Z)\lesssim_\epsilon Z^\epsilon$.

Otherwise use all triples with $j\in I_Q$, $l\in I_j(m)$,
and $q_\nu=(cJ n_j)^{-1}$. Put $p_\nu=q_\nu/(2L_0)$,
so $\sum p_\nu\le1$. Partition the angular coordinate into cells of
length $d_k$. For the cell $I(\nu)$ containing $e_{ji}$ let $W_\nu$ be its total weight, bounded by
$C G_kD_{i,k}^j/L_0$. Let $X_\nu$ be the scalar profile on
the long tile multiplied by $\sqrt{n_j}$ and capped at $Z^{C_9}$,
evaluated at $2^{-l}e_{ji}\cdot(x-y_T)$ for the center $y_T$
of the long tile. Set
\[
 a_\nu(F)=Z^{-B_2-10}+|F|^{-1}\int_{10F} X_\nu^2 .
\]
Slicing $10F$ bounds the integral average by $C n_j$ times
the corresponding fine average in \eqref{lowertransfer}.
Thus the two transfers give
\begin{equation}\label{largeenergies}
 \sum_{\mathcal A(F)}p_\nu a_\nu(F)\lesssim Z^\epsilon b,
 \qquad
 \sum_{\mathcal A(F)}p_\nu W_\nu a_\nu(F)
 \lesssim_N Z^\epsilon G_k C_Q/L_0^2 .
\end{equation}
For the first inequality the main term is bounded by
$C Z^\epsilon(2L_0)^{-1}\sum_{j\in I_Q}B_{j,m_j}$, since
$I_j(m)\subset\widetilde I_j(m_j)$, and $B_{j,m_j}<2b$.
For the second, substitute the upper bound on $W_\nu$ before
the transfer. This gives at most
\[
 \frac{C_N G_k}{L_0^2}\sum_{j\in I_Q}
 \frac1{cJ}\sum_{l\in I_j(m)}
 \left(Z^\epsilon\sum_i D_{i,k}^j b_{jli}+Z^{-B_2-10}\right).
\]
In this second estimate the floor added to $a_\nu(F)$ costs at most
$C_N Z^{-B_2-10}G_k/L_0$, since $D_{i,k}^j\lesssim_N1$.
This is absorbed by $C_Q\ge Z^{-B_2}$ for nonempty lists
and $L_0\le Z$.

At a witness, the triangle inequality and \eqref{wapprox}
for the chain with large profile values omitted give
$\sum p_\nu X_\nu(x)\ge\lambda=t/(4L_0)$ over triples retained
throughout. Indeed the target sum exceeds $t/2$ after
the changes, and each surviving triple contributes at most
$q_\nu X_\nu(x)$ in modulus. Terms with $X_\nu(x)\le\lambda/2$ contribute
at most $\lambda/2$ to the weighted sum with weights $p_\nu$.
At some height $v=2^a\lambda/2$, $a\ge0$ integer,
the marks $X_\nu(x)>v$ have weight $\gtrsim\lambda/(v\log Z)$
by dyadic summation up to the cap. Choose
$N>(B_2+2C_9+20)/\epsilon$, possible since the profile exponents
are independent of $N$. For each mark some pair of successive squares
$F\supset F'$ satisfies $a_\nu(F')\le Z^\epsilon a_\nu(F)$
since
\[
 \prod_{F\supset F'}\frac{a_\nu(F')}{a_\nu(F)}
 \le (100Z^{2C_9}+1)Z^{B_2+10}< Z^{N\epsilon}
\]
along the chain from $Q$ to the last square.
At a common step and in one dyadic bin $D'\le a_\nu(F)<2D'$
the marked weight is at least
\[
 H=c_N\lambda/(v\log^2 Z).
\]

Fix the height, parent and bin. Use all triples retained at
the parent in this bin. Their total weight $\chi$ and sum
$S$ of squared angular cell weights satisfy by \eqref{largeenergies}
\[
 \chi\lesssim Z^\epsilon b/D',\qquad
 S\lesssim_N Z^\epsilon G_k C_Q/(L_0^2D').
\]
Indeed if $w_I$ denotes the weight of this sublist in a
cell $I$, then $S=\sum_\nu p_\nu w_{I(\nu)}$ on the sublist
and $w_{I(\nu)}\le W_\nu$. Also $S\le\chi\max W_\nu
\lesssim_N G_k\ll H^2$ by \eqref{far}, since
$G_k\lesssim Z^{136-C_*}$, $\lambda\ge Z^{-2}/4$ and
$v\le Z^{C_9}$.
Assume $\chi\ge H$. In centered unit coordinates on $F$
write $X_\nu(y_F+\ell(F)z)=\widetilde X_\nu(e_{ji}\cdot z)$.
Periodize the indicators of $\{\widetilde X_\nu>v\}\cap[-2,2]$
with period $100$. Keep only cells of length $\rho/8$ with average
at most $C Z^\epsilon D'/v^2$. Every specified mark survives,
since each scalar fiber in its cell crosses $10F'$ in length
$\gtrsim\rho$ and $a_\nu(F')\le2Z^\epsilon D'$. In fact, in
these coordinates the length of the marked part of that scalar
cell, times $\rho v^2$, is at most $C\rho^2 a_\nu(F')$.
This filtering rule uses only the parent, height and bin.
The resulting averages on intervals of length $\rho$ are
$\le h=C' Z^\epsilon D'/v^2$. Thus
\[
 (1+\log(2\chi/H))\chi h/H
 \lesssim_N(\log Z)^3 Z^{2\epsilon} b/(\lambda v)\ll1
\]
by $t>Z^{10\epsilon}L_0\sqrt b$. Lemma~\ref{weightedcount}
bounds the relative area in this parent by
\[
 C(\log Z)^6\chi S h^2/H^3
 \lesssim_N (\log Z)^{12} Z^{4\epsilon}
 \frac{bG_k C_Q}{L_0^2\lambda^4},
\]
as the two factors $1/D'$ cancel $(D')^2$ in $h^2$, leaving
$\lambda^{-3}v^{-1}\le2\lambda^{-4}$. The parents at each level
are disjoint. Summing over $N$ levels and $O_N(\log^2 Z)$
height and bin pairs proves \eqref{largetile}, since
$L_0^{-2}\lambda^{-4}=4^4 L_0^2 t^{-4}$.

\subsection*{Summing the tests}
Let $E$ be the remaining witness set for this block.
Even if only $L_0/4$ tests per witness are kept,
\eqref{chargecol} and Cauchy--Schwarz give on $E$
\begin{equation}\label{testsum}
 \sum_{k,m,Q}\one_{E_Q} B_{k,m}^s/C_Q
 \gtrsim_N L_0 b^{s-1},\qquad s=1,2 .
\end{equation}
Indeed the sum of the reciprocals of the retained $C_Q$ is
at least $(L_0/4)^2$ divided by the sum in \eqref{chargecol},
and $B_{k,m}\ge b$. Here $E_Q$ is restricted to witnesses
keeping that test. Omit empty tests. For $s=2$ the integral
of each summand is bounded by
\[
 \frac{B_{k,m}^2}{C_Q}|E_Q|
 \lesssim_\epsilon Z^{24\epsilon} G_k L_0^2 b\, t^{-4}
       \int_Q B_{k,m}^2 ,
\]
by constancy on $Q$ and \eqref{largetile}. For fixed $k,m$
the test squares are disjoint. Dividing by $L_0 b$ gives
\begin{equation}\label{blockcost}
 |E|\lesssim_\epsilon Z^{24\epsilon} A^2 c^{-1-\alpha}
 L_0 t^{-4}\sum_k n_k^{-1}\sum_m
 \int_{\text{retained squares}} B_{k,m}^2 .
\end{equation}
Using also $s=1$ with the first density bound and then
\eqref{testvolume} gives
\begin{equation}\label{stronglarge}
 |E|\lesssim_\epsilon Z^{25\epsilon} A^2 c^{-2-\alpha}
 \mathcal D\min\{L_0^{-1}t^{-2}, L_0 t^{-4}\}.
\end{equation}
Taking the geometric mean gives $t^{-3}$. For the fourth power
use $L_0\lesssim P$.
Substituting $t$ leaves positive powers $1-\alpha$ and
$2-\alpha$ of $c$, respectively. For singletons use
$c^{-1}t^{-r}\lesssim c^{r-1}(\log(2Z))^{3r}Y^{-r}$
and $Y^{4-r}\le Z^{\eta/4}$. The sums in $c$ are geometric.
The threshold factors and the number of bins and blocks together
cost at most $C(\log(2Z))^{14}$, absorbed by $Z^{\eta/2}$.
Since $25\epsilon<\eta/4$, this proves both claims.
\end{proof}

\section{Localized orthogonality}\label{sec:reuse}

We first prove the second moment in \eqref{eq:coarseapp}.
When several lists act on the same input we can also sum
these moments away from regions determined by the deeper lists.
We localize the input in space and frequency. Spatial separation
then controls the pairs whose frequency bands overlap.
Throughout, $k$ indexes the depth $K=2^k$, and
$\sigma_K=2^{-\lceil K/Z^{120}\rceil}$ is the mesh in units of
the current length. The radius of the scalar average is between
$100\sigma_K$ and $200\sigma_K$.

\begin{lemma}\label{lem:reuse}
Use the profiles of Lemma~\ref{lem:maskapp} at lengths $2^l$,
with $C_0=120$ and either convention for the averages.
Take $|f|\le1$, $f\in L^2$ and at most $Z$ depths
$K=2^k$ satisfying \eqref{far}, with a fixed direction list
at each depth across all lengths. In one chart write
$e_i=(1,\tau_i)/\sqrt{1+\tau_i^2}$, $|\tau_i|\le1/2$.
Assume projective separation $r_K=2^{-K/D}$,
and at most $Z^{C_3}$ slopes per interval of length
$10\max(r_K,\sigma_K)$. This follows from separation and the
color bound of the profile lemma for some fixed $C_3$.
Write $b_{kl}=\sum_i b_{kli}$ with $b_{kli}\lesssim Z^B/n_k$.
All exponents here are fixed before $C_*$. At each length,
\[
 \int b_{kl}^2\lesssim(1+\log Z)^2\sum_i\|T_{i,l}f\|_2^2 .
\]
For the joint estimate put $\mathcal N_{kl}=[K-l-4,2K-l+4]$ and $s_{kl}=2^{l-K/4}$.
There are sets $\mathcal U_{kl}$ with
\begin{equation}\label{reusecover}
 \left|\bigcup_{k,l}\{x:\operatorname{dist}(x,\mathcal U_{kl})<2s_{kl}\}\right|
 \lesssim Z^{C_1}\|f\|_2^2
\end{equation}
for a fixed $C_1$. On any subfamily of depths take measurable
$\mathcal W_{kl}$ satisfying, within this subfamily,
\begin{equation}\label{reuseavoid}
 \operatorname{dist}(\mathcal W_{kl},\mathcal U_{k'l'})\ge s_{k'l'}
 \quad\text{if } k'>k,\quad
 \mathcal N_{kl}\cap\mathcal N_{k'l'}\ne\varnothing .
\end{equation}
Then, summing on that subfamily,
\begin{equation}\label{reusebound}
 \sum_k K^{-1}\sum_l\int_{\mathcal W_{kl}} b_{kl}^2
 \lesssim (1+\log Z)^2\|f\|_2^2 .
\end{equation}
\end{lemma}

\begin{proof}
\emph{Splitting the directions.}
Fix $k,l$, suppress these indices, and write $n=n_k$,
$b=\sum_i b_i$, $h_i=T_{i,l}f$, $\mathcal E=\sum_i\|h_i\|_2^2$.
Set
\[
 m=\lfloor n Z^{-B-10}\rfloor,\qquad
 D_*=\lceil\log_{5/4}(n/m)\rceil+1\lesssim1+\log Z .
\]
Take a grid consisting of the extreme slopes and every
$\lfloor m/100\rfloor$-th slope in rank order. At each node
of a binary tree, starting with the whole list, stop if its
size $N$ is at most $m$. Otherwise take a shortest interval
$[a-d,a+d]$ with grid endpoints containing at least
$\lfloor N/4\rfloor$ node slopes. Thus $d\ge\max(r_K,\sigma_K)$
by the count and $m\gg Z^{C_3}$. Any shorter interval contains
at most $N/4+2m/100$ node slopes, by rounding its endpoints
inwards. The rounding loses at most $m/100$ ranks at
each end even when the node is a nonconsecutive subset of the
original list. In particular $[a-3d/2,a+3d/2]$ contains at most
$.54N$ by bisection.

Choose uniformly one of the $D_*$ equal shells partitioning
$d<|\tau-a|\le3d/2$, independently at each split.
Write $I_1,S,I_2$ for the indices with $|\tau_i-a|$ below, in
or above the chosen shell, using shells open on the left and
closed on the right. The children $I_1\cup S,I_2\cup S$ have
sizes at most $.54N$ and $N-\lfloor N/4\rfloor$, respectively,
both at most $.8N$. Thus all paths reach size at most $m$
within $D_*$ steps. Freeze leaves until level $D_*$. Given the
node, an occurrence of $i$ is copied twice only when $i\in S$,
with probability at most $1/D_*$. Conditional expectation
therefore bounds the expected multiplicity of each index by
$(1+1/D_*)^{D_*}\le e$ at every level. Expanding the square of each node sum gives
\begin{equation}\label{reusecross}
 b^2\le C Z^{-10} b+
 2\mathbb E\sum_{\rm splits}
       \Big(\sum_{I_1}b_i\Big)\Big(\sum_{I_2}b_i\Big).
\end{equation}
Indeed the two child squares cover all other products, and
the expected sum of leaf squares is at most $em(\max b_i)b$.
There are $O(n/m)$ grid points and hence $O((n/m)^2)=Z^{O(1)}$
possible centers $a$ over \emph{all} trees and lengths at this depth.
This count will be used for a maximal estimate, whereas the
expected multiplicity will be used for the energy estimate.

\emph{Local product estimate.}
Partition $I_2$ into shells $S_\Delta$ where
$\Delta\le|\tau_i-a|<2\Delta$, $\Delta=2^p d$, $p\ge0$.
For each nonempty shell set
\[
 A_\Delta=\begin{pmatrix}\Delta&0\\-a&1\end{pmatrix},
 \qquad \Phi=2^l A_\Delta^T,\qquad
 w_i=A_\Delta e_i/|A_\Delta e_i|.
\]
On both groups $I_1,S_\Delta$,
\[
 |A_\Delta e_i|=\frac{\sqrt{\Delta^2+(\tau_i-a)^2}}{\sqrt{1+\tau_i^2}}
 \asymp\Delta,\qquad
 A_\Delta^{-T}v_i=\pm\frac{|A_\Delta e_i|}{\Delta}w_i^\perp .
\]
The transformed slopes
$(\tau_i-a)/\Delta$ are bounded and the gap across groups
is at least $1/(2D_*)$ for $\Delta=d$ and $1/4$ otherwise.

Tile the transformed plane by unit squares $Y$ with centers
$y_Y$. For $W_Y(y)=(1+|y-y_Y|)^{-10}$ write
$E_{i,Y}=\int W_Y|h_i\circ\Phi|^2$ and $E_{I,Y}=\sum_{i\in I}E_{i,Y}$.
We have
\begin{equation}\label{reuseproduct}
 \int_Y \Big(\sum_{I_1}b_i\circ\Phi\Big)
          \Big(\sum_{S_\Delta}b_i\circ\Phi\Big)
 \lesssim D_* E_{I_1,Y} E_{S_\Delta,Y}.
\end{equation}
To see this, let $F_i$ be the supremum of the absolute
masked high passes, including the masked function itself,
composed with $\Phi$. The subtracted low passes vanish for
smoothing lengths above $C2^{-K}$ in units of $2^l$, since
the masked pieces have frequency radii at least $2^{K-l-2}$. Hence $\int W_Y F_i^2\lesssim E_{i,Y}$.
Indeed $|L_i|\le |h_i|$, and commuting $W_Y^{1/2}$ through
the absolute kernels costs $(1+|z|)^5$ at displacement $z$.
Since $2^{-K}\|A_\Delta^{-1}\|\lesssim1$, these kernels are
still dominated by transformed Schwartz majorants, whose
maximal convolution is bounded on $L^2$ by linear conjugation.

Each transformed high pass has transverse frequency width
$O(1)$. Thus
\[
 V_i(u)=\one_{|u|\le C}\sup_{|v|\le C}
 F_i(y_Y+u w_i+v w_i^\perp)^2,\qquad
 \int V_i\lesssim E_{i,Y},
\]
by transverse reproduction with rapid decay before taking
the supremum. For $y\in Y$ and $\zeta_i=\sigma_K/|A_\Delta e_i|$,
\[
 b_i(\Phi y)\lesssim \zeta_i^{-1}\!
 \int_{|z|\le C'\zeta_i} V_i(w_i\cdot(y-y_Y)+z)\,dz .
\]
Indeed the points sampled by the profile on the original tile
are of the form $\Phi y+2^l(t e_i+b'v_i)$ with
$|t|\lesssim\sigma_K$, $|b'|\lesssim1$, including rounding.
In $y$ coordinates the displacement is $A_\Delta^{-T}(t e_i+b'v_i)$.
Its norm is $O(1+\sigma_K/\Delta)$, and its component along
$w_i$ is precisely $z=t/|A_\Delta e_i|$. Thus the normalized
scalar measure $dt/\sigma_K$ becomes $dz/\zeta_i$. Choosing $C$
large enough now works for all original tiles meeting $\Phi Y$.
Write the majorant just obtained as $V_i^*(w_i\cdot(y-y_Y))$,
where $\|V_i^*\|_1\lesssim E_{i,Y}$. For $i\in I_1$ and
$j\in S_\Delta$ the integral of the product of these majorants
over the entire plane equals
$\|V_i^*\|_1\|V_j^*\|_1/|\det(w_i,w_j)|$.
The slope gap bounds the reciprocal determinant by $O(D_*)$,
proving \eqref{reuseproduct}.

For any $I\subset I_1\cup S_\Delta$ we also have
\begin{equation}\label{reusepl}
 \sum_{i\in I}\int W_Y |(T_{i,l}g)\circ\Phi|^2
 \lesssim \int W_Y|g\circ\Phi|^2 .
\end{equation}
As in Section~\ref{secone}, the transformed symbols are disjoint
with bounded derivatives of each fixed order since
$|A_\Delta^{-T}v_i|+2^{-K}\|A_\Delta^{-1}\|\lesssim1$. Weighted
Plancherel for an input supported on a unit square gives
decay $(1+|z|)^{-20}$ in the vector $L^2$ norm on a square
translated by $z$. Conjugating by $W_Y^{1/2}$ and summing
by Young's inequality gives \eqref{reusepl}. Thus
$E_{I_1,Y}\lesssim1$. Sum \eqref{reuseproduct} over $Y$
and restore the Jacobian. Bounded overlap of the weights
and disjointness of the outer shells give cost
$O(D_*\sum_{I_2}\|h_i\|_2^2)$ per split. Since
$\int b\lesssim\mathcal E$, expected multiplicity in
\eqref{reusecross} gives $\int b^2\lesssim D_*^2\mathcal E$.
This proves \eqref{eq:coarseapp} independently of
Section~\ref{synth}.

\emph{Localizing the outer energy.}
Call $Y$ dense if the average of $|f|^2$ on
$\Phi(Z^{10}Y)$ is at least $Z^{-30}$, using concentric
dilations. Let $\mathcal U_{kl}$ be the union of
$\Phi(Z^{20}Y)$ over all dense tiles and all splits and
shells. For fixed $a$ the shear
$(x_1,x_2)\mapsto(x_1+a x_2,x_2)$ makes all these rectangles
axis-parallel. A fixed further dilation covers the required
neighborhoods since the least singular value of $\Phi$ is
$\gtrsim 2^l r_K$. On each such dilation the corresponding
strong maximal function of $|f|^2$ is $\gtrsim Z^{-50}$.
This is the strong maximal operator of \cite{JMZ} in the
sheared coordinates. Its $L^2$ bound follows by successively
taking the two one-dimensional maximal functions. This bound,
$\|f\|_4^4\le\|f\|_2^2$ and the polynomial
number of centers and depths give \eqref{reusecover}.

Take smooth multipliers $P_{kli}$ equal to one on the supports
of $T_{i,l}$, using radial cutoffs within $\mathcal N_{kl}$
in logarithmic radius and disjoint projective bumps of radius
$r_K/4$ about the directions. This is possible since the
original angular widths are $O(2^{-K})$. Write $P_i=P_{kli}$
and put
\[
 V_{kl}=\mathcal U_{kl}\cap
 \{x:\operatorname{dist}(x,\mathcal W_{kl})<C Z^{10}2^l\}.
\]
Then
\begin{equation}\label{reusedense}
 \int_{\mathcal W_{kl}} b^2\lesssim D_*^2
 \sum_i\left(\|\one_{V_{kl}}P_i f\|_2^2
                  + Z^{-10}\|P_i f\|_2^2\right).
\end{equation}
In fact on non-dense tiles $E_{I_1,Y}\lesssim Z^{-10}$
by \eqref{reusepl}, splitting at $Z^{10}Y$. On dense tiles
with $\Phi Y$ meeting $\mathcal W_{kl}$, use
\eqref{reusepl} separately for each outer $i$ with $g=P_i f$,
since $T_{i,l}P_i=T_{i,l}$. Then $\Phi(Z^{10}Y)\subset V_{kl}$
as $\|\Phi\|\lesssim 2^l$, and the weights outside
their respective $Z^{10}Y$ sum pointwise to $O(Z^{-80})$.
Consequently for each $i\in S_\Delta$,
\[
 |\det\Phi|\sum_{\substack{Y\ \mathrm{dense}\\
                    \Phi Y\cap\mathcal W_{kl}\ne\varnothing}}
 E_{i,Y}
 \lesssim \|\one_{V_{kl}}P_i f\|_2^2+Z^{-80}\|P_i f\|_2^2 .
\]
At a given split $i$ occurs in at most one outer shell. The
right side is independent of that split, so taking expectations
costs $O(D_*)$ over all levels, in addition to $D_*$ from
\eqref{reuseproduct}. The leaf and non-dense terms are bounded
using $\|h_i\|_2\lesssim\|P_i f\|_2$. This proves \eqref{reusedense}.

\emph{Almost orthogonality.}
Set $\mathcal P_{kl}g=(\one_{V_{kl}}P_{kli}g)_i$. Disjointness
and $O(K)$ radial overlap in $l$ give, even without the
spatial restrictions,
\begin{equation}\label{reusePnorm}
 \|\mathcal P_{kl}g\|_2^2+
 K^{-1}\sum_u\|\mathcal P_{ku}g\|_2^2\lesssim\|g\|_2^2.
\end{equation}
Stack $K^{-1/2}\mathcal P_{kl}$ over the chosen depths and
finitely many lengths to form $\mathcal T$. The diagonal
depth blocks of $\mathcal T\mathcal T^*$ have bounded norm.
For $k'>k$ only intersecting bands contribute, so
$l'-l\ge K'-2K-8$, $K'=2^{k'}$. Thus
$CZ^{10}2^l\ll s_{k'l'}$ by \eqref{far}, and
\eqref{reuseavoid} separates $V_{kl},V_{k'l'}$ by at least
$s_{k'l'}/2$.

On each common dyadic frequency annulus rescaled to unit
radius the symbol of $P_{kli}P_{k'l'i'}^*$ has
derivatives of order $a$ bounded by $C_a 2^{aK'/D}$,
taking standard scaled radial cutoffs. The separation in
these units is $\gtrsim 2^{3K'/4}$. Integration by parts
to order $200$ and summation over $O(K')$ annuli give,
for the convolution kernel $H$ of this composition,
\begin{equation}\label{reusetail}
 \int_{|x|\ge s_{k'l'}/2}|H(x)|\,dx
 \lesssim K' 2^{200K'/D}(2^{3K'/4})^{-198}\lesssim 2^{-100K'}.
\end{equation}
The spatial restrictions ensure that in each
composition only the displayed tail of $H$ is used. Young's
inequality bounds its $L^2$ operator norm by the same quantity.
The overlap condition reads
\[
 K'-2K-8\le l'-l\le 2K'-K+8.
\]
Hence each row or column of the block has $O(K')$ opposite
lengths, each with $O(2^{K'/D})$ directions by separation.
Apply the row and column sum test to the matrix of component
norms to obtain depth block norm $O(2^{-90K'})$, even before
the factors $(KK')^{-1/2}$. The sum over all off-diagonal
blocks is bounded by $C\sum_{k'\ge1} k'2^{-90\cdot2^{k'}}$.
Together with the diagonal bound this gives
$\|\mathcal T\|\lesssim1$ uniformly.
Apply this to the first term of \eqref{reusedense} and
\eqref{reusePnorm} at each of at most $Z$ depths to the
second. Monotone convergence proves \eqref{reusebound}.
\end{proof}

\section{Summing over input heights}\label{reuseapp}
Use indices $\mathcal J$ satisfying \eqref{far}, with the same representatives at all heights.
Let $|v_t|\le\one_{E_t}$ for finitely many $t\in\Z$,
$\sum_t2^t|E_t|\le2$, and set
\[
 d_j^*=\lfloor\log_2 n_j\rfloor,\qquad
 W^h=\sum_j R_J[c^{h,j}]v_{h-d_j^*}/\sqrt{n_j},
 \quad |c_i^{h,j}|\le1.
\]
In the notation of Section~\ref{synth}, take $f_j=v_{h-d_j^*}$
at height $h$. Each $v_t$ occurs once per depth, at $h=t+d_j^*$.
Thus \eqref{schurrows} and $2^{d_j^*}\le n_j$ give
\begin{equation}\label{hsums}
 \sum_h2^h\mathcal D_*(h)\lesssim A,\qquad
 \sum_h2^h\mathcal F(h)\lesssim P
\end{equation}
since $\#\mathcal J\lesssim P$. More explicitly, the energy term is
\[
 \sum_h 2^h\mathcal D(h)
 =\sum_t2^t\sum_j\frac{2^{d_j^*}}{n_j}\mathcal E_j(v_t)
 \lesssim A\sum_t2^t|E_t|.
\]
Replacing $\mathcal E_j(v_t)$ by $|E_t|$ bounds the weighted
sum of $\mathcal F(h)$ by $O(P)$, and $Z^{-10}P\lesssim A$.

\begin{proposition}\label{refinedfour}
For every $\eta>0$, with the auxiliary parameters chosen accordingly,
\begin{equation}\label{jointfour}
 \sum_h2^h |\{|W^h|>Y\}|
 \lesssim_\eta Z^\eta A^2 P Y^{-4},\qquad 1\le Y\le Z^8 .
\end{equation}
\end{proposition}
\begin{proof}
Follow the proof of \eqref{strongfour}. Individual terms,
blocks with $L_0<8$ and preliminary exceptions are covered
by \eqref{onewindow}, the radial bound and \eqref{hsums},
taking $r$ close enough to four. Fix $c$, a bin and $L_0\ge8$.
Number all depths by increasing rank, independently of bins.
Among the tests $k$ at bin positions $[L_0/2,L_0-1)$,
at least $L_0/4$ have rank gap to the next bin member $j$
at most $R=\lceil CP/L_0\rceil$. Indeed these gaps sum to
$O(P)$. Use these tests, so $j$ is itself a test strictly
before the target block.

Write $y'$ for the block threshold to reserve $t$ for input
levels. For each $v_t$ apply Lemma~\ref{lem:reuse} in each rank
class modulo $2R$, taking height $h=t+d_k^*$ at depth $K$.
Form $\mathcal W_{kl}$ by removing from the plane all open
$s_{k'l'}$-neighborhoods of the sets $\mathcal U_{k'l'}$
specified by \eqref{reuseavoid}. Keep a test square $Q$ only if it
lies in $\mathcal W_{kl}$ for every $l$ in $B_{k,m}$.
Then
\begin{equation}\label{volreused}
 \sum_h2^h\sum_k n_k^{-1}\sum_m
    \int_{\text{kept squares}} B_{k,m}^2
 \lesssim (1+\log Z)^2 c^{-1} R .
\end{equation}
To see the normalization, fix $t$ and one rank class. For each
$k$ in that class take $h=t+d_k^*$. Then
\[
 \frac{2^h}{n_k}\sum_m\int_{\text{kept squares}} B_{k,m}^2
 \lesssim\frac{2^t}{cK}
 \sum_m\sum_{l\in\widetilde I_k(m)}\int_{\mathcal W_{kl}} b_{kl}^2
 \lesssim\frac{2^t}{cK}\sum_l\int_{\mathcal W_{kl}} b_{kl}^2 ,
\]
by Cauchy--Schwarz and the bounded multiplicity of the enlarged
windows. Sum in $k$ by \eqref{reusebound}, then in $t$ using
$\sum_t2^t\|v_t\|_2^2\le2$, and finally over the $2R$ classes.
The regions for a fixed $t$ in one class are chosen simultaneously
at the different heights, as required by \eqref{reuseavoid}.
For the sets $E(h)$ of witnesses keeping all selected tests,
\eqref{blockcost} therefore gives
\[
 \sum_h 2^h|E(h)|\lesssim Z^{O(\epsilon)} A^2 c^{-2-\alpha} L_0 R (y')^{-4}.
\]
Since $L_0 R\lesssim P$, summation as in \eqref{strongfour}
gives \eqref{jointfour} for these witnesses.

Consider a lost test at $k$. Some later $k'$ in its rank
class has a band at $l'$ meeting one at $l$ in the enlarged
window. Then $k'>j$ and
\[
 l'-K'/4\ge l+3K'/4-2K-8>m_0+10J
\]
by \eqref{far}. Both $k$- and $j$-test squares contain
the witness and have side at most $2^{m_0+J}$.
Since $l\ge m_0$ and $K'/J\ge Z^{C_*}$, the sum of these
diameters is smaller than $s_{k'l'}$. Thus the entire $j$-square
lies in the doubled neighborhood from \eqref{reusecover} for $v_t$,
$t=h-d_k^*$. For fixed $h,k,j$ their union has area
$\lesssim Z^{C_1}|E_t|$. The covering here uses the input at
$k$ even though we estimate density at $j$.

On each such $j$-square, witnesses assigned to it have
relative area $\lesssim Z^{C_2}/n_j$ by \eqref{largetile},
since $y'\ge Z^{-1}$ and all charges and energies are
polynomially bounded. To sum this estimate despite varying
roundings, take the maximal dyadic squares $S$ of the union,
which exist by finite area. For side $U$ of $S$ we use
\begin{equation}\label{localcoarse}
 \sum_{m:\,2^{m+5J}\le U}\int_S B_{j,m}\lesssim c^{-1}|S|.
\end{equation}
Indeed all lengths here satisfy $2^l\le U$, each with bounded
multiplicity. The scalar majorization proving \eqref{reuseproduct}
with identity matrix and slicing bounds the integral of
$\sum_i b_{jli}$ on a square of side $2^l$ by the corresponding
weighted integral of $\sum_i|T_{i,l}^J f_j|^2$ with decay of order ten.
Summing on a tiling meeting $S$ leaves weight
$O((1+\operatorname{dist}(x,S)/U)^{-8})$. Apply \eqref{anchorloc}
on concentric dyadic dilates, summing the factors
$2^{-8p}2^{2p}$, then divide by $cJ$.

At each rounding the distinct assigned squares are disjoint
and $B_{j,m}\ge b\gtrsim Z^{-B_1}$ on them. Denoting these
squares inside $S$ by $\mathcal Q_m(S)$, we obtain
\[
 \sum_{m:\,2^{m+5J}\le U}\sum_{Q\in\mathcal Q_m(S)} |Q|
 \le b^{-1}\sum_{m:\,2^{m+5J}\le U}\int_S B_{j,m}
 \lesssim (bc)^{-1}|S|.
\]
The remaining $m$ satisfy
$\log_2 U-5J<m\le\log_2 U-cJ/4$, hence there are only
$O(1/c)$ of them by the spacing $cJ/128$. Multiply this
total area bound by the density bound and sum over disjoint
maximal $S$. Thus lost witnesses
for fixed $h,k,j$ cost at most $Z^{O(1)}|E_t|/n_j$.
Summing first in $h$ gives
\[
 \frac{Z^{O(1)}}{n_j}\sum_h 2^h|E_{h-d_k^*}|
 \lesssim Z^{O(1)}\frac{n_k}{n_j}
 \lesssim Z^{O(1)}(K/J)^{1+\alpha}
\]
by the common count ratio. All polynomial exponents here
are independent of $C_*$. There are at most $Z^2$ pairs $k,j$
and $O(\log^3(2Z))$ choices of $c,b,L_0$. By \eqref{far} we
can choose $C_*$ so that their total cost is $O(Z^{-40})$,
which suffices since $Y^{-4}\ge Z^{-32}$.
\end{proof}

\section{Summation for \texorpdfstring{$0<\alpha<1/3$}{alpha below 1/3}}\label{mixsum}
Choose $\max(q,7/2)<u<4$ and put $\beta=1/2-1/u$.
In Section~\ref{sec:schurapp} choose $Z=(C_D(2+A+P))^b$ with
$b>1$ so large that $5b(\beta-\gamma)>10$.
Writing $V=2^\ell$, we obtain from \eqref{schurtail}
\[
 \sum_{V>Z^5} V^\gamma|\mathcal B_\ell|
 \lesssim_{q,u} P Z^{-5(\beta-\gamma)}\lesssim_q P^{-8}.
\]
For negative shifts \eqref{schurcentral} gives
$O_q(\sqrt A\log Z)$ since $\sum_{\ell<0}(1+|\ell|)2^{\gamma\ell}<\infty$.

For $1\le V\le Z^5$, substitute $d=t+d_j^*$ in \eqref{pairing}.
With $W^d$ from Section~\ref{reuseapp} this gives
\[
 |\mathcal B_\ell|\lesssim\sqrt V\sum_d 2^d
     \int_{F_{d+\ell}}|W^d|.
\]
The coefficients of $W^d$ absorb
$\omega_j\sqrt{n_j/2^{d_j^*}}\le2^{\gamma-1/2}<1$. The test sets have total measure
at most $2/V$ in the disjoint union with measure $2^d dx$, since
$\sum_d2^d|F_{d+\ell}|=V^{-1}\sum_h2^h|F_h|$.
In that measure the distribution $D(Y)$ of $|W^d|$ satisfies
\[
 D(Y)\lesssim_\eta Z^\eta
       \min(A^3Y^{-3},A^2P Y^{-4}),\qquad 1\le Y\le Z^8,
\]
by \eqref{strongthree}, \eqref{hsums} and \eqref{jointfour}.
For larger $Y$ use $D(Y)\lesssim P^u Y^{-u}$, since for each
$j$, \eqref{singleLp} gives a bounded $u$-norm in this measure
after division by $\sqrt{n_j}$. Indeed the $u$-th power is at most
$C 2^{d_j^*}n_j^{u\beta-u/2}\sum_t 2^t|E_t|\lesssim1$.
Hence $\sqrt V\int_{Z^8}^\infty D(Y)\,dY
\lesssim Z^{21/2-7u}\le Z^{-10}$.
Integrating $\min(2/V,D(Y))$ on the remaining range and using
$\int_0^\infty\min(V^{-1},B Y^{-r})\,dY\lesssim_r B^{1/r}V^{1/r-1}$
for $r>1$, together with \eqref{schurcentral}, yields
\[
 |\mathcal B_\ell|\lesssim_\eta Z^\eta
 \min\{\sqrt A,\ A V^{-1/6},\ \sqrt A\,P^{1/4}V^{-1/4}\}.
\]
Here $Y<1$ contributes $O(V^{-1/2})$ after multiplication by $\sqrt V$.

Choose $\rho>0$ small so that
$1-4\gamma-\rho/3$, $\rho$, $4\gamma-2\rho/3$ are positive
and $(1+\rho)/2<2/q$. These three weights sum to one.
Taking the geometric mean of the three estimates with these
weights cancels $V^\gamma$ since
$\rho/6+(4\gamma-2\rho/3)/4=\gamma$. By \eqref{schuridentity} the resulting bound per shift is
\[
 aM^\gamma V^\gamma|\mathcal B_\ell|
 \lesssim_\eta Z^\eta A^{(1+\rho)/2-2/q}P^{-\rho/6}.
\]
Take $b\eta<\rho/12$, then choose the auxiliary exponents and $D$
as above. With $D$ fixed we choose the constant $C_D$ in $Z$
large enough for all lower bounds on $Z$, and then fix $C_*$.
As $P\gtrsim A\ge1$ we have $Z^\eta\lesssim P^{b\eta}$ and
$A^{(1+\rho)/2-2/q}\le1$. Thus the intermediate shifts,
including all residue classes, cost at most
$C_q(1+\log(2+P))^2 P^{-\rho/12}$. The omitted depths and
negative shifts cost at most
$C_q(1+\log(2+P))^2 A^{1/2-2/q}P^{-\gamma}$ by
\eqref{schuridentity}. This is summable as well since
$1/2-2/q<0$ and $\gamma>0$. For fixed dyadic $P=A^2/M$ there are $O(\log(2+P))$
possible dyadic $A$ since $1\le A\lesssim P$. These bounds
are summable over dyadic $P$ and uniform in the representatives
and finite depth sets. Taking the expectation of Section~\ref{last}
therefore gives a uniform $L^q$ bound for the partial multipliers.
On Schwartz inputs their $L^2$ limit identifies the operator, so
Fatou along an almost everywhere convergent subsequence and
density give strong type at $q$. Apply the same argument to
$\overline{\Om(-\cdot)}$ and use duality for $q'$.

\section{A lattice test and the exceptional endpoints}\label{sec:test}
The tests in \cite{GHR,H} use arithmetic progressions and
rational slopes. We take all multiples of primitive vectors
from selected dyadic squares. At $\alpha=1/3$ each square
contributes equally up to constants.

\smallskip\noindent\textit{The torus estimate.}
We adapt the classical restriction argument
\cite{Transference,deLeeuw,SW71} to tests on sets.
For real even kernels $m_\Om$ is real and continuous off zero.
Indeed capping the logarithm in the first formula of \eqref{logmult}
at $H$ gives a continuous function with error at most $H^{-\alpha}G_\alpha$.
On the probability torus $\T^2$ put
\[
 c_M(k)=\prod_{i=1}^2(1-|k_i|/M)_+,\qquad
 L_M\Om(x)=\sum_{0\ne k\in\Z^2} c_M(k)m_\Om(k)e^{2\pi i k\cdot x}.
\]
Restricted weak type $(p,p)$ on indicators of bounded sets, defined
by the $L^2$ extension, implies
\begin{equation}\label{torustest}
 \|L_M\Om\|_1\lesssim_{\Om,p} M^{2/v},\qquad v=\max(p,p').
\end{equation}
Indeed, the restricted weak bound gives
\[
 |\langle T_\Om\one_E,\one_B\rangle|
 \le \int_0^\infty \min\{|B|,C t^{-p}|E|\}\,dt
 \lesssim |E|^{1/p}|B|^{1/p'}.
\]
For $p\le2$ this is $C|E|^{1/v'}|B|^{1/v}$.
For $p>2$ interchange $E,B$ by self-adjointness to obtain
the same estimate. This step uses only tests on two sets.
For bounded real $f$ of bounded support split $B$ by the sign of
$T_\Om f$ and use the layer cake formula in $L^2$ on $f^\pm$. Then
\[
 \int_B |T_\Om f|\lesssim |B|^{1/v}
 \int_0^{\|f\|_\infty}(\|f\|_1/t)^{1/v'}\,dt
 \lesssim |B|^{1/v}\|f\|_1^{1/v'}\|f\|_\infty^{1/v}.
\]
Let $F_M$ be the product Fej\'er kernel minus one and
$f(x)=\varphi(x/H)F_M(x)$ for a real smooth compactly supported
$\varphi$ equal to one on $[0,1]^2$. Then $\|f\|_1\lesssim H^2$
and $\|f\|_\infty\lesssim M^2$. For fixed $M$,
$\|T_\Om f-\varphi(\cdot/H)L_M\Om\|_2=o(H)$ as integers $H\to\infty$.
For each of the finitely many nonzero modes the squared error of
the modulated cutoff divided by $H^2$ is
$\int|m_\Om(k+\xi/H)-m_\Om(k)|^2|\widehat\varphi(\xi)|^2\,d\xi=o(1)$
by Plancherel and dominated convergence. Averaging on $B=[0,H]^2$
and using Cauchy--Schwarz on the error gives
\[
 H^2\|L_M\Om\|_1\lesssim H^{2/v}H^{2/v'}M^{2/v}+o(H^2).
\]
Divide by $H^2$ and let $H\to\infty$ to obtain \eqref{torustest}.

\smallskip\noindent\textit{The angular measures.}
Let $M=2^{6h}$ with $h$ a positive integer tending to infinity.
Write $D=\log M$. Use a single dyadic scale $B=M/16$
if $\alpha<1/3$ and $B=M^{1/3}$ if $\alpha>1/3$.
At $\alpha=1/3$ take all dyadic $M^{1/2}\le B<M^{3/4}$.
Let $L$ be the number of scales. Use all primitive
vectors $w\in[B,2B)^2\cap\Z^2$. There are $\asymp B^2$ at each
scale since the excluded count is at most
$\sum_{d=2}^{2B}(B/d+1)^2\le(\pi^2/6-1)B^2+O(B\log B)$.
Write $\rho_{w,t}$ for the uniform probability density on the
two arcs of half-width $t$ around $\pm w^\perp/|w|$. For signs
$\varepsilon_w$ set
\[
 \mu_w=(LB^2)^{-1},\quad T_w=\mu_w^{-1/(1+\alpha)},\quad
 C_M=\sum_w\varepsilon_w\mu_w(\rho_{w,e^{-T_w}}-\rho_{w,M^{-10}}).
\]
The kernels are real, even and mean zero, with $\sum_w\mu_w\lesssim1$.
We show that $G_\alpha(C_M)\lesssim_\alpha1$ uniformly in
the signs and $M$. Since $B\ge M^{1/3}$ for large $M$,
$T_w/D\to\infty$ uniformly. In particular both angular widths
are at most $M^{-10}$. For a fixed unit $\xi$ let $w_0$ be
nearest to $\xi$ in projective angle. For $w_0$, the average
of $\log^{1+\alpha}(1/|\xi\cdot\theta|)$ on a pair of arcs
is largest when the singularities are at the centers. This
follows by integrating the lengths of intersections with the
superlevel arcs. For a half-width $t$ the substitution
$s=t e^{-y}$ in the centered average gives
\[
 \frac1t\int_0^t\left(\log\frac1{\sin s}\right)^{1+\alpha}ds
 \lesssim_\alpha \int_0^\infty
       (1+\log(1/t)+y)^{1+\alpha}e^{-y}\,dy
 \lesssim_\alpha (1+\log(1/t))^{1+\alpha}.
\]
Thus the two terms at $w_0$ together cost
$O_\alpha(\mu_{w_0}T_{w_0}^{1+\alpha})=O_\alpha(1)$.

The determinant of two distinct primitive vectors in our
collection is a nonzero integer. Hence the directions are
separated by $\gtrsim M^{-2}$ globally and by $\gtrsim B^{-2}$
at scale $B$. After removing $w_0$, order the remaining
directions at scale $B$ by distance to $\xi$. The first
distance is $\gtrsim M^{-2}$ by the triangle inequality and
the choice of $w_0$. For $j\ge2$ the $j$th distance is
$\gtrsim j/B^2$ by packing. Both arc widths are negligible
compared with these distances. Putting $a=1+\alpha$, we bound
the remaining contribution at scale $B$ by
\[
 \frac{C}{LB^2}\left(D^a+
 \sum_{j\le CB^2}(1+\log(CB^2/j))^a\right)\lesssim L^{-1}.
\]

Here the normalized sum is bounded by
$C\int_0^1(1+\log(1/s))^a\,ds$ and $D^a/B^2$ is bounded.
Summation over the $L$ scales proves the asserted uniform bound.

\smallskip\noindent\textit{The lattice sum.}
If $0<|k|_\infty<M$ and $k$ is not parallel to $w$, their absolute
sine is $\gtrsim M^{-2}$. The difference of the logarithmic averages
is $O(M^{-8})$ by the mean value theorem. On parallel modes it equals
$T_w-10\log M+O(1)$ by integrating $\log(1/|\sin t|)$.
Denote this last difference times $\mu_w$ by $a_w\asymp\mu_w T_w=\mu_w^\gamma$.
By Parseval $\|L_MC_M-Z\|_2\lesssim M^{-7}$, where
\[
 Z=\sum_w\varepsilon_w a_w P_w,\qquad
 P_w=\sum_{j\in\Z\setminus\{0\}} c_M(jw)e^{2\pi i j w\cdot x}.
\]
Indeed, primitivity ensures that every parallel lattice point
is of the form $jw$. The error at each frequency is
$O(M^{-8}\sum_w\mu_w)$, and there are $O(M^2)$ frequencies.
Write $D_B=M/B$. For sufficiently large $M$ we have $16\le D_B\le B^2$
at every selected scale. The coefficients of $P_w$ vanish for $|j|\ge D_B$
and are at least $1/4$ for $1\le |j|\le D_B/4$. Hence
\[
 \|P_w\|_2^2\asymp D_B,\qquad
 \|P_w\|_\infty\lesssim D_B,\qquad
 \|P_w\|_4^4\lesssim D_B^3 .
\]
For $w\ne u$ the map $x\mapsto(w\cdot x,u\cdot x)$ modulo one
is a surjective torus homomorphism and carries Haar probability
to Haar probability. Thus $P_w,P_u$ are pairwise independent.
In particular $\int |P_wP_u|^2=\|P_w\|_2^2\|P_u\|_2^2$.
With independent symmetric signs, expanding moments gives
\begin{align*}
 V=\mathbb E\|Z\|_2^2&\asymp L^{-2\gamma} M\sum_B B^{1-4\gamma},\\
 \mathbb E\|Z\|_4^4&\lesssim V^2+\sum_B D_B^3\sum_{w\text{ at }B}a_w^4
 \lesssim V^2 .
\end{align*}
Only even multiplicities survive the sign average. The terms
with two distinct indices are controlled by the product identity.
At scale $B$ put $a_B=(LB^2)^{-\gamma}$. The diagonal term is
$O(B^2 D_B^3 a_B^4)$, at most a constant times
$(B^2 D_B a_B^2)^2$ since $D_B\le B^2$. The latter is comparable
to the square of this scale's contribution to $V$.
On the product of the sign space and the torus,
$\|Z\|_2\le\|Z\|_1^{1/3}\|Z\|_4^{2/3}$, so
$\mathbb E\|Z\|_1\gtrsim\sqrt V$. After subtracting the
$O(M^{-7})$ error we obtain for some signs
\[
 \|L_M C_M\|_1\gtrsim \sqrt V\asymp M^{2/q}
 \begin{cases}
 1,&\alpha\ne1/3,\\
 D^{1/4},&\alpha=1/3 .
 \end{cases}
\]
In the first two regimes the exponent of $M$ in $\sqrt V$
is respectively $1-2\gamma$ and $2(1-\gamma)/3$.
At $\alpha=1/3$, $1-4\gamma=0$ and $L\asymp D$, so
$V\asymp M L^{1/2}$. The factor $L^{1/4}$ in the lower bound
is what rules out equality in \eqref{torustest} at $v=4$.

\smallskip\noindent\textit{One kernel for all excluded exponents.}
The real even mean-zero kernels with finite norm
$\|\Om\|_1+G_\alpha$ form a Banach space. Indeed, a Cauchy sequence has an $L^1$
limit $\Om$ of the same symmetry and cancellation. Applying
Fatou's lemma in each direction along a subsequence converging
almost everywhere gives
$G_\alpha(\Om_j-\Om)\le\liminf_k G_\alpha(\Om_j-\Om_k)$,
using a subsequence realizing the lower limit for fixed $j$. Each $L_M$ is continuous into $L^1(\T^2)$ by
\eqref{logmult} and finiteness of the sum. Along $M=2^{6h}$
apply uniform boundedness to $b_M M^{-2/q} L_M$, with $b_M=\log M$ if
$\alpha\ne1/3$ and $b_M=1$ otherwise. The operator norms are unbounded.
Thus one kernel satisfies
$\sup_M b_M M^{-2/q}\|L_M\Om\|_1=\infty$.
For every $v>q$, \eqref{torustest} contradicts this since
$b_M M^{2/v-2/q}\to0$. At $\alpha=1/3$ and $v=q$ the same
contradiction follows from $b_M=1$.

Finally write $\Om=(\Om_+-\overline{\Om_+})-(\Om_--\overline{\Om_-})$,
where bars denote circle averages. Both centered terms are bounded
below and belong to the same space, since constants have finite
logarithmic moments of every finite order. By the triangle inequality at least
one retains the infinite supremum. This proves Theorem~\ref{th}.
\hfill$\square$

\makeatletter
\renewcommand{\section}{\@startsection{section}{1}{\z@}%
  {-1.25\baselineskip \@plus .25\baselineskip \@minus .1\baselineskip}%
  {.65\baselineskip}{\normalfont\large\bfseries\raggedright}}
\makeatother

\section*{Declaration of AI use}
\noindent
During the preparation of this manuscript, the authors used GPT-6 Astra
to assist with mathematical computations, the development and checking
of parts of the proofs, and language editing. The authors take full
responsibility for the mathematical arguments and the final content of
the manuscript.

\section*{Acknowledgments}
\noindent
J.~Chen and D.~Fan are partially supported by the National Key R\&D
Program of China under Grant No.~2022YFA1005703. Additional support
is provided by the National Natural Science Foundation of China
under Grant No.~12571109 (J.~Chen, D.~Fan, and S.~Ru) and
Grant No.~12371105 (D.~Fan).

\end{document}